\documentclass[11pt,a4paper,twoside]{article}
\usepackage[T1]{fontenc}
\usepackage{lmodern}
\IfFileExists{custom.map}{\pdfmapfile{=custom.map}}{}
\usepackage[a4paper,inner=27mm,outer=27mm,top=26mm,bottom=26mm,
 headheight=14pt,headsep=17pt,footskip=26pt]{geometry}
\usepackage{mathtools,amssymb,amsthm}
\usepackage{enumitem}
\usepackage{fancyhdr}
\usepackage{cite}
\usepackage[hidelinks,bookmarksnumbered=true]{hyperref}
\hypersetup{
 pdftitle={High-frequency stability and nonrigidity for convex planar Schiffer domains},
 pdfauthor={Changfeng Gui, Xincun Hu, Yeyao Hu, Qinfeng Li},
 pdfsubject={Hausdorff stability, noncircular domains, and boundary regularity},
 pdfkeywords={Schiffer problem, Pompeiu problem, convex domains, high-frequency stability, nonrigidity}
}

\newtheorem{theorem}{Theorem}[section]
\newtheorem{lemma}[theorem]{Lemma}
\newtheorem{proposition}[theorem]{Proposition}
\newtheorem{corollary}[theorem]{Corollary}
\theoremstyle{remark}
\newtheorem{remark}[theorem]{Remark}

\numberwithin{equation}{section}

\DeclareMathOperator{\diam}{diam}
\DeclareMathOperator{\osc}{osc}
\DeclareMathOperator{\Lip}{Lip}
\DeclareMathOperator{\diag}{diag}
\DeclareMathOperator{\dist}{dist}
\DeclareMathOperator{\Res}{Res}
\DeclareMathOperator{\sgn}{sgn}
\DeclareMathOperator{\supp}{supp}
\DeclareMathOperator{\den}{den}

\newcommand{\T}{\mathbb T}
\newcommand{\dH}{d_{\mathrm H}}

\begin{document}
\thispagestyle{plain}

\begin{center}
{\Large\bfseries
High-frequency stability and nonrigidity\\[3pt]
for convex planar Schiffer domains\par}

\vspace{12pt}

{\large
Changfeng Gui, Xincun Hu, Yeyao Hu, and Qinfeng Li\par}
\end{center}

\vspace{4pt}

\begin{abstract}

We study Schiffer's problem for bounded convex planar domains $\Omega$
of diameter $D$ admitting a nonconstant Neumann eigenfunction with
constant boundary trace and eigenvalue $k^2$ ($k>0$). On the one hand,
with no a priori curvature or boundary regularity bounds, we prove that
the Hausdorff distance $\dH(\Omega,B_\Omega)$ to the disk $B_\Omega$
sharing the perimeter and Steiner point of $\Omega$ satisfies
$\dH(\Omega,B_\Omega)/D\le C(kD)^{-\beta}$ whenever $kD\ge K_*$, for
universal constants $C,\beta,K_*>0$. On the other hand, we construct
strictly convex, real-analytic, noncircular Schiffer domains with
arbitrarily large $kD$ and obtain two-sided bounds at distinct
algebraic scales for their normalized Hausdorff and $C^2$
support-function distances to disks. Thus, no matter how high a
dimensionless frequency threshold $K\ge K_*$ is set, noncircular convex
counterexamples to Schiffer's conjecture persist with $kD>K$, while
every counterexample above this threshold stays within normalized
Hausdorff distance $CK^{-\beta}$ of $B_\Omega$: raising the threshold
forces all counterexamples uniformly closer to disks, yet never
eliminates them. After normalization to unit diameter and Steiner
centering, a sequence of these domains stays uniformly convex while
converging to a disk in the $C^2$ support-function norm more slowly
than any negative power of $kD$. By contrast, on any Steiner-centered,
unit-diameter family of convex Schiffer domains with uniform two-sided
curvature bounds, every prescribed algebraic rate of convergence to
disks holds in any fixed $C^m$ support-function norm as $kD\to\infty$
once sufficiently many support-function derivatives are uniformly
bounded.
\end{abstract}

\begingroup\small
\par
\endgroup

\medskip

\section{Introduction}\label{sec:intro}

Let $\Omega\subset\mathbb R^2$ be a bounded smooth domain with outward
unit normal $\nu$. We study the overdetermined Helmholtz problem
\begin{equation}\label{eq:pde}
\begin{cases}
(\Delta+k^2)u=0 &\text{in }\Omega,\\
u=c,\quad \partial_\nu u=0 &\text{on }\partial\Omega,
\end{cases}
\qquad k>0,\quad c\ne0.
\end{equation}
The condition $\partial_\nu u=0$ makes $u$ a Neumann eigenfunction,
while $u=c$ prescribes a constant trace on the entire boundary. Since
$k^2c\ne0$, every solution is nonconstant. Normalize $c=1$. On a disk
$B_R(x_0)$ with $R>0$ and $x_0\in\mathbb R^2$, the radial function
$u(x)=J_0(k|x-x_0|)/J_0(kR)$ solves \eqref{eq:pde} whenever
$J_1(kR)=0$ (using $J_0'=-J_1$; see \cite{DLMF}). The planar Schiffer conjecture, listed as Problem~80 in Yau's problem section \cite{Yau1982} and surveyed by Zalcman \cite{Zalcman}, asserts that disks are the only bounded, smooth, simply
connected examples. By the divergence theorem and $\partial_\nu u=0$,
every solution obeys $\int_\Omega u\,dx=0$ and changes sign in $\Omega$.
The problem is therefore genuinely oscillatory, and maximum-principle
arguments from static overdetermined problems do not apply directly; compare the positive-solution setting of Serrin \cite{Serrin}.

We use the Fourier convention
$\widehat f(\xi)=\int_{\mathbb R^2}e^{i\xi\cdot x}f(x)\,dx$. Setting
$W=u-1$ yields $(\Delta+k^2)W=-k^2$ in $\Omega$ with
$W=\partial_\nu W=0$ on $\partial\Omega$. Testing against
$e^{ik\omega\cdot x}$ ($\omega\in S^1$) via Green's identity gives
\begin{equation}\label{eq:circle}
\widehat{\mathbf1_\Omega}(k\omega)
=\int_\Omega e^{ik\omega\cdot x}\,dx=0
\qquad(\omega\in S^1).
\end{equation}
Call $(\Omega,k)$ a bounded \emph{zero-circle pair} if
$\Omega\subset\mathbb R^2$ is a bounded domain, $k>0$, and
\eqref{eq:circle} holds. In integral geometry, Pompeiu's problem \cite{Pompeiu1929,BST,Zalcman} asks whether a bounded domain
$\Omega\subset\mathbb R^2$ has the \emph{Pompeiu property}: every
$f\in C(\mathbb R^2)$ satisfying $\int_{\sigma(\Omega)}f\,dx=0$ for all
rigid motions $\sigma$ must vanish identically. Condition
\eqref{eq:circle} exhibits failure of this property at a real frequency
via the plane wave $f_\omega(x)=e^{ik\omega\cdot x}$ ($\omega\in S^1$).
When $\Omega$ is a bounded $C^2$ domain with connected exterior,
solvability of \eqref{eq:pde} is equivalent to \eqref{eq:circle}
\cite{Williams1976} (Proposition~\ref{prop:moments}), and
\eqref{eq:circle} remains necessary for the weak $H^1(\Omega)$ solutions
defined in Subsection~\ref{sec:data}. Every bounded convex planar domain
is Lipschitz with connected exterior, so any convex zero-circle domain
has real-analytic boundary by Williams \cite{Williams}. This regularity
is qualitative for each fixed domain and supplies no uniform
higher-derivative bounds along a varying family. For bounded convex
domains and real $k>0$, the zero-circle condition \eqref{eq:circle}, the
existence of a weak Schiffer solution, and the existence of a classical
solution of \eqref{eq:pde} are equivalent under the preceding
connected-exterior hypotheses; the classical Schiffer--Pompeiu implication
is due to Williams \cite{Williams1976}, while the weak-solution formulation
and the regularity upgrade used here are supplied by the arguments below
together with Williams's analyticity theorem \cite{Williams}.

To compare domains across length scales, we work with the dimensionless
frequency $K=k\diam\Omega$, which stays invariant under dilations
$(\Omega,k)\mapsto(\lambda\Omega,\lambda^{-1}k)$ ($\lambda>0$).
Classical rigidity theorems \cite{Berenstein1980,BerensteinYang} treat
one fixed domain carrying infinitely many overdetermined eigenvalues.
Once the domain is allowed to vary with the frequency, recent
noncircular constructions \cite{Cao,Colbrook,guo} show that global
rigidity fails, including within the strictly convex real-analytic
planar class, while high-frequency estimates on such regular convex classes
\cite{Dai} imply that normalized Schiffer domains converge to disks as
$K\to\infty$. At high
frequency, the oscillatory equation separates the geometric information
into macroscopic and microscopic scales: convexity still drives
convergence to disks in Hausdorff distance, whereas noncircularity can
persist through increasingly rapid angular oscillations of the boundary.
This isolates three successive questions for varying bounded convex
planar Schiffer domains as $K\to\infty$: whether domains must approach
disks without uniform boundary regularity, whether approaching disks
forces eventual disk rigidity, and whether uniform higher-order
regularity upgrades stability to arbitrary algebraic rates in stronger
norms. Theorems~\ref{thm:universal}, \ref{thm:construction}, and
\ref{thm:finite} answer these questions affirmatively, negatively, and
affirmatively in turn, separating the regimes governed by convexity
alone, uniform $C^2$ bounds, and higher boundary regularity.

Throughout, every convex body $Q\subset\mathbb R^2$ has nonempty
interior, and for a bounded convex domain $\Omega$ we take support
functions and Hausdorff distances on $\overline\Omega$. Write
$h_Q(\theta)=\max_{x\in Q}x\cdot(\cos\theta,\sin\theta)$ on
$\T=\mathbb R/(2\pi\mathbb Z)$. Let $D=\diam\Omega$, and write
$P(\Omega)$ and $s(\Omega)$ for the perimeter and Steiner point of
$\Omega$. Put
\[
R_\Omega=\frac{P(\Omega)}{2\pi},
\qquad B_\Omega=B_{R_\Omega}\bigl(s(\Omega)\bigr),
\qquad \widetilde\Omega=D^{-1}\bigl(\Omega-s(\Omega)\bigr).
\]
Whenever $h_{\widetilde\Omega}\in C^m(\T)$ for an integer $m\ge0$, set
\[
\delta_m(\Omega)
=\bigl\|h_{\widetilde\Omega}-R_\Omega/D\bigr\|_{C^m(\T)}.
\]
At $m=0$, we have $\delta_0(\Omega)=D^{-1}\dH(\Omega,B_\Omega)$ for
every bounded convex domain $\Omega$. Because $B_\Omega$ has the same
perimeter and Steiner point as $\Omega$, the Fourier modes $n=0,\pm1$ of
$h_{\widetilde\Omega}-R_\Omega/D$ vanish. Trivially
$\inf_{a\in\mathbb R^2,\,r>0}\dH(\Omega,\overline B_r(a))
\le\dH(\Omega,B_\Omega)$, and Lemma~\ref{lem:canonical} gives the
reverse inequality up to an absolute constant.

\begin{theorem}\label{thm:universal}
There exist absolute constants $C,\beta,K_*>0$ such that
\begin{equation}\label{eq:main}
\delta_0(\Omega)\le CK^{-\beta}
\end{equation}
for every zero-circle pair $(\Omega,k)$ with $\Omega\subset\mathbb R^2$
a bounded convex domain and $K=kD\ge K_*$.
\end{theorem}

The constants $C,\beta,K_*$ are independent of curvature and boundary
regularity (we do not optimize $\beta$). Since every
bounded convex weak Schiffer domain satisfies \eqref{eq:circle}, the
bound \eqref{eq:main} holds across that entire class
(Corollary~\ref{cor:schiffer}). On a fixed noncircular convex domain,
$\delta_0(\Omega)>0$ implies
$kD\le\max\{K_*,(C/\delta_0(\Omega))^{1/\beta}\}$. Since
$\widehat{\mathbf1_\Omega}$ is entire, and its restriction to any fixed
direction is nonzero at the origin, this explicit frequency ceiling
leaves only finitely many zero-circle frequencies and weak Schiffer
eigenvalues (Corollary~\ref{cor:ceiling}), a finite-frequency
counterpart of the sequence-rigidity theorem of Berenstein
\cite{Berenstein1980} in the convex class without a priori $C^2$
assumptions. Once $\Omega$ varies, that upper bound blows up as
$\delta_0(\Omega)\to0$.

Bounded frequencies behave differently. Normalize by perimeter and set
$Q_\Omega=R_\Omega^{-1}(\Omega-s(\Omega))$. For every $\Lambda>0$, any
noncircular bounded convex planar weak Schiffer domain with
$kR_\Omega\le\Lambda$ satisfies
$\dH(Q_\Omega,B_1(0))\ge\eta(\Lambda)>0$, where $\eta(\Lambda)$ is an
explicit threshold determined by the Dirichlet spectral gaps of the unit
disk (Theorem~\ref{thm:isolation}, proved directly for $H^1(\Omega)$
weak solutions without boundary analyticity, with the same lower bound
under area normalization in Remark~\ref{rem:equalarea}). Since
$1/\pi\le R_\Omega/D\le 1/2$, disks are isolated in $\delta_0$ on every
bounded $K$-interval. By Theorems~\ref{thm:universal} and
\ref{thm:isolation}, Corollary~\ref{cor:equiv} gives, for every
sequence $(\Omega_j,k_j)$ of noncircular bounded convex planar weak
Schiffer pairs,
\[
\delta_0(\Omega_j)\longrightarrow0
\quad\Longleftrightarrow\quad
k_j\diam\Omega_j\longrightarrow\infty.
\]
Thus noncircular convex domains can
approach a disk only by escaping to infinite dimensionless frequency.
The next result builds such sequences inside the strictly convex
real-analytic class.

\begin{theorem}\label{thm:construction}
There exists $\gamma_*>0$ such that, for every fixed
$0<\gamma<\gamma_*$, there are bounded strictly convex, noncircular
planar domains $\Omega_j$ with real-analytic Jordan boundaries and
nonconstant real solutions
$u_j\in C^\infty(\overline{\Omega_j})$ of \eqref{eq:pde} at frequencies
$k_j>0$, such that $K_j=k_j\diam\Omega_j\to\infty$ and
\[
\delta_0(\Omega_j)\asymp_\gamma K_j^{-3/2-\gamma/4},
\qquad
\delta_2(\Omega_j)\asymp_\gamma K_j^{-\gamma/4}.
\]
The implied comparison constants may depend on $\gamma$.
\end{theorem}

There is therefore no finite threshold $K_0$ above which all convex
Schiffer domains are disks. For a smooth convex curve with positive
curvature, the radius of curvature in the normal angle is
$\rho=h+h''$. In the constructed branch, the perturbation is dominated
by angular harmonics of orders $N_j$ and $2N_j$, with
$N_j\asymp K_j^{3/4}$. Consequently, the two angular derivatives amplify
the leading $C^0$ defect by $N_j^2\asymp K_j^{3/2}$, in agreement with
the two estimates in Theorem~\ref{thm:construction}. Both
$\delta_0(\Omega_j)$ and $\delta_2(\Omega_j)$ tend to $0$, while the
relative curvature perturbation remains small and strict convexity is
preserved.

Take any $\beta'>3/2$. Choosing
$0<\gamma<\min\{\gamma_*,4(\beta'-3/2)\}$ in
Theorem~\ref{thm:construction} makes
$K_j^{\beta'}\delta_0(\Omega_j)\to\infty$ (Corollary~\ref{cor:upper}),
so the optimal universal exponent in \eqref{eq:main} lies in
$[\beta,3/2]$. For an integer $s\ge2$ and parameters $M\ge1$ and
$0<\mu<1$, set
\[
\mathcal G^s(M,\mu)=
\bigl\{Q:\ \diam Q=1,\ s(Q)=0,\ \|h_Q\|_{C^s}\le M,\
             \mu\le h_Q+h_Q''\le\mu^{-1}\bigr\}.
\]
The last condition places the boundary curvature
$\kappa=(h_Q+h_Q'')^{-1}$ inside $[\mu,\mu^{-1}]$. For each fixed
$\gamma\in(0,\gamma_*)$, the rescaled domains $\widetilde\Omega_j$ from
Theorem~\ref{thm:construction} belong to one fixed class
$\mathcal G^2(M_0,\mu_0)$ for all large $j$, with $M_0,\mu_0$
independent of $\gamma$. A diagonal extraction as $\gamma\downarrow0$,
with frequencies growing fast enough to absorb the $\gamma$-dependent
constants, gives strictly convex real-analytic Schiffer domains
$Q_j\in\mathcal G^2(M_0,\mu_0)$ with frequencies $K_j$ such that
\[
K_j\longrightarrow\infty,\qquad
\delta_2(Q_j)\longrightarrow0,\qquad
K_j^a\delta_2(Q_j)\longrightarrow\infty
\quad\text{for every }a>0
\]
(Corollary~\ref{cor:slow}). Uniform convexity and a uniform $C^2$ bound
cannot guarantee any algebraic $C^2$ rate. Real analyticity is a
property of each boundary separately and gives no uniform
higher-derivative control along a varying sequence: for each fixed
$\gamma$, the third derivative of $h_{\widetilde\Omega_j}$ blows up as
$K_j\to\infty$ (Remark~\ref{rem:third}).

\begin{theorem}\label{thm:finite}
Given integers $L\ge1$ and $m\ge0$, there exists an integer
$s=s(L,m)\ge\max\{3,m\}$ such that, for every $M\ge1$ and $0<\mu<1$,
there are constants $C,K_0>0$ depending only on $(L,m,M,\mu)$ with the
following property: if $(\Omega,k)$ is a zero-circle pair with
$\Omega\subset\mathbb R^2$ a bounded convex domain,
$\widetilde\Omega\in\mathcal G^s(M,\mu)$, and $K=kD\ge K_0$, then
\[
\delta_m(\Omega)\le CK^{-L}.
\]
\end{theorem}

Here $s=s(L,m)$ is a single finite regularity order determined by the
target rate $L$ and output norm $C^m$. Thus each prescribed algebraic
rate requires only finitely many uniformly bounded derivatives.
Once $s$ is large enough, Corollary~\ref{cor:geom} gives
$\delta_2(\Omega)\le CK^{-2}$, relative curvature error
$\sup_{\partial\Omega}|R_\Omega\kappa-1|\le CK^{-2}$, and isoperimetric
deficit $P(\Omega)^2/(4\pi|\Omega|)-1\le CK^{-4}$ for large $K$. If a
normalized family lies in $\bigcap_{s\ge2}\mathcal G^s(M_s,\mu_0)$ for a
sequence $M_s\ge1$ and fixed $\mu_0\in(0,1)$, then
$\delta_m(\Omega)=O_{L,m,\mu_0,M_{s(L,m)}}(K^{-L})$ holds for all
$L\ge1$ and $m\ge0$ (Corollary~\ref{cor:smooth}).

We now place our results in the context of earlier work on the Pompeiu
and Schiffer problems. In the foundational spectral-synthesis
characterization of Brown, Schreiber, and Taylor \cite{BST}, failure of
the Pompeiu property is equivalent to the vanishing
of the Fourier--Laplace transform of $\mathbf1_\Omega$ on a nonzero
complex quadric $\zeta_1^2+\zeta_2^2=\alpha^2$
($\alpha\in\mathbb C\setminus\{0\}$). Williams \cite{Williams1976}
connected the real zero-circle condition \eqref{eq:circle} directly to
the overdetermined Neumann problem \eqref{eq:pde}, and later proved
\cite{Williams} that any bounded Lipschitz domain with connected
exterior failing the Pompeiu property has a real-analytic boundary.
Zalcman \cite{Zalcman} surveys the classical literature.

A substantial body of work established rigidity for a single fixed
domain or under additional spectral or geometric hypotheses. For a fixed
bounded simply connected planar $C^{2,\alpha}$ domain, Berenstein
\cite{Berenstein1980} proved that infinitely many Schiffer eigenvalues
imply that the domain is a disk, and Berenstein and Yang
\cite{BerensteinYang} established the higher-dimensional analogue.
Further planar rigidity under additional low-frequency, symmetry, or convexity
hypotheses was obtained by Deng \cite{Deng2012} and by Kawohl and Lucia \cite{KawohlLucia}.
Dalmasso developed complementary integral identities for Schiffer domains
\cite{Dalmasso1999}. Within the convex planar class, Brown and Kahane \cite{BrownKahane}
proved the Pompeiu property under a quantitative width condition, while
Mondal \cite{Mondal} proved the Schiffer conclusion for centrally symmetric
convex planar domains with analytic boundary when the normal-count condition
$\tau(\Omega)<8$ holds (here $\tau(\Omega)$ counts boundary points whose
normal line passes through the center). A complementary analytical direction was developed by Kobayashi
\cite{Kobayashi1989}, who analyzed the asymptotic geometry of the
Fourier--Laplace null variety for convex domains and its relation to
support or width data and opposite-point curvature. Garofalo and Segala
developed related steepest-descent expansions for Fourier integrals and
applied them to the Pompeiu problem \cite{GS2,GS1,GS3}. These are
fixed-domain asymptotic results under smoothness hypotheses. Their
width--curvature viewpoint motivates the stationary-phase analysis in
Section~\ref{sec:higher}, but the estimates proved here are uniform over
varying convex families.

Two recent lines of work frame the high-frequency convex problem studied
here. On the stability and rigidity side, Dai, Sun, Wei, and Zhang
\cite{Dai} analyzed planar convex domains in fixed uniformly convex
$C^r$ ($r\ge5$) classes via a two-point stationary-phase amplitude
defect that vanishes precisely on disks. Their defect and
frequency-cutoff estimates rule out arbitrarily large $K$ on any fixed
noncircular domain in these classes. In the notation of \cite{Dai},
where the eigenvalue parameter satisfies $\alpha\asymp K^2$ and
$p_r=(r-1)/(r-2)$, combining their frequency-cutoff and
finite-regularity estimates yields, after normalization,
$\delta_2(\Omega)=O(K^{-1/p_r})=O(K^{-(r-2)/(r-1)})$ for sufficiently
large $K$ on each such class, with implied constant and frequency
threshold depending on the uniform curvature and $C^r$ bounds. In
another direction, Seck \cite{Seck2026AllDimensions} established
all-dimensional Talenti-type rigidity results under additional sign
assumptions or $P$-function constraints, and raised a bounded-frequency
local rigidity question. Our Theorem~\ref{thm:universal} departs from
the stationary-phase framework via a curvature-free width and
boundary-flux argument, removing all uniform curvature and regularity
assumptions for the Hausdorff defect $\delta_0(\Omega)$ across all
bounded convex planar domains. On uniformly convex classes,
Theorem~\ref{thm:finite} shares the two-point stationary-phase starting
point with \cite{Dai}, but exploits parity cancellation of the $K^{-1}$
term and iterates higher-order terms in the expansion to move past the
exponent $(r-2)/(r-1)<1$ and obtain $\delta_m(\Omega)=O(K^{-L})$ in any
fixed $C^m$ support-function norm once $s=s(L,m)$ is sufficiently large.
In addition, Theorem~\ref{thm:isolation} and Remark~\ref{rem:equalarea}
supply an explicit Hausdorff neighborhood of the disk for the planar
convex case of the bounded-frequency question in
\cite{Seck2026AllDimensions}.

On the nonrigidity side, recent constructions have overturned the
Schiffer and Pompeiu conjectures in distinct geometric regimes. Using
symmetry reduction and validated computer-assisted inversion, Colbrook
and Stepaniants \cite{Colbrook} constructed a simply connected
real-analytic planar example, and Guo \cite{guo} constructed convex
real-analytic examples in dimensions $2$--$18$, $20$, and $21$,
including strictly convex examples in the plane. Each of these
computer-assisted examples occurs at a finite value of $K=k\diam\Omega$;
since dilations preserve $K$, rescaling a fixed-frequency example cannot
produce a sequence with $K_j\to\infty$. Near-resonant Bessel modes and
high-angular-frequency curvature effects already appear in Guo's planar
construction \cite{guo}. In the high-frequency regime $K_j\to\infty$,
Cao-Labora and de Dios Pont \cite{Cao} constructed infinitely many
smooth star-shaped planar Schiffer domains with unbounded rotational
order, without strict convexity. Theorem~\ref{thm:construction} bridges
these two regimes by constructing, without computer-assisted
certification, strictly convex real-analytic domains with
$K_j\to\infty$, together with two-sided bounds for both
$\delta_0(\Omega_j)$ and $\delta_2(\Omega_j)$. Moreover,
Corollary~\ref{cor:slow} shows that no uniform algebraic $C^2$ decay
rate extends from the $C^r$ classes ($r\ge5$) of \cite{Dai} to
uniformly convex $C^2$ classes; this is consistent with \cite{Dai},
since the third support-function derivative blows up along these
sequences as $K_j\to\infty$ (Remark~\ref{rem:third}), so that the
domains leave every uniform $C^r$ class ($r\ge3$).

Finally, local rigidity, spectral multiplicity, and related
overdetermined Helmholtz problems have been studied from several
perspectives. Aviles \cite{Aviles1986} and Agranovsky and Semenov
\cite{AgranovskySemenov1996} analyzed spectral multiplicity and local
deformations of balls, introducing the translation-and-rotation
eigenfunction mechanism that we adapt at the weak $H^1(\Omega)$ level in
Theorem~\ref{thm:isolation} to turn disk spectral gaps into an explicit
Hausdorff lower bound. Further perturbative and stability results appear
in \cite{Agranovsky,Canuto,Kobayashi,Segala}. Other overdetermined
variants include annular domains where a Neumann eigenfunction is
constant on each boundary component, with links to stationary planar
Euler flows \cite{Enciso}; Neumann problems on cylinders and spheres
\cite{Fall}; and the planar Berenstein problem ($u=0$ and constant
nonzero $\partial_\nu u$ on $\partial\Omega$), for which Colbrook,
Sadeghi, and Stepaniants \cite{CSS} gave a computer-assisted
counterexample. Connections to forward scattering, non-scattering, and
regularity for analytic and piecewise analytic inhomogeneities are
treated in \cite{HV}.

A useful scale picture helps explain the relation between the three
results. After normalization to unit diameter (so $k=K$), a
nondegenerate stationary point is sampled on an angular window of width
$K^{-1/2}$. For a pure angular mode of order $N$, the corresponding
derivative parameter is $N^2/K$. The Fourier--Bessel description has a
different threshold: the transition between propagating and
nonpropagating angular modes occurs when the order is comparable with
the dimensionless frequency, $N\asymp K$, while orders well above this
range form an exponentially decaying tail. The construction in
Theorem~\ref{thm:construction} lies in the intermediate window
\[
        K^{1/2}\ll N\ll K,\qquad N\asymp K^{3/4}.
\]
Consequently, a single stationary-phase window contains
$NK^{-1/2}\asymp K^{1/4}$ angular oscillations, while the angular
derivative factor is $N^2\asymp K^{3/2}$. In the constructed branch,
this derivative amplification is balanced by the small radial amplitude:
the relative curvature perturbation is of order $N^2\delta_0$ and tends
to zero. The perturbation is therefore small in Hausdorff distance yet
remains visible after two angular derivatives. These relations are
explanatory rather than additional hypotheses in the theorems:
Theorem~\ref{thm:universal} uses curvature-free boundary-flux recovery,
Theorem~\ref{thm:finite} uses a finite-jet two-wave expansion, and
Theorem~\ref{thm:construction} balances resonance against curvature in
the intermediate regime.

For Theorem~\ref{thm:universal}, we normalize the diameter to $1$ and
place the Steiner point at the origin. Convexity makes parallel
chord-length functions concave, turning the Fourier identity
\eqref{eq:circle} in each direction into a cosine-transform zero after
even symmetrization. P\'olya's zero-location theorem in the convenient
general-case formulation recorded by Cho and Park \cite{ChoPark}, together
with P\'olya's original result \cite{Polya} (and Williams's analyticity
theorem \cite{Williams} ruling out piecewise-affine chord-length
functions) then bounds the width oscillation by $O(k^{-1})$. This
controls the antipodally even part of the support function $h$ and keeps
the minimal width uniformly bounded away from $0$. It cannot control the
odd part, because noncircular bodies of constant width share the same
even data \cite{Schneider}. The distributional identity
$(1+\partial_\theta^2)h=S$ \cite{Schneider} reduces the odd part to the
half-turn defect of the surface-area measure $S$. Steiner centering
removes the translation kernel of $1+\partial_\theta^2$, after which a
dual Lipschitz estimate for this measure defect closes the Hausdorff
bound.

The central analytical step in Theorem~\ref{thm:universal} converts the
global oscillatory cancellation \eqref{eq:circle} into a positive $L^2$
energy. From the one-sided front boundary flux on a smooth convex curve,
we form a quadratic Fourier energy measure. For a zero-circle pair,
\eqref{eq:circle} and the divergence theorem make this positive energy
exactly antipodally invariant. Independently of \eqref{eq:circle}, on
unit-diameter convex curves whose minimal width is bounded uniformly
away from $0$ (as supplied for zero-circle pairs by the width estimate),
the high-frequency limit of this energy recovers the surface-area
measure $S$ quantitatively and uniformly. This works without curvature
bounds because on the front arc the oscillatory phase has mixed
derivative matching the flux amplitude, with no curvature factor. Near
glancing directions, uniform $TT^*$ incidence estimates related to
Phong--Stein \cite{PhongStein} control the dyadic pieces. Away from
glancing, finite total turning isolates short bad arcs, convexity
provides off-diagonal decay, and an exact chord-difference coordinate
linearizes the near-diagonal phase. Balancing glancing truncation
against smooth mollification of Lipschitz test functions yields an
algebraic decay rate for the odd surface-area defect and completes
\eqref{eq:main}.

Theorem~\ref{thm:isolation} uses a different mechanism directly at the
weak $H^1(\Omega)$ level. For any noncircular convex weak Schiffer
domain, the two translation derivatives and the rotation derivative of
the zero extension $W\in H^2(\mathbb R^2)$ belong to $H^1_0(\Omega)$ and
span a three-dimensional subspace of the Dirichlet eigenspace of
$\Delta+k^2$ \cite{AgranovskySemenov1996,Aviles1986}. By the
no-common-zero result known as Bourget's hypothesis (proved by Siegel) (see Watson~\cite{Watson}
and DLMF~\cite{DLMF}), every Dirichlet eigenspace of a disk has
dimension at most $2$. Hausdorff closeness sandwiches $Q_\Omega$ between
two concentric disks, so Dirichlet domain monotonicity converts the disk
spectral gaps into an explicit lower bound on $\dH(Q_\Omega,B_1(0))$ on
every bounded range of $kR_\Omega$.

On $\mathcal G^s(M,\mu)$, uniform two-sided curvature bounds and higher
support-function derivatives make the two opposite support points in
each direction uniformly nondegenerate. Two-point stationary phase then
converts \eqref{eq:circle} into an exact two-wave relation whose
amplitudes expand in powers of $i/k$ with real coefficients. Reality
separates the asymptotic expansions of the log-modulus and the
argument by parity: the former contains only even powers of $k^{-1}$,
whereas the latter contains only odd powers. This parity structure
eliminates the potential $k^{-1}$ error and yields an initial
$O(k^{-2})$ bound on the distance to disks. Moreover, the higher-order
modulus-coefficient differences and the angular derivatives of the
phase-coefficient differences vanish on the disk family and depend on
higher jets of $h$, so near disks they are controlled linearly by a
higher-order support-function norm. For each fixed output norm $C^m$,
iterating this estimate gains $k^{-2}$ at each step at the cost of
finitely many derivatives, and hence yields any prescribed algebraic
rate $K^{-L}$ with a finite regularity order $s=s(L,m)$.

The construction in Theorem~\ref{thm:construction} works at $k=1$ in a
$D_N$-symmetric radial class near a disk $B_R(0)$ with $J_1(R)=0$.
Rotational symmetry diagonalizes the linearized Fourier--Bessel moment
system with entries proportional to $J_{jN}(R)$. The no-common-zero result known as Bourget's hypothesis (proved by Siegel) (see Watson~\cite{Watson} and
DLMF~\cite{DLMF}) shows that these entries are nonzero, so the
linearization has trivial kernel at each fixed pair $(R,N)$. Our
construction instead exploits near-resonances as $R$ and $N$ grow
together; the coupled scaling $N\asymp R^{3/4}$ creates two principal
near-resonances at orders $N$
and $2N$. In the selected branch the relative radial amplitude is
$o(N^{-2})$, so the relative curvature distortion tends to zero while
strict convexity is preserved. Well beyond the turning range ($jN>2R$),
the radial factors in the moment integrals contain high powers of the
relative radial profile and can grow exponentially with the order.
Appendix~A absorbs this growth by an analytic change of angular variable
and solves the infinite tail. Eliminating the ordinary finite modes
leaves a finite Schur complement recording their feedback on the
remaining near-resonant index set $B$, while setting the $B$-variables
to zero yields a nondegenerate two-mode base branch dominated by
harmonics $N$ and $2N$ (which already solves the full system when
$B=\varnothing$). Once arithmetic selection removes low-order resonances
so that $\min B$ grows as a power of $R$, the low-harmonic Fourier
support of the base branch makes the reduced residual on $B$
super-polynomially small.

The remaining obstacle is arithmetic rather than analytic. Unlike
continuous-parameter KAM problems, the selection of the base disk and
its symmetry order is discrete: dilation invariance fixes $k=1$, the
zero-circle condition quantizes the base radius to discrete zeros of
$J_1$, and dihedral symmetry quantizes $N$ to integers. Simultaneous
detuning of modes $N$ and $2N$ then selects a one-dimensional arithmetic
progression of admissible integer parameters. Continuous measure
excision is therefore unavailable, while the number of
potentially resonant orders grows with $R$ and ordinary-mode feedback
adds a nonlinear diagonal shift to the Schur complement. Curved-strip
lattice counts via a Bombieri--Pila-type determinant argument
\cite{BombieriPila1989} exclude endpoint resonances and bound the
multiplicity per order, a polynomial-relation step separates distinct
indices in $B$ so that a fixed-order Taylor truncation of the Schur
complement becomes diagonal, and uniform definable-graph estimates
proved via o-minimal cell decomposition in $\mathbb R_{\mathrm{an}}$
(see \cite{loi,VanDenDries}) and polynomial Diophantine approximation
\cite{maynard} rule out small
corrected diagonal entries (with neighboring-mode feedback supplying an
extra relation on the remaining quartic branches) with a power saving
independent of $\gamma$. On a surviving sequence, whenever $B$ is
nonempty, the Schur complement is invertible and a simplified Newton
correction yields an exact strictly convex solution.

Several natural problems remain open. First, the optimal universal
Hausdorff exponent is only known to lie in $[\beta,3/2]$, and neither the
endpoint estimate $\delta_0(\Omega)=O(K^{-3/2})$ nor the intermediate
estimate $\delta_0(\Omega)=O(K^{-1})$ is proved for the full planar convex
class. Second, the sharp quantitative transition between the sub-algebraic
uniform $C^2$ regime of Corollary~\ref{cor:slow} and the finite-jet
regime of Theorem~\ref{thm:finite} remains open. A uniform $C^{2,\alpha}$ bound,
$0<\alpha\le1$, already gives by interpolation with
Theorem~\ref{thm:universal} the algebraic estimate
\[
\delta_2(\Omega)=O\!\left(K^{-\alpha\beta/(2+\alpha)}\right),
\]
while the construction shows that a uniform $C^2$ bound alone gives no
uniform positive algebraic rate. The open issue is therefore the sharp
dependence of the rate on the available regularity, and the least
regularity needed for a prescribed rate in Theorem~\ref{thm:finite}. A
related question is whether a uniform holomorphic extension to a fixed
complex strip, with a uniform analytic norm, upgrades the super-algebraic
estimates of Corollary~\ref{cor:smooth} to genuine high-frequency
rigidity, forcing every domain in the class with $K$ above a finite
threshold to be a disk. Third, it remains open whether a uniform quantitative high-frequency
stability estimate of the form proved here extends to dimensions $d\ge3$.
This concerns varying convex families, rather than the qualitative
Schiffer--Pompeiu conjectures, for which non-spherical convex
counterexamples have been constructed \cite{guo}. Rigidity at the second
Neumann eigenvalue has been studied by Dai, Liu, and Sun \cite{DaiLiuSun}.
In higher dimensions, Brunn concavity applies to the $(d-1)$st root of
section volume rather than section volume itself \cite{Schneider,Gardner}.
For a smooth convex body with positive curvature, the planar identity
$(1+\partial_\theta^2)h=S$ is replaced by the nonlinear surface-area
density $\det(\nabla^2_{S^{d-1}}h+hI)$ \cite{Schneider}; for a general
convex body the corresponding object is the surface-area measure.
Thus neither half of the planar argument carries over directly.

Section~2 sets up the support-function framework, reconstructs the
surface-area measure from the front boundary flux, and proves
Theorems~\ref{thm:universal} and \ref{thm:isolation}. Section~3 runs the
two-point stationary-phase iteration for Theorem~\ref{thm:finite}.
Section~4 carries out the analytic Lyapunov--Schmidt reduction and the
arithmetic parameter selection, and Section~5 converts the radial
profiles into support-function and curvature asymptotics to finish
Theorem~\ref{thm:construction} and its corollaries. Appendix~A
constructs the analytic tail chart, and Appendix~B records the
parameter-dependent stationary-phase expansion. For $X,Y\ge0$, we write
$X\lesssim Y$ when $X\le CY$ and $X\asymp Y$ when $X\lesssim Y\lesssim X$.
We also write $X=O(Y)$ for $|X|\le CY$ ($Y\ge0$) and $X\sim Y$ for
$X/Y\to1$. Constants may change from line to line, and subscripts on
$\lesssim$, $\asymp$, or $O$ indicate dependence on fixed auxiliary
parameters.

\section{Universal stability}\label{sec:stability}

\subsection{Support functions and moment conditions}\label{sec:disk}\label{sec:data}

Write $\T=\mathbb R/(2\pi\mathbb Z)$ and $n(\theta)=(\cos\theta,\sin\theta)$, with
$t(\theta)=n'(\theta)=(-\sin\theta,\cos\theta)$. For a planar convex body $Q$, its support and
width functions are defined by
\begin{equation*}
 h_Q(\theta)=\max_{x\in Q} x\cdot n(\theta),\qquad
 w_Q(\theta)=h_Q(\theta)+h_Q(\theta+\pi).
\end{equation*}
The perimeter and Steiner point satisfy \cite{Schneider}
\begin{align}
 P(Q)&=\int_0^\pi w_Q(\theta)\,d\theta
      =\int_0^{2\pi}h_Q(\theta)\,d\theta,\label{eq:perimeter}\\
 s(Q)&=\frac1\pi\int_0^{2\pi}h_Q(\theta)n(\theta)\,d\theta.\label{eq:steiner}
\end{align}
Translation adds a first harmonic to $h_Q$. Dilation scales $h_Q$, $P(Q)$, and $s(Q)$ by the same factor. For convex bodies $Q_1,Q_2$, the Hausdorff distance satisfies
$\dH(Q_1,Q_2)=\|h_{Q_1}-h_{Q_2}\|_\infty$.

For a convex body $Q$, define its distance to the family of disks by
\[
 d_\circ(Q)=\inf_{a\in\mathbb R^2,\,r>0}
             \dH(Q,\overline B_r(a)).
\]

\begin{lemma}\label{lem:canonical}
Every planar convex body $Q$ with nonempty interior satisfies
\begin{equation}\label{eq:nearest}
 d_\circ(Q)\le \dH(Q,B_Q)\le4d_\circ(Q).
\end{equation}
If $Q$ is invariant under a rotation of finite order $N\ge2$, the upper constant $4$ can be
replaced by $2$.
\end{lemma}
\begin{proof}\phantomsection\label{pf-lem:canonical}
The lower bound follows from the definition of $d_\circ$.
If $\dH(Q,\overline B_r(a))\le\varepsilon$, set
$e(\theta)=h_Q(\theta)-r-a\cdot n(\theta)$. Then $\|e\|_\infty\le\varepsilon$. By
\eqref{eq:perimeter} and \eqref{eq:steiner}, the mean of $e$ is $R_Q-r$ and its first-harmonic
vector is $s(Q)-a$, whose Euclidean norm is at most $\pi^{-1}\int_\T|e(\theta)|\,d\theta\le
2\varepsilon$. The triangle inequality gives
\[
 \|h_Q-R_Q-s(Q)\cdot n\|_\infty
       \le\|e\|_\infty+|r-R_Q|+|a-s(Q)|\le4\varepsilon.
\]
Take the infimum over $(a,r)$ to obtain \eqref{eq:nearest}.

If $Q$ is invariant under rotation by $2\pi/N$, translate the center of rotation to the origin.
By convexity, $0\in\operatorname{int}Q$, and rotational invariance implies $s(Q)=0$. Average the inequality $\|h_Q-r-a\cdot n\|_\infty\le\varepsilon$ over the cyclic
rotation group to cancel the first harmonic $a\cdot n$ and obtain $\|h_Q-r\|_\infty\le\varepsilon$.
Set $m=\min_\T h_Q$ and $M=\max_\T h_Q$. The optimal constant radius is $(M+m)/2>0$, which gives
$d_\circ(Q)=(M-m)/2$. Since the mean $R_Q$ also lies in $[m,M]$, we have
$\|h_Q-R_Q\|_\infty\le M-m=2d_\circ(Q)$.
\end{proof}
On a bounded Lipschitz domain $\Omega$, the weak formulation of \eqref{eq:pde} with $c=1$ is
\begin{equation}\label{eq:weak}
 u\in H^1(\Omega;\mathbb R),\qquad u-1\in H^1_0(\Omega),\qquad
 \int_\Omega\nabla u\cdot\nabla v\,dx=k^2\int_\Omega uv\,dx\quad\bigl(v\in H^1(\Omega)\bigr).
\end{equation}
Let $W\in H^1(\mathbb R^2)$ be the zero extension of $u-1$ outside $\Omega$. The test
$v=\varphi|_\Omega$ in \eqref{eq:weak}, for any $\varphi\in C_c^\infty(\mathbb R^2)$, shows that
$W$ satisfies
\begin{equation}\label{eq:ext}
  (\Delta+k^2)W=-k^2\mathbf 1_\Omega\quad\text{in }\mathcal D'(\mathbb R^2).
\end{equation}
Both $W$ and $\Delta W$ lie in $L^2(\mathbb R^2)$, so $W\in H^2(\mathbb R^2)$ by the Fourier
characterization of $H^2(\mathbb R^2)$.

\begin{corollary}\label{cor:schiffer}
If a bounded convex domain $\Omega\subset\mathbb R^2$ admits a weak solution of \eqref{eq:pde}
and $kD\ge K_*$, then the estimate \eqref{eq:main} of Theorem~\ref{thm:universal} holds.
\end{corollary}
\begin{proof}\phantomsection\label{pf-cor:schiffer}
The Fourier transform of \eqref{eq:ext} is
\[
 (k^2-|\xi|^2)\widehat W(\xi)=-k^2\widehat{\mathbf1_\Omega}(\xi).
\]
Because $W$ and $\mathbf1_\Omega$ both vanish outside the bounded set $\Omega$, their Fourier
transforms are continuous on $\mathbb R^2$. On the circle $|\xi|=k$, this identity reduces to \eqref{eq:circle}, and \eqref{eq:main} follows from Theorem~\ref{thm:universal}.
\end{proof}

Define the circular moments
\[
 M_n(\Omega;k)=\int_\Omega J_n(k|x|)e^{-in\arg x}\,dx,\qquad n\in\mathbb Z,
\]
where $J_n$ is the Bessel function of the first kind of order $n$. The Schiffer--Pompeiu
equivalence \cite{BST,Williams1976} has the following formulation in terms of these moments.

\begin{proposition}\label{prop:moments}
Assume $\Omega\subset\mathbb R^2$ is a bounded $C^2$ domain and
$\mathbb R^2\setminus\overline\Omega$ is connected. The three statements below are equivalent:
\begin{enumerate}[label=\textup{(\roman*)},nosep,leftmargin=2.2em]
\item there is a real nonconstant solution of \eqref{eq:pde}.
\item the zero-circle condition \eqref{eq:circle} holds.
\item $M_n(\Omega;k)=0$ for all $n\in\mathbb Z$.
\end{enumerate}
If a bounded Lipschitz domain admits a weak solution of \eqref{eq:pde}, then (ii) and (iii) hold.
\end{proposition}
\begin{proof}\phantomsection\label{pf-prop:moments}
The Fourier-transform step in the proof of Corollary~\ref{cor:schiffer} uses only
\eqref{eq:ext}, so any weak solution on a bounded Lipschitz domain obeys \eqref{eq:circle}.
This proves (i)$\Rightarrow$(ii). For $\theta\in\mathbb R$,
\[
 \widehat{\mathbf1_\Omega}(kn(\theta))=\sum_{n\in\mathbb Z}i^nM_n(\Omega;k)e^{in\theta},
\]
by substituting the Jacobi--Anger expansion \cite{DLMF} into the integral for
$\widehat{\mathbf1_\Omega}(kn(\theta))$ and integrating term by term (the series converges
uniformly on $\overline\Omega$). The equivalence of (ii) and (iii) follows by comparison of Fourier coefficients in $\theta$.

To prove (i) from (iii), solve \eqref{eq:ext} by setting
$V=k^2(\Gamma_k*\mathbf1_\Omega)$, using the fundamental solution
$\Gamma_k(x)=\frac{i}{4}H_0^{(1)}(k|x|)$ of $(\Delta+k^2)\Gamma_k=-\delta_0$. The convolution satisfies
$V=0$ on $\mathbb R^2\setminus\overline\Omega$. Fix a radius $R>\sup_{y\in\Omega}|y|$. For
$|x|>R$, we have
\[
 V(x)=\frac{ik^2}{4}\sum_{n\in\mathbb Z}M_n(\Omega;k)H_n^{(1)}(k|x|)e^{in\arg x}=0,
\]
where the series follows by expanding $H_0^{(1)}(k|x-y|)$ uniformly in $y\in\Omega$ by Graf's
addition theorem \cite{Watson} and integrating over $\Omega$. The equation $(\Delta+k^2)V=0$
holds on the connected open set $\mathbb R^2\setminus\overline\Omega$, so unique continuation
extends this vanishing to all of $\mathbb R^2\setminus\overline\Omega$. Both $\Gamma_k$ and
$\nabla\Gamma_k$ lie in $L^1_{\mathrm{loc}}(\mathbb R^2)$, since $|\Gamma_k(x)|=O(|\log|x||)$
and $|\nabla\Gamma_k(x)|=O(|x|^{-1})$ as $x\to 0$. On any bounded set, we may multiply $\Gamma_k$
by a smooth cutoff equal to $1$ on a sufficiently large ball to write $V$ and $\nabla V$ as
convolutions of $\mathbf1_\Omega$ with $L^1(\mathbb R^2)$ kernels. Continuity of translations
in $L^1(\mathbb R^2)$ then shows that $V$ belongs to $C^1(\mathbb R^2)$. Because $V=0$ outside
$\overline\Omega$, both $V$ and $\nabla V$ vanish on $\partial\Omega$. Put
$u=1+\operatorname{Re}V|_{\Omega}$. Since $(\Delta+k^2)(1+V)=0$ in $\Omega$, these boundary
conditions make $u$ a real solution of \eqref{eq:pde} with $c=1$. It is smooth in $\Omega$ and
belongs to $C^{1,\alpha}(\overline\Omega)$ for every $0<\alpha<1$, with
$u\in C^\infty(\overline\Omega)$ whenever $\partial\Omega$ is smooth (by elliptic boundary
regularity). The solution $u$ is nonconstant: for $k>0$, no nonzero constant satisfies
$(\Delta+k^2)u=0$, yet $u=1$ on $\partial\Omega$.
\end{proof}

The domain in a bounded convex zero-circle pair $(\Omega,k)$ lacks the Pompeiu property, since
$\int_{T\Omega}e^{ik\omega\cdot x}\,dx=0$ for every rigid motion $T$ and $\omega\in S^1$.
By Williams's theorem \cite{Williams}, $\partial\Omega$ is real-analytic, so it contains no
line segment and can be parametrized smoothly by arclength.

\begin{proposition}\label{prop:width}
For every bounded planar convex zero-circle pair $(\Omega,k)$,
\begin{equation}\label{eq:widthosc}
 \osc_{\T}w_\Omega<\frac{2\pi}{k}.
\end{equation}
When $\diam\Omega=1$, we have $k>2\pi$ and $1-2\pi/k<w_\Omega\le1$.
\end{proposition}
\begin{proof}\phantomsection\label{pf-prop:width}
Pick $\omega\in S^1$ and let $[a,b]=\{x\cdot\omega:x\in\overline\Omega\}$. Along
$\omega^\perp$, two graphs $u_+,u_-:(a,b)\to\mathbb R$ with $u_+>u_-$ bound $\Omega$ from
above and below, with $u_+$ concave and $-u_-$ concave by convexity of $\Omega$. The chord
length
\[
 g(v)=\mathcal H^1\bigl(\overline\Omega\cap\{x\cdot\omega=v\}\bigr)=u_+(v)-u_-(v)
\]
is positive and concave on $(a,b)$. For this $\omega$, Fubini's theorem turns
\eqref{eq:circle} into
\begin{equation}\label{eq:chordfourier}
 \int_a^b g(v)e^{ikv}\,dv=0.
\end{equation}
Put $m=(a+b)/2$ and $\ell=(b-a)/2=\tfrac12 w_\Omega(\omega)$. Starting from
\eqref{eq:chordfourier}, the change of variables $v=m+y$, followed by multiplication by
$e^{-ikm}$ and passage to the real part, gives
\begin{equation}\label{eq:cosine}
 E(y)=g(m+y)+g(m-y),\qquad \int_0^\ell E(y)\cos(ky)\,dy=0.
\end{equation}
On $(0,\ell)$, the function $E$ is positive and concave, and also nonincreasing
because $E'(y)=g'(m+y)-g'(m-y)\le0$ a.e.\ (as $g'$ is nonincreasing).

The derivative of $y\mapsto E(\ell y)$ is not piecewise constant on $(0,1)$.
Equivalently, $E$ is not piecewise affine with finitely many pieces on $(0,\ell)$.
If it were, the
nonnegative measure
\[
 -E''(y)=(-g'')(m+y)+(-g'')(m-y)
\]
would have finite support in $(0,\ell)$. Since each summand on the right is nonnegative,
$\operatorname{supp}(-g'')$ meets $(a,m)\cup(m,b)$ in only finitely many points, and adding at
most the point $m$ keeps $\operatorname{supp}(-g'')$ finite in $(a,b)$. From $-g''=(-u_+'')+u_-''$
with $-u_+''\ge0$ and $u_-''\ge0$, we get
$\operatorname{supp}(-u_+'')\cup\operatorname{supp}(u_-'')\subset\operatorname{supp}(-g'')$.
Both $-u_+''$ and $u_-''$ vanish on every open subinterval of
$(a,b)\setminus\operatorname{supp}(-g'')$. On any such subinterval, $u_+$ and $u_-$ are
affine, so $\partial\Omega$ contains line segments. This contradicts the real analyticity of $\partial\Omega$.

Set $f(y)=E(\ell y)$ for $y\in(0,1)$. The function $f$ is positive, concave, nonincreasing,
and integrable on $(0,1)$, and $f'$ is not piecewise constant. The preceding non-piecewise-affine argument verifies the non-exceptional derivative hypothesis in that formulation. By the P\'olya--Cho--Park zero theorem
\cite{Polya,ChoPark}, the cosine transform
$C(\xi)=\int_0^1 f(y)\cos(\xi y)\,dy$ satisfies $C(\xi)>0$ on $[0,\pi]$, has no zeros in
$\pi\mathbb Z$, and has a unique simple zero in each open interval $(j\pi,(j+1)\pi)$
($j\ge1$). Equation \eqref{eq:cosine} says $C(k\ell)=0$ with
$k\ell=\tfrac12 kw_\Omega(\omega)$. For every $\omega\in S^1$, there is an integer
$q(\omega)\ge1$ such that
\begin{equation*}
 q(\omega)\pi<\frac{k\,w_\Omega(\omega)}{2}<(q(\omega)+1)\pi.
\end{equation*}
The integer $q(\omega)$ does not depend on $\omega$, because $S^1$ is connected while
$\omega\mapsto w_\Omega(\omega)$ is continuous and misses $\frac{2\pi}{k}\mathbb Z$. Both $\min w_\Omega$
and $\max w_\Omega$ lie in the same open interval $\bigl(\frac{2\pi}{k}q,\frac{2\pi}{k}(q+1)\bigr)$. This proves the strict oscillation bound \eqref{eq:widthosc}. Since $\max_\T w_\Omega=\diam\Omega=D$,
we also have $kD>2\pi q\ge2\pi$. For $D=1$, this proves the stated width bound and implies
$\min_\T w_\Omega>1-2\pi/k\ge1/2$ when $k\ge4\pi$, and $\min_\T w_\Omega\to1$ along every
sequence of unit-diameter pairs with $k\to\infty$.
\end{proof}

Let $\Gamma=\partial Q$ be a smooth convex Jordan curve of length $P$, parametrized
counterclockwise by arclength $\gamma(s)$. Write its outer unit normal as $\nu(s)=n(\alpha(s))$, so
that the unit tangent is $\gamma'(s)=t(\alpha(s))$. Put $\eta=k^{-1}$ and $v_+=\max(v,0)$. Define the front and back boundary fluxes and the associated front energy measure by
\begin{align*}
 a(\theta,s)&=n(\theta)\cdot\nu(s)=\cos(\theta-\alpha(s)),\\
 J_\pm(\theta)&=\int_\Gamma(\pm a(\theta,s))_+
                   e^{ik n(\theta)\cdot\gamma(s)}\,ds,\qquad
 d\mu_{\Gamma,\eta}(\theta)=\frac{|J_+(\theta)|^2}{2\pi\eta}\,d\theta.
\end{align*}
Let
$\tau(\theta)=\theta+\pi$ denote the antipodal involution on $\T$, acting on functions by
pullback and on measures by pushforward $\tau_\#$.

\begin{lemma}\label{lem:sym}
If $(\Omega,k)$ satisfies the zero-circle condition \eqref{eq:circle} with boundary
$\Gamma=\partial\Omega$, then $J_+(\theta)=J_-(\theta)$ for all $\theta\in\T$. The
front energy measure is antipodally invariant:
\begin{equation}\label{eq:sym}
 |J_+(\theta+\pi)|^2=|J_+(\theta)|^2,\qquad
 \tau_\#\mu_{\Gamma,\eta}=\mu_{\Gamma,\eta}.
\end{equation}
\end{lemma}
\begin{proof}\phantomsection\label{pf-lem:sym}
The divergence theorem and \eqref{eq:circle} give
\[
 J_+(\theta)-J_-(\theta)
 =\int_\Gamma a(\theta,s)e^{ik n(\theta)\cdot\gamma(s)}\,ds
 =ik\int_\Omega e^{ikn(\theta)\cdot x}\,dx=0.
\]
The flux definitions imply $J_+(\theta+\pi)=\overline{J_-(\theta)}$.
Since $J_+=J_-$, the symmetry \eqref{eq:sym} follows.
\end{proof}

Let $S_Q$ be the surface-area measure of $Q$, obtained by pushing boundary
arclength forward under the almost everywhere defined outer normal map.
For smooth $\Gamma=\partial Q$, the measure satisfies
$\int_\T\psi\,dS_Q=\int_\Gamma\psi(\alpha(s))\,ds$.

Proposition~\ref{prop:width} controls the antipodally even part of $h_\Omega$.
For the odd part, we use the distributional identities \cite{Schneider}
\begin{equation}\label{eq:surface}
 (1+\partial_\theta^2)h_Q=S_Q,\qquad
 (1+\partial_\theta^2)w_Q=S_Q+\tau_\#S_Q.
\end{equation}
If $h_Q\in C^2(\T)$, then $dS_Q=(h_Q+h_Q'')\,d\theta$.
In general $S_Q$ may have a singular part. On the
space of signed Radon measures $\sigma$ on $\T$ of total mass zero, define the dual Lipschitz norm
\begin{equation*}
 \|\sigma\|_{\Lip^*}
   =\sup_{\Lip(\varphi)\le1}\left|\int_{\T}\varphi\,d\sigma\right|,
\end{equation*}
where $\Lip(\varphi)$ is computed with respect to geodesic distance on $\T$. Since $\sigma(\T)=0$,
an additive shift of $\varphi$ leaves the integral unchanged.

\begin{lemma}\label{lem:closure}
Let $\bar w_Q=2R_Q$ denote the mean width of $Q$. Every planar convex body $Q$ satisfies
\begin{equation}\label{eq:closure}
 \dH(Q,B_Q)\le \tfrac12\|w_Q-\bar w_Q\|_\infty
                +C\|S_Q-\tau_\#S_Q\|_{\Lip^*}
\end{equation}
for an absolute constant $C$.
\end{lemma}
\begin{proof}\phantomsection\label{pf-lem:closure}
Translate $Q$ so that $s(Q)=0$, and decompose $h=h_Q$ into its even and odd parts
$h_{\mathrm e}=(h+h\circ\tau)/2$ and $h_{\mathrm o}=(h-h\circ\tau)/2$. By \eqref{eq:perimeter},
\eqref{eq:steiner}, and \eqref{eq:surface},
\begin{equation*}
 h_{\mathrm e}-R_Q=\tfrac12(w_Q-\bar w_Q),\qquad
 (1+\partial_\theta^2)h_{\mathrm o}
       =\tfrac12(S_Q-\tau_\#S_Q),
\end{equation*}
and $h_{\mathrm o}$ has vanishing first harmonics because $s(Q)=0$, while $S_Q-\tau_\#S_Q$
automatically annihilates $\ker(1+\partial_\theta^2)=\operatorname{span}\{\cos\theta,\sin\theta\}$.
On the antipodally odd subspace with vanishing first harmonics,
$(1+\partial_\theta^2)^{-1}$ acts
by convolution with the periodic Green kernel
\begin{equation*}
 G(v)=\frac1{2\pi}
      \sum_{\substack{n\text{ odd}\\|n|\ge3}}\frac{e^{inv}}{1-n^2}.
\end{equation*}
For $0\le v\le\pi$, this kernel has the explicit expression
\[
 G(v)=\frac{(\pi-2v)\sin v-\cos v}{4\pi}.
\]
Extend it by evenness and the identity $G(v+\pi)=-G(v)$. The formula follows from
$(1+\partial_v^2)G=\tfrac12(\delta_0-\delta_\pi)-\pi^{-1}\cos v$ and the
vanishing of the first harmonics. The explicit expression shows that $G\in W^{1,\infty}(\T)$, and the convolution estimate reads
\[
 h_{\mathrm o}(\theta)=\frac12\int_{\T}G(\theta-v)\,
                         d(S_Q-\tau_\#S_Q)(v),\qquad
 \|h_{\mathrm o}\|_\infty\le \tfrac12\Lip(G)\|S_Q-\tau_\#S_Q\|_{\Lip^*}.
\]
The identity $\|h_{\mathrm e}-R_Q\|_\infty=\tfrac12\|w_Q-\bar w_Q\|_\infty$ and the inequality
$\dH(Q,B_Q)=\|h-R_Q\|_\infty\le\|h_{\mathrm e}-R_Q\|_\infty+\|h_{\mathrm o}\|_\infty$ prove
\eqref{eq:closure}.
\end{proof}

\subsection{Recovery of the surface-area measure}\label{sec:recovery}

For a zero-circle pair, \eqref{eq:sym} and \eqref{eq:closure} reduce the remaining estimate
to quantitative recovery of $S_\Omega$ from $\mu_{\partial\Omega,\eta}$.

\begin{proposition}\label{prop:recovery}
There exist absolute integers $A\ge1$ and $B\ge4$ and an absolute constant $c_*>0$ such that, for
every $w_0>0$, there are constants $C_{w_0}<\infty$ and $\eta_{w_0}>0$ depending only on $w_0$
with the following property. If $\Gamma=\partial Q$ is a smooth convex Jordan curve satisfying
\begin{equation}\label{eq:noncollapse}
                 \diam Q\le1,\qquad \min_\T w_Q\ge w_0,
\end{equation}
then, for every $\psi\in C^\infty(\T)$, every $0<\delta<1/8$, and every $0<\eta\le\eta_{w_0}$ with
$\eta^{1/4}\le c_*\delta$, we have
\begin{equation}\label{eq:recover}
 \left|\int_{\T}\psi\,d\mu_{\Gamma,\eta}
       -\int_\Gamma\psi(\alpha(s))\,ds\right|
 \le C_{w_0}\bigl(\|\psi\|_\infty\delta^{1/2}
                   +\delta^{-A}\|\psi\|_{C^B}\eta^{1/4}\bigr).
\end{equation}
For each fixed $\psi\in C(\T)$, we have
$\int_\T\psi\,d(\mu_{\partial Q,\eta}-S_Q)\to0$ as $\eta\downarrow0$,
uniformly over the class \eqref{eq:noncollapse}.
\end{proposition}

\begin{lemma}\label{lem:chordarc}
For every convex body $Q$ satisfying \eqref{eq:noncollapse}, let $d_\Gamma(s,t)$ denote the shorter
arclength along $\Gamma=\partial Q$ between $\gamma(s)$ and $\gamma(t)$. Then there exists
$c(w_0)>0$ such that
\begin{equation}\label{eq:chordarc}
   c(w_0)d_\Gamma(s,t)\le|\gamma(s)-\gamma(t)|\le d_\Gamma(s,t).
\end{equation}
\end{lemma}
\begin{proof}\phantomsection\label{pf-lem:chordarc}
The upper bound follows from the arclength parametrization.
For the lower bound, Steinhagen's planar inequality \cite{Schneider} gives an
inscribed disk of radius $r_0=w_0/3$. With an incenter at the origin, the inclusions $B_{r_0}(0)\subset Q\subset B_1(0)$ hold, so
$\Gamma$ is a radial graph $v\mapsto p(v)n(v)$ whose radial function $p$ is Lipschitz (since $1/p$
is the support function of the polar body). At almost every polar angle $v$, the distance from the
origin to the supporting line is $p^2/\sqrt{p^2+(p')^2}$. Since $p\le1$ and $B_{r_0}(0)\subset Q$,
we obtain
\[
  \frac{p^2}{\sqrt{p^2+(p')^2}}\ge r_0,\qquad
  \frac{ds}{dv}=\sqrt{p^2+(p')^2}\le\frac1{r_0}.
\]
If $\Delta\in[0,\pi]$ is the smaller polar angle subtended at the origin by $\gamma(s)$ and
$\gamma(t)$, the law of cosines and $p\ge r_0$ imply
$|\gamma(s)-\gamma(t)|\ge2r_0\sin(\Delta/2)\ge(2r_0/\pi)\Delta$. Integrate $ds/dv\le
r_0^{-1}$ over the shorter angular arc to obtain $d_\Gamma(s,t)\le\Delta/r_0$. This proves
\eqref{eq:chordarc} with $c(w_0)=2r_0^2/\pi$.
\end{proof}

The lifted normal angle $\alpha$ is nondecreasing along $\Gamma$. The total turning and length satisfy
\begin{equation}\label{eq:turn}
             \int_\Gamma d\alpha=2\pi,\qquad \pi w_0\le P\le\pi.
\end{equation}

\begin{lemma}\label{lem:turncut}
Given $0<r<P/20$ and $0<\varepsilon<1$ for a smooth convex Jordan curve $\Gamma$ of length $P$,
there exists a smooth $P$-periodic cutoff $g:\mathbb R\to[0,1]$ satisfying
\begin{equation}\label{eq:goodcut}
 |\{s\in\mathbb R/P\mathbb Z:g(s)\ne1\}|\le Cr/\varepsilon,\qquad
 \|\partial_s^j g\|_\infty\le C_j r^{-j}\quad(j\ge1),
\end{equation}
such that whenever $g(s)>0$ and $g(t)>0$ and $d_\Gamma(s,t)\le2r$, the shorter boundary arc between
$s$ and $t$ turns by at most $\varepsilon$.
\end{lemma}
\begin{proof}\phantomsection\label{pf-lem:turncut}
Call a point $s\in\mathbb R/P\mathbb Z$ \emph{marked} if the open arclength interval $(s-4r,s+4r)$
carries $d\alpha$-measure greater than $\varepsilon$. By \eqref{eq:turn}, any maximal pairwise
disjoint subcollection of such intervals has cardinality at most $2\pi/\varepsilon$. Every
marked interval intersects one of these disjoint intervals of equal length. Dilate each selected
interval by a factor of $3$ to cover all marked centers, then enlarge by a further fixed multiple of $r$.
The resulting open set has total measure at most $Cr/\varepsilon$. Convolve the indicator of its
complement with a smooth mollifier at scale $r$ to obtain a function
$g\in C^\infty(\mathbb R/P\mathbb Z;[0,1])$ vanishing on a neighborhood of all marked centers,
equal to $1$ outside a further $r$-neighborhood, and obeying \eqref{eq:goodcut}.
If the shorter arc between $s$ and $t$ has length $d_\Gamma(s,t)\le2r$
and turns by more than $\varepsilon$, it is contained in $(s-4r,s+4r)$.
Thus $s$ is marked and $g(s)=0$.
\end{proof}

Set $\Phi(\theta,s)=n(\theta)\cdot\gamma(s)$ and define on $\Gamma$ the oscillatory integral
operator
\begin{equation}\label{eq:operator}
 (T_\eta f)(\theta)=(2\pi\eta)^{-1/2}
       \int_\Gamma e^{i\Phi(\theta,s)/\eta}\,a(\theta,s)_+ f(s)\,ds,
\end{equation}
so that $\mu_{\Gamma,\eta}$ has Lebesgue density $|(T_\eta 1)(\theta)|^2$. Direct differentiation
gives
\begin{equation}\label{eq:mixed}
       \Phi_s(\theta,s)=\sin(\theta-\alpha(s)),\qquad
       \Phi_{\theta s}(\theta,s)=\cos(\theta-\alpha(s))=a(\theta,s).
\end{equation}
Along the outward stationary locus $\theta=\alpha(s)$, the mixed derivative $\Phi_{\theta s}$ equals
$1$. At glancing directions ($\theta-\alpha(s)\equiv\pm\pi/2$) both $\Phi_{\theta s}$ and
the cutoff amplitude $a_+$ vanish to first order. We use this vanishing in an $L^2$ estimate related to the operator van der Corput
lemma of Phong and Stein \cite{PhongStein}.

\begin{lemma}\label{lem:strip}
Fix $0<c_0<C_0$ and $0<\sigma\le1$, and let $b_\sigma(\theta,s)$ be a smooth amplitude supported on
a single lifted front branch where $c_0\sigma\le a(\theta,s)\le C_0\sigma$ (near glancing, the two
front branches are separated by the sign of $\sin(\theta-\alpha(s))$). Assume that
\[
       |\partial_\theta^j b_\sigma(\theta,s)|\le A_j\sigma^{1-j}
                  \qquad (0\le j\le2).
\]
Then the operator $T_{\sigma,\eta}$ obtained by replacing $a_+$ with $b_\sigma$ in
\eqref{eq:operator} satisfies
\begin{equation*}
 \|T_{\sigma,\eta}\|_{L^2(ds)\to L^2(d\theta)}\le C\sigma^{1/2},
\end{equation*}
where $C$ depends only on $(c_0,C_0,A_0,A_1,A_2)$, uniformly over all smooth convex curves $\Gamma$
and all $\eta>0$.
\end{lemma}
\begin{proof}\phantomsection\label{pf-lem:strip}
Rescale the amplitude to $b=b_\sigma/\sigma$ and factor out $(2\pi\eta)^{-1/2}\sigma$ so that
$T_{\sigma,\eta}=(2\pi\eta)^{-1/2}\sigma U$, where $U$ has amplitude $b$. It suffices to prove
$\|U^*U\|_{L^2\to L^2}\le C\eta/\sigma$. Partition $\Gamma$ into at most five arcs on each of which $\alpha$ varies by at
most $\pi/2$. The angular lifts are consistent on each arc, and the triangle inequality reduces the estimate to one arc.

For $s,t$ on one such arc, the integral kernel of $U^*U$ is
\begin{align*}
 L(s,t)&=\int_{\T} e^{i\Psi(\theta;s,t)/\eta}\,
                       q(\theta;s,t)\,d\theta,\\
 \Psi(\theta;s,t)&=\Phi(\theta,t)-\Phi(\theta,s),\qquad
 q(\theta;s,t)=\overline{b(\theta,s)}\,b(\theta,t).
\end{align*}
On $\supp q(\cdot;s,t)$, both endpoint incidence angles $\theta-\alpha(s)$ and $\theta-\alpha(t)$
lie in the same lifted open half-circle $(-\pi/2,\pi/2)$. By monotonicity of $\alpha$, the same holds for
$\theta-\alpha(v)$ for every intermediate point $v$ between $s$ and $t$. Concavity of $\cos$ on
$[-\pi/2,\pi/2]$ ensures that $a(\theta,v)$ attains its minimum over $v\in[s,t]$ at one of the
endpoints. Thus $a(\theta,v)\ge c_0\sigma$ throughout $[s,t]$.
Integrate \eqref{eq:mixed} to obtain
\begin{equation}\label{eq:stripder}
 |\Psi_\theta(\theta;s,t)|=\left|\int_s^t a(\theta,v)\,dv\right|
                \ge c_0\sigma|t-s|,\qquad
 |\partial_\theta^j\Psi_\theta(\theta;s,t)|\le |t-s|\quad (j\ge1).
\end{equation}
The amplitude satisfies $|\partial_\theta^j q|\le C_j\sigma^{-j}$ for $0\le j\le2$, and the $\theta$-support of
$q(\cdot;s,t)$ on the selected branch has measure $O(\sigma)$ (by the nonvanishing derivative of
$\cos$ near $\pm\pi/2$ for small $\sigma$, and trivially for $\sigma$ bounded away from zero).

The direct bound is $|L(s,t)|\le C\sigma$. For $s\ne t$, two integrations by parts in
$\theta$ via the transpose of $(\eta/(i\Psi_\theta))\partial_\theta$ have no boundary terms. The remaining terms are
bounded by linear combinations of
\[
 \frac{|q_{\theta\theta}|}{|\Psi_\theta|^2},\quad
 \frac{|q_\theta\Psi_{\theta\theta}|}{|\Psi_\theta|^3},\quad
 \frac{|q\Psi_{\theta\theta\theta}|}{|\Psi_\theta|^3},\quad
 \frac{|q|\,|\Psi_{\theta\theta}|^2}{|\Psi_\theta|^4},
\]
each of which is bounded by $C\sigma^{-4}|t-s|^{-2}$ thanks to \eqref{eq:stripder}. After multiplication by
$\eta^2$ and the $O(\sigma)$ support length, the bound is
\begin{equation}\label{eq:schurstrip}
 |L(s,t)|\le C\sigma
       \min\left\{1,\left(\frac{\eta}{\sigma^2|t-s|}\right)^2\right\}.
\end{equation}
Integrate \eqref{eq:schurstrip} with the substitution $v=\sigma^2(t-s)/\eta$ to obtain
\[
 \sup_s\int|L(s,t)|\,dt+\sup_t\int|L(s,t)|\,ds
    \le C\frac{\eta}{\sigma}\int_{\mathbb R}\min\{1,|v|^{-2}\}\,dv
    \le C'\frac{\eta}{\sigma}.
\]
Schur's test implies $\|U^*U\|\le C'\eta/\sigma$. The prefactor
$(2\pi\eta)^{-1/2}\sigma$ converts this into $\|T_{\sigma,\eta}\|\le C\eta^{-1/2}\sigma(\eta/\sigma)^{1/2}=
C\sigma^{1/2}$.
\end{proof}

Fix a smooth cutoff $\chi:[0,\infty)\to[0,1]$ vanishing on $[0,1]$ and equal to
$1$ on $[2,\infty)$, and define for $0<\delta<1/8$ the glancing-truncated amplitude
\begin{equation*}
 \chi_\delta(v)=\chi(v/\delta),\qquad
 A_\delta(v)=v_+\chi_\delta(v_+),\qquad
 a_\delta(\theta,s)=A_\delta(a(\theta,s)).
\end{equation*}
Denote by $T_{\delta,\eta}$ the operator \eqref{eq:operator} with $a_+$ replaced by $a_\delta$. Then
\begin{equation}\label{eq:truncation}
 \|T_\eta-T_{\delta,\eta}\|_{L^2\to L^2}\le C\delta^{1/2},\qquad
 \|T_\eta\|_{L^2\to L^2}+\|T_{\delta,\eta}\|_{L^2\to L^2}\le C,
\end{equation}
with an absolute constant $C$. Decompose $a_+$ dyadically into smooth pieces at scales
$\sigma=2^{-j}$ ($j\ge0$) using a partition of unity on $(0,1]$. Each piece $(1-\chi_\delta(a_+))a_+$
at scale $\sigma\lesssim\delta$ satisfies the derivative hypotheses of Lemma~\ref{lem:strip}
because $|\partial_\theta^m a(\theta,s)|\le1$ for all $m\ge0$. Separate the two glancing signs of
$\sin(\theta-\alpha(s))$ on small strips (and use finitely many angular patches on $O(1)$ strips).
Lemma~\ref{lem:strip} and the triangle inequality give
\[
 \|T_\eta-T_{\delta,\eta}\|\le C\sum_{2^{-j}\le2\delta}2^{-j/2}\le C'\delta^{1/2},
 \qquad \|T_\eta\|\le C\sum_{j\ge0}2^{-j/2}\le C',
\]
which proves \eqref{eq:truncation}.

For $t=s+u$, define the average tangent
\begin{equation*}
 d(s,u)=
 \begin{cases}
   \dfrac{\gamma(s+u)-\gamma(s)}{u},&u\ne0,\\[4pt]
   t(\alpha(s)),&u=0.
 \end{cases}
\end{equation*}
Then $\Phi(\theta,s+u)-\Phi(\theta,s)=uF_u(\theta)$ identically, where
$F_u(\theta)=n(\theta)\cdot d(s,u)$. The change of variable $\xi=F_u(\theta)$ makes the phase linear in $\xi$.

\begin{lemma}\label{lem:coordinate}
For each integer $m\ge0$ there exist constants $c_m,C_m>0$ and integers $A_m,B_m\ge1$ such that the
following holds whenever $0<\delta<1/8$ and
\begin{equation}\label{eq:chordclose}
 |d(s,u)-t(\alpha(s))|+|\nu(s+u)-\nu(s)|\le\varepsilon\le c_m\delta.
\end{equation}
On the lifted front interval supporting $a_\delta(\cdot,s)a_\delta(\cdot,s+u)$, the map
$\theta\mapsto F_u(\theta)$ is strictly increasing with $F'_u(\theta)\ge\delta/2$. Writing
$\Theta_u$ for its inverse, define the pushforward density (extended by zero outside the image)
\begin{equation*}
 B(s,u,\xi)=
 \left.\frac{\psi(\theta)a_\delta(\theta,s)a_\delta(\theta,s+u)}
                   {|t(\theta)\cdot d(s,u)|}\right|_{\theta=\Theta_u(\xi)}.
\end{equation*}
Then
\begin{equation}\label{eq:stabilityB}
 \bigl\|\partial_\xi^m\bigl(B(s,u,\cdot)-B(s,0,\cdot)\bigr)\bigr\|_\infty
       \le C_m\delta^{-A_m}\|\psi\|_{C^{B_m}}\varepsilon.
\end{equation}
\end{lemma}
\begin{proof}\phantomsection\label{pf-lem:coordinate}
Abbreviate $\nu_0=\nu(s)$ and $d_0=t(\alpha(s))$. On $\supp a_\delta(\cdot,s)$ we have
$n(\theta)\cdot\nu_0\ge\delta$, so \eqref{eq:chordclose} implies
\[
 F'_u(\theta)=t(\theta)\cdot d(s,u)
     =t(\theta)\cdot d_0+O(\varepsilon)
     =n(\theta)\cdot\nu_0+O(\varepsilon)\ge\frac\delta2
\]
for $c_m$ sufficiently small. Enlarge the domain to the open front arc where
$n(\theta)\cdot\nu_0>\delta/2$. The bound $F'\ge\delta/4$ holds along the entire linear homotopy
$(d_\lambda,\nu_\lambda)=(1-\lambda)(d_0,\nu_0)+\lambda(d(s,u),\nu(s+u))$ ($\lambda\in[0,1]$), while
the amplitude
\[
 H_\lambda(\theta)=\psi(\theta)A_\delta(n(\theta)\cdot\nu_0)
                       A_\delta(n(\theta)\cdot\nu_\lambda)
\]
stays compactly supported inside this arc. Write $F_\lambda(\theta)=n(\theta)\cdot d_\lambda$ and
$\mathcal P_\lambda H=(H/F'_\lambda)\circ F_\lambda^{-1}$ for the pushforward density on $\mathbb R$.
Differentiate against a smooth test function to obtain the transport formula
\[
 \partial_\lambda(\mathcal P_\lambda H_\lambda)
 =\mathcal P_\lambda(\partial_\lambda H_\lambda)
   -\partial_\xi\mathcal P_\lambda\bigl((\partial_\lambda F_\lambda)H_\lambda\bigr).
\]
In the $\theta$-variable, $\partial_\xi$ acts as $(F'_\lambda)^{-1}\partial_\theta$. Every
$\theta$-derivative of $\partial_\lambda F_\lambda=n(\theta)\cdot(d(s,u)-d_0)$ is $O(\varepsilon)$,
and $\partial_\lambda H_\lambda$ carries a factor of $\nu(s+u)-\nu_0=O(\varepsilon)$. Derivatives of $A_\delta$ and negative powers of $F'_\lambda\ge\delta/4$ contribute at most finite
powers of $\delta^{-1}$ at each order. Because $H_\lambda$ vanishes near the arc endpoints, zero
extension introduces no boundary singularities. Integration from $\lambda=0$ to $\lambda=1$ proves
\eqref{eq:stabilityB}.
\end{proof}

At $u=0$, we have $F_0(\theta)=\sin(\theta-\alpha(s))=\xi$. Set $b(\xi)=\sqrt{1-\xi^2}$ on
$(-1,1)$. The unperturbed density $B_0(s,\xi)=B(s,0,\xi)$ is
\begin{equation}\label{eq:Bzero}
 B_0(s,\xi)=\psi\bigl(\alpha(s)+\arcsin\xi\bigr)\,
                   b(\xi)\chi_\delta(b(\xi))^2,\qquad
 B_0(s,0)=\psi(\alpha(s)).
\end{equation}
This density is smooth and supported in
$[-\sqrt{1-\delta^2},\sqrt{1-\delta^2}]\Subset(-1,1)$.

\begin{lemma}\label{lem:polynomial}
Given an integer $N\ge4$, there exist integers $A_N,B_N\ge1$ and constants $C_N,c_N^*>0$ depending
only on $N$ and $\chi$ such that, setting $H_N=\delta^{-A_N}\|\psi\|_{C^{B_N}}$, the following
three estimates hold for $0<\delta<1/8$:
\begin{enumerate}[label=\textup{(\roman*)},leftmargin=2.2em]
\item \emph{Separated endpoints.} For $s\ne t$ with $z=\gamma(t)-\gamma(s)$, define
\begin{equation}\label{eq:pairkernel}
 K_\eta(s,t)=\frac1{2\pi\eta}\int_{\T}e^{in(\theta)\cdot z/\eta}
                  \psi(\theta)a_\delta(\theta,s)a_\delta(\theta,t)\,d\theta.
\end{equation}
If $|t(\theta)\cdot z|\ge c\delta|z|$ on the integrand support and
$c_1d_\Gamma(s,t)\le|z|\le d_\Gamma(s,t)$, then
\begin{equation}\label{eq:polyfar}
 |K_\eta(s,t)|\le C_{N,c,c_1}H_N\,\eta^{N-1}d_\Gamma(s,t)^{-N}.
\end{equation}

\item \emph{Nearby endpoints.} If \eqref{eq:chordclose} holds with $\varepsilon\le c_N^*\delta$,
then for $0\le j\le N$,
\begin{equation}\label{eq:polynear}
 \|\partial_\xi^j(B(s,u,\cdot)-B_0(s,\cdot))\|_\infty\le C_NH_N\varepsilon,\qquad
 \|\partial_\xi^j B_0(s,\cdot)\|_\infty\le C_NH_N.
\end{equation}

\item \emph{Frozen kernel moments.} The inverse Fourier kernel
\[
 K_{0,\eta}(s,u)=\frac1{2\pi\eta}
                  \int_{\mathbb R}e^{iu\xi/\eta}B_0(s,\xi)\,d\xi
\]
satisfies, for every $s$ and every $r>0$,
\begin{align}
  \int_{\mathbb R}|K_{0,\eta}(s,u)|\,du&\le C_N H_N,\nonumber\\
  \int_{\mathbb R}|u|\,|K_{0,\eta}(s,u)|\,du&\le C_N H_N\,\eta,\label{eq:moments}\\
  \int_{|u|\ge r}|K_{0,\eta}(s,u)|\,du
       &\le C_N H_N(\eta/r)^{N-1}.\nonumber
\end{align}
\end{enumerate}
\end{lemma}
\begin{proof}\phantomsection\label{pf-lem:polynomial}
For (i), set $\phi(\theta)=n(\theta)\cdot z$ and integrate \eqref{eq:pairkernel} by parts $N$ times
in $\theta$ using $(\eta/(i\phi'))\partial_\theta$. On the integrand support, $|\phi'|\ge c\delta|z|$
while $|\partial_\theta^m\phi|\le|z|$ for all $m\ge1$. Each integration gains a factor
$\eta(\delta|z|)^{-1}$ up to bounded powers of $\delta^{-1}$ coming from cutoff and quotient
derivatives, while at most $N$ derivatives fall on $\psi$. These bounds, the $(2\pi\eta)^{-1}$
prefactor, and $|z|\ge c_1d_\Gamma(s,t)$ prove \eqref{eq:polyfar}.

For (ii), the difference bound follows from Lemma~\ref{lem:coordinate} applied through
order $N$. The bound on $B_0$ follows from \eqref{eq:Bzero} because $b(\xi)\ge\delta$
throughout $\supp\chi_\delta\circ b$. On this support, all derivatives of $b(\xi)$ and $\arcsin\xi$ are bounded
by powers of $\delta^{-1}$.

For (iii), set $v=u/\eta$. With our Fourier convention,
$\eta K_{0,\eta}(s,\eta v)=(2\pi)^{-1}\widehat{B_0}(s,v)$.
Use the compact support of $B_0$ and the derivative bounds in (ii) to integrate
by parts $N$ times for $|v|>1$ and obtain
\[
 |\eta K_{0,\eta}(s,\eta v)|\le C_NH_N(1+|v|)^{-N}.
\]
Since $N\ge4$, we may integrate this bound against $1$ and $|v|$, and over $|v|\ge r/\eta$.
After rescaling to $u=\eta v$, these integrals prove the three estimates in \eqref{eq:moments}.
\end{proof}

\begin{proof}[Proof of Proposition~\ref{prop:recovery}]\phantomsection\label{pf-prop:recovery}
For a bounded operator $T:L^2(\Gamma)\to L^2(\T)$, set
\[
 \mathcal E_\psi(T,f)=\int_\T\psi(\theta)|(Tf)(\theta)|^2\,d\theta,
\]
so that $\mathcal E_\psi(T_\eta,1)=\int_\T\psi\,d\mu_{\Gamma,\eta}$. By \eqref{eq:truncation} and
$P\le\pi$, replacing $T_\eta$ by $T_{\delta,\eta}$ incurs an error bounded by
\[
 |\mathcal E_\psi(T_\eta,1)-\mathcal E_\psi(T_{\delta,\eta},1)|
 \le \|\psi\|_\infty\,\|(T_\eta-T_{\delta,\eta})1\|_2
                  \bigl(\|T_\eta1\|_2+\|T_{\delta,\eta}1\|_2\bigr)
 \le C\|\psi\|_\infty\delta^{1/2}.
\]
Fix $N=4$ in Lemma~\ref{lem:polynomial}, set $A=A_4$ and $B=\max\{4,B_4\}$, and write
$H=\delta^{-A}\|\psi\|_{C^B}$. Introduce the arclength and turning scales
\begin{equation}\label{eq:rtimes}
                      r=\eta^{3/4},\qquad \varepsilon=\eta^{1/4}.
\end{equation}
Choose $\eta_{w_0}$ small enough that $r=\eta^{3/4}<P/20$.
This is possible because $P\ge\pi w_0$. Let $g$ be the turning cutoff
supplied by Lemma~\ref{lem:turncut} at parameters $(r,\varepsilon)$. By
\eqref{eq:truncation} and \eqref{eq:goodcut},
\begin{equation*}
 \|T_{\delta,\eta}(1-g)\|_2\le C\|1-g\|_{L^2(\Gamma)}
                        \le C(r/\varepsilon)^{1/2}=C\eta^{1/4},
\end{equation*}
so replacing the constant input $1$ by $g$ changes $\mathcal E_\psi(T_{\delta,\eta},\cdot)$ by at
most $C\|\psi\|_\infty\eta^{1/4}$. The remaining term is the double boundary integral
\begin{equation}\label{eq:Eg}
 E_g=\mathcal E_\psi(T_{\delta,\eta},g)
    =\int_\Gamma\int_\Gamma g(s)g(t)K_\eta(s,t)\,dt\,ds.
\end{equation}

We split \eqref{eq:Eg} into the off-diagonal region $d_\Gamma(s,t)>r$ and the near-diagonal region
$d_\Gamma(s,t)\le r$. Suppose first that $d_\Gamma(s,t)>r$, and write $e=z/|z|$ with
$z=\gamma(t)-\gamma(s)$. Convexity of $Q$ implies that the chord lies inside $Q$, so its inner
products with the outer normals at the endpoints satisfy
\[
                  e\cdot\nu(s)\le0,\qquad e\cdot\nu(t)\ge0.
\]
On the integrand support of $K_\eta(s,t)$, both $n(\theta)\cdot\nu(s)\ge\delta$ and
$n(\theta)\cdot\nu(t)\ge\delta$. If $n(\theta)\cdot e\ge0$, let $\beta,\gamma_0\in(-\pi,\pi]$ be
the signed angles from $n(\theta)$ to $e$ and $\nu(s)$, respectively. They satisfy $|\beta|\le\pi/2$ and
$|\gamma_0|\le\arccos\delta$. The condition $e\cdot\nu(s)\le0$ gives
$|\beta-\gamma_0|\ge\pi/2$. Since $|\gamma_0|\le\arccos\delta$, we obtain
\[
  |\beta|\ge \frac\pi2-|\gamma_0|\ge\arcsin\delta,\qquad
  |t(\theta)\cdot e|=|\sin\beta|\ge\delta.
\]
If $n(\theta)\cdot e<0$, apply the same argument to $(-e,\nu(t))$. In either case,
\begin{equation}\label{eq:angularlower}
            |\partial_\theta(n(\theta)\cdot z)|=|t(\theta)\cdot z|\ge\delta|z|.
\end{equation}
From \eqref{eq:angularlower}, Lemma~\ref{lem:chordarc}, and \eqref{eq:polyfar} (for $N=4$), we obtain
\[
       |K_\eta(s,t)|\le C_{w_0}H\eta^3 d_\Gamma(s,t)^{-4},
\]
and integration over $d_\Gamma(s,t)>r$ gives
\[
 \sup_s\int_{d_\Gamma(s,t)>r}|K_\eta(s,t)|\,dt
     \le 2C_{w_0}H\eta^3\int_r^{P/2}v^{-4}\,dv
     \le C'_{w_0}H(\eta/r)^3.
\]
Since $P\le\pi$ and $0\le g\le1$, the off-diagonal contribution to $E_g$ is $O_{w_0}(H(\eta/r)^3)$.

Consider next the near-diagonal region $t=s+u$ with $|u|\le r$. Whenever $g(s)g(s+u)\ne0$,
Lemma~\ref{lem:turncut} ensures that the intervening arc turns by at most $\varepsilon$, so
\[
 |\nu(s+u)-\nu(s)|\le\varepsilon,\qquad
 |d(s,u)-t(\alpha(s))|
 =\left|\frac1u\int_s^{s+u}
         \bigl(t(\alpha(v))-t(\alpha(s))\bigr)\,dv\right|\le\varepsilon.
\]
Choose $c_*=c_4^*/2$ so that $2\varepsilon=2\eta^{1/4}\le c_4^*\delta$.
Lemma~\ref{lem:coordinate} and \eqref{eq:polynear} apply. With
$K_\eta(s,s+u)=(2\pi\eta)^{-1}\int_{\mathbb R}e^{iu\xi/\eta}B(s,u,\xi)\,d\xi$, set
$K_{\mathrm{err}}(s,s+u)=K_\eta(s,s+u)-K_{0,\eta}(s,u)$. The direct estimate for $|u|\le\eta$
and two integrations by parts for $\eta<|u|\le r$ give
\[
 |K_{\mathrm{err}}(s,s+u)|\le C H\varepsilon
 \begin{cases}
       \eta^{-1}, & |u|\le\eta,\\
       \eta\,|u|^{-2}, & \eta<|u|\le r,
 \end{cases}
\]
whose integral over $|u|\le r$ is bounded by $CH\varepsilon\bigl(2+2\eta\int_\eta^r v^{-2}\,dv\bigr)
\le4CH\varepsilon$. We extend the remaining integral $\int_{|u|\le r}K_{0,\eta}(s,u)g(s+u)\,du$ to
all $u\in\mathbb R$ (with $g$ extended $P$-periodically). The error is $O(H(\eta/r)^3)$ by the
tail bound in \eqref{eq:moments}. Fourier inversion gives
\[
          \int_{\mathbb R}K_{0,\eta}(s,u)\,du
                    =B_0(s,0)=\psi(\alpha(s)),
\]
and the first-moment bound in \eqref{eq:moments} with $\|g'\|_\infty\le C/r$ implies
\begin{align*}
 \left|\int_{\mathbb R}K_{0,\eta}(s,u)g(s+u)\,du
              -\psi(\alpha(s))g(s)\right|
 &\le \|g'\|_\infty\int_{\mathbb R}|u|\,|K_{0,\eta}(s,u)|\,du
 \\[-2pt]&\le CH\,\frac\eta r.
\end{align*}
Multiply by $g(s)$ and integrate over $s\in\Gamma$. The near- and off-diagonal
estimates give
\begin{equation*}
 \left| E_g-\int_\Gamma g(s)^2\psi(\alpha(s))\,ds\right|
       \le C_{w_0}H\bigl(\varepsilon+\eta/r+(\eta/r)^3\bigr).
\end{equation*}
We replace $g(s)^2$ by $1$ in the target integral with error at most
$2\|\psi\|_\infty|\{g\ne1\}|\le C\|\psi\|_\infty(r/\varepsilon)=C\|\psi\|_\infty\eta^{1/2}$. With
our choice \eqref{eq:rtimes}, the error rates $(r/\varepsilon)^{1/2}$, $\varepsilon$, and $\eta/r$
all equal $\eta^{1/4}$, so restoring the glancing-cutoff error $C\|\psi\|_\infty\delta^{1/2}$
completes the proof of \eqref{eq:recover}. Uniform weak convergence for $\psi\in C^\infty(\T)$
follows by sending $\eta\downarrow0$ at fixed $\delta$ and then $\delta\downarrow0$. Uniform boundedness
of $\mu_{\Gamma,\eta}(\T)=\|T_\eta1\|_2^2\le CP\le C\pi$ and $S_Q(\T)=P\le\pi$ extends the limit to
every $\psi\in C(\T)$ by uniform approximation.
\end{proof}

\subsection{Stability and spectral isolation}\label{sec:closure}

\begin{lemma}\label{lem:rate}
There exists an absolute exponent $\beta_0>0$ such that for every $w_0>0$, there are constants
$C_{w_0}<\infty$ and $\eta'_{w_0}>0$ for which every smooth convex zero-circle domain $\Omega$
obeying \eqref{eq:noncollapse} with $\eta=k^{-1}\le\eta'_{w_0}$ satisfies
\begin{equation}\label{eq:oddrate}
        \|S_\Omega-\tau_\#S_\Omega\|_{\Lip^*}\le C_{w_0}\eta^{\beta_0}.
\end{equation}
\end{lemma}
\begin{proof}\phantomsection\label{pf-lem:rate}
Abbreviate $S=S_\Omega$ and $\mu=\mu_{\partial\Omega,\eta}$. By \eqref{eq:turn} and
\eqref{eq:truncation}, both measures have uniformly bounded total mass:
\[
 S(\T)=P(\Omega)\le\pi,\qquad
 \mu(\T)=\|T_\eta1\|_2^2\le C\|1\|_{L^2(\partial\Omega)}^2=C P(\Omega)\le C\pi.
\]
Fix any test function $\varphi$ on $\T$ with $\varphi(0)=0$ and $\Lip(\varphi)\le1$, so
$\|\varphi\|_\infty\le\pi$. Convolve $\varphi$ on $\T$ with a smooth approximate identity at
angular scale $\zeta\in(0,1)$ to obtain smooth functions $\varphi_\zeta$ satisfying
\begin{equation*}
 \|\varphi-\varphi_\zeta\|_\infty\le C\zeta,\qquad
 \|\varphi_\zeta\|_\infty\le\pi,\qquad
 \|\varphi_\zeta\|_{C^B}\le C\zeta^{1-B},
\end{equation*}
since one derivative may be placed on $\varphi\in W^{1,\infty}(\T)$. Because antipodal invariance
\eqref{eq:sym} gives $\int_\T\varphi\,d\mu=\int_\T(\varphi\circ\tau)\,d\mu$ and convolution on $\T$
commutes with $\tau$, we can write
\[
 \int_\T\varphi\,d(S-\tau_\# S)
   =\int_\T\varphi\,d(S-\mu)-\int_\T(\varphi\circ\tau)\,d(S-\mu).
\]
Replace $\varphi$ and $\varphi\circ\tau$ by $\varphi_\zeta$ and $\varphi_\zeta\circ\tau$. The total-mass bounds control the
error by $O(\zeta)$, and Proposition~\ref{prop:recovery} applied to both
smooth tests gives
\begin{equation}\label{eq:scalebalance}
 \left|\int_\T\varphi\,d(S-\tau_\#S)\right|
 \le C_{w_0}\bigl(\zeta+\delta^{1/2}
                    +\delta^{-A}\zeta^{1-B}\eta^{1/4}\bigr)
\end{equation}
whenever $\eta^{1/4}\le c_*\delta$ and $\eta\le\eta_{w_0}$. For the choice
\[
 \beta_0=\frac1{8(2A+B)},\qquad \zeta=\eta^{\beta_0},
 \qquad\delta=\eta^{2\beta_0},
\]
we have $2\beta_0<1/4$, so $\eta^{1/4}\le c_*\delta$ holds for $\eta$ sufficiently small, while the
exponent in the third term of \eqref{eq:scalebalance} is
$\frac14-(2A+B-1)\beta_0>\frac18>\beta_0$. Take the supremum over $\varphi$ to obtain
\eqref{eq:oddrate}.
\end{proof}

\begin{proof}[Proof of Theorem~\ref{thm:universal}]\phantomsection\label{pf-thm:universal}
Translation and scaling give a unit-diameter zero-circle pair $(\widetilde\Omega,K)$ with
$\delta_0(\Omega)=\dH(\widetilde\Omega,B_{\widetilde\Omega})$.
Assume $K\ge\max\{4\pi,1/\eta'_{1/2}\}$. By Proposition~\ref{prop:width}, $\widetilde\Omega$ satisfies
\eqref{eq:noncollapse} with $w_0=1/2$ and $\|w_{\widetilde\Omega}-\bar w_{\widetilde\Omega}\|_\infty<
2\pi/K$. Williams's theorem \cite{Williams} ensures that $\partial\widetilde\Omega$ is smooth.
Lemmas~\ref{lem:closure} and \ref{lem:rate} (with $w_0=1/2$ fixed) imply
\[
                  \delta_0(\Omega)=\dH(\widetilde\Omega,B_{\widetilde\Omega})
                  \le \frac\pi K+CK^{-\beta_0}.
\]
Set $\beta=\min\{1,\beta_0\}=\beta_0$.
\end{proof}

\begin{corollary}\label{cor:ceiling}
Let $\Omega$ be a bounded convex planar domain that is not a disk.
Every zero-circle frequency $k$ of $\Omega$ satisfies
\begin{equation}\label{eq:ceiling}
                    kD\le\max\bigl\{K_*,(C/\delta_0(\Omega))^{1/\beta}\bigr\}.
\end{equation}
$\Omega$ has only finitely many zero-circle frequencies and weak Schiffer eigenvalues.
\end{corollary}
\begin{proof}\phantomsection\label{pf-cor:ceiling}
Since $\delta_0(\Omega)>0$, rearranging \eqref{eq:main} for $kD\ge K_*$ gives
\eqref{eq:ceiling}. Fix any unit vector $\omega\in S^1$. The entire
function $z\mapsto\int_\Omega e^{iz\omega\cdot x}\,dx$ takes the positive value $|\Omega|$ at $z=0$
and has only finitely many real zeros in the compact frequency interval determined by
\eqref{eq:ceiling}. The Fourier-transform argument in the proof of Corollary~\ref{cor:schiffer} shows that every weak Schiffer frequency $k$ belongs
to this finite zero set.
\end{proof}

The translation--rotation argument in \cite{Aviles1986,AgranovskySemenov1996} applies to weak solutions as follows. \begin{lemma}\label{lem:triple} Assume $\Omega\subset\mathbb R^2$ is a bounded convex domain, not a disk, on which a weak Schiffer solution exists at $k>0$. Then the Dirichlet eigenspace $\{v\in H^1_0(\Omega):(\Delta+k^2)v=0\}$ has dimension at least $3$. \end{lemma} \begin{proof}\phantomsection\label{pf-lem:triple} From the zero extension $W\in H^2(\mathbb R^2)$ in \eqref{eq:ext} and $J(x_1,x_2)=(-x_2,x_1)$, we form \[ v_1=\partial_1 W,\qquad v_2=\partial_2 W,\qquad v_3=(Jx)\cdot\nabla W. \] For $j=1,2,3$, we have $v_j|_\Omega\in H^1_0(\Omega)$ because $v_j\in H^1(\mathbb R^2)$ and $\operatorname{supp}v_j\subset\overline\Omega$. The equation $(\Delta+k^2)v_j=0$ holds in $\Omega$ because the right-hand side of $(\Delta+k^2)W=-k^2$ is constant on $\Omega$ and $[\partial_1,\Delta]=[\partial_2,\Delta]=[(Jx)\cdot\nabla,\Delta]=0$. Suppose $c_1v_1+c_2v_2+bv_3=0$ in $\Omega$ for some $(a,b)\ne(0,0)$, where $a=(c_1,c_2)\in\mathbb R^2$. Because $W=0$ outside $\Omega$, the vector field $X=(a+bJx)\cdot\nabla$ satisfies $XW=0$ on all of $\mathbb R^2$. Since $[X,\Delta]=0$, equation \eqref{eq:ext} gives \[ -k^2 X\mathbf1_\Omega = X(\Delta+k^2)W = (\Delta+k^2)(XW) = 0 \quad\text{in }\mathcal D'(\mathbb R^2). \] Because $k>0$, we have $X\mathbf1_\Omega=0$. Let $\Phi_t$ ($t\in\mathbb R$) be the flow of $a+bJx$ on $\mathbb R^2$. Each $\Phi_t$ is a Euclidean isometry, so its pullback commutes with convolution by a radial mollifier $\rho_\delta$. Because $X(\rho_\delta*\mathbf1_\Omega)=\rho_\delta*(X\mathbf1_\Omega)=0$, the smooth function $\rho_\delta*\mathbf1_\Omega$ is constant along every orbit of $\Phi_t$. The limit $\delta\to0$ in $L^1_{\mathrm{loc}}(\mathbb R^2)$ gives $|\Phi_t(\Omega)\triangle\Omega|=0$ for all $t\in\mathbb R$. Here $b\ne0$: if $b=0$, then $\Phi_t(x)=x+ta$ ($a\ne0$) translates $\Omega$ to a disjoint set whenever $|t|>\diam\Omega/|a|$, and $|\Phi_t(\Omega)\triangle\Omega|=2|\Omega|>0$. For $x_0=b^{-1}Ja$, we have $a+bJx=bJ(x-x_0)$, and $\Phi_t$ is rotation around $x_0$ by angle $bt$. Every open convex set agrees with the interior of the essential closure of its indicator, so $|\Phi_t(\Omega)\triangle\Omega|=0$ implies $\Phi_t(\Omega)=\Omega$ for all $t\in\mathbb R$. A bounded open convex set invariant under all rotations about $x_0$ is a disk centered at $x_0$. This contradicts the assumption that $\Omega$ is not a disk. \end{proof} For a bounded convex domain $\Omega$, we normalize by perimeter and set \[ Q_\Omega=R_\Omega^{-1}(\Omega-s(\Omega)),\qquad \varepsilon=\dH(Q_\Omega,B_1(0)),\qquad \widehat{k}=kR_\Omega. \] Write $0<\nu_1\le\nu_2\le\cdots$ for the positive square roots of the Dirichlet eigenvalues of $-\Delta$ on $B_1(0)$ (with multiplicity). By separation of variables in polar coordinates, these numbers are the positive zeros of $J_m$ ($m\ge0$). The zeros of $J_0$ occur in this list with multiplicity $1$, and those of $J_m$ ($m\ge1$) with multiplicity $2$. Every Dirichlet eigenspace on $B_1(0)$ has dimension at most two, because the no-common-zero result known as Bourget's hypothesis (proved by Siegel) (see Watson~\cite{Watson} and DLMF~\cite{DLMF}) rules out common positive zeros between $J_m$ and $J_{m'}$ for $m\ne m'$. Thus $\nu_{j+2}-\nu_j>0$ for all $j\ge1$. For $\Lambda>0$, we define \begin{equation}\label{eq:diskgap} g(\Lambda)=\min_{\nu_{j+2}\le3\Lambda/2}(\nu_{j+2}-\nu_j),\qquad \eta(\Lambda)=\min\bigl\{\tfrac12,\,\tfrac{g(\Lambda)}{2\Lambda}\bigr\},\qquad \min\varnothing=+\infty. \end{equation} \begin{theorem}\label{thm:isolation} Suppose $\Omega\subset\mathbb R^2$ is a noncircular bounded convex domain admitting a weak Schiffer solution with $kR_\Omega\le \Lambda$. Then $\dH(Q_\Omega,B_1(0))\ge\eta(\Lambda)>0$. \end{theorem} \begin{proof}\phantomsection\label{pf-thm:isolation} Either the index set in \eqref{eq:diskgap} is empty (so $\eta(\Lambda)=1/2$), or $g(\Lambda)$ is the minimum of finitely many positive numbers $\nu_{j+2}-\nu_j$. For the lower bound on $\varepsilon$, we may assume $\varepsilon<1/2$, since $\eta(\Lambda)\le1/2$. Because $\|h_{Q_\Omega}-1\|_\infty=\varepsilon$, the body $Q_\Omega$ sits between two concentric disks: \[ B_{1-\varepsilon}(0)\subset Q_\Omega\subset B_{1+\varepsilon}(0). \] By Lemma~\ref{lem:triple}, the rescaled frequency $\widehat{k}$ corresponds to a Dirichlet eigenvalue of multiplicity at least three on $Q_\Omega$. From Dirichlet domain monotonicity on these concentric disks, some index $j\ge1$ satisfies \[ \widehat{k}(1-\varepsilon)\le\nu_j\le\nu_{j+1}\le\nu_{j+2} \le\widehat{k}(1+\varepsilon)\le \frac{3\Lambda}{2}, \] where the last step uses $\widehat{k}\le \Lambda$ and $\varepsilon<1/2$. The index set in \eqref{eq:diskgap} is nonempty, and $g(\Lambda)\le\nu_{j+2}-\nu_j\le2\widehat{k}\varepsilon\le2\Lambda\varepsilon$, so $\varepsilon\ge g(\Lambda)/(2\Lambda)\ge\eta(\Lambda)$. \end{proof} \begin{remark}\label{rem:equalarea} Nothing changes in \eqref{eq:diskgap} if we normalize by area instead of perimeter with $R_\Omega^*=(|\Omega|/\pi)^{1/2}$. Specifically, whenever a noncircular bounded convex domain $\Omega\subset\mathbb R^2$ admits a weak Schiffer solution with $kR_\Omega^*\le \Lambda$, we have \[ \dH\!\left((R_\Omega^*)^{-1}(\overline\Omega-s(\Omega)),\overline B_1\right) \ge\eta(\Lambda). \] If this Hausdorff distance $\varepsilon$ is smaller than $1/2$, the inclusions $B_{1-\varepsilon}\subset (R_\Omega^*)^{-1}(\Omega-s(\Omega))\subset B_{1+\varepsilon}$ still hold, and the argument of Theorem~\ref{thm:isolation} goes through verbatim at frequency $kR_\Omega^*$. For planar convex domains, this supplies an explicit Hausdorff neighborhood for the bounded-frequency local rigidity question raised in \cite{Seck2026AllDimensions}. \end{remark} For any bounded planar convex set, the elementary bounds $2D\le P(\Omega)\le\pi D$ translate into $1/\pi\le R_\Omega/D\le1/2$, or equivalently $2kR_\Omega\le kD\le\pi kR_\Omega$. \begin{corollary}\label{cor:equiv} Along any sequence $(\Omega_j,k_j)$ of noncircular bounded planar convex weak Schiffer pairs, \begin{equation*} \delta_0(\Omega_j)\longrightarrow0 \quad\Longleftrightarrow\quad k_j\diam\Omega_j\longrightarrow\infty. \end{equation*} \end{corollary} \begin{proof}\phantomsection\label{pf-cor:equiv} Corollary~\ref{cor:schiffer} immediately gives $\delta_0(\Omega_j)\to0$ whenever $k_j\diam\Omega_j\to\infty$. For the converse, suppose a subsequence satisfies $k_jD_j\le M<\infty$, where $D_j=\diam\Omega_j$. Along that subsequence we have $k_jR_{\Omega_j}\le M/2$, so Theorem~\ref{thm:isolation} implies \[ \delta_0(\Omega_j)=\frac{R_{\Omega_j}}{D_j} \dH(Q_{\Omega_j},B_1(0))\ge\frac{\eta(M/2)}{\pi}>0. \] \end{proof}

\section{Higher regularity}\label{sec:higher}\label{sec:waves}\label{sec:bootstrap}

Fourier asymptotics relating width and opposite boundary curvatures were developed in
\cite{Kobayashi1989,GS2}. Quantitative estimates on controlled geometric classes appear in
\cite{Dai}.

Let $\Omega\in\mathcal G^s(M,\mu)$ and write $h=h_\Omega$ and $\rho=h+h''$. Since $\rho\ge\mu>0$,
we may parametrize $\partial\Omega$ by the outer normal angle $\alpha\in\T$. Differentiate
$n(\alpha)\cdot x(\alpha)=h(\alpha)$ and $n(\alpha)\cdot x'(\alpha)=0$ to obtain
\begin{equation}\label{eq:supportparam}
 x(\alpha)=h(\alpha)n(\alpha)+h'(\alpha)t(\alpha),\qquad
 x'(\alpha)=\rho(\alpha)t(\alpha),\qquad ds=\rho(\alpha)\,d\alpha.
\end{equation}
By the divergence theorem and the substitution $\alpha=\theta+v$, \eqref{eq:circle} is equivalent to
\begin{equation}\label{eq:fluxnormal}
   \int_0^{2\pi} e^{ik\phi(v,\theta)}
                     \rho(\theta+v)\cos v\,dv=0,\qquad
       \phi(v,\theta)=n(\theta)\cdot x(\theta+v).
\end{equation}
Because
\[
 \phi_v(v,\theta)
  =\rho(\theta+v)n(\theta)\cdot t(\theta+v)
  =-\rho(\theta+v)\sin v
\]
and $\rho>0$, the only critical points are $v=0$ and $v=\pi$. Their critical values and second
derivatives are
\begin{align*}
 \phi_{vv}(0,\theta)&=-\rho(\theta),&
 \phi_{vv}(\pi,\theta)&=\rho(\theta+\pi),\\
 \phi_+(\theta)&=h(\theta),& \phi_-(\theta)&=-h(\theta+\pi).
\end{align*}
Thus $\phi_+(\theta)-\phi_-(\theta)=w(\theta)$.

\begin{proposition}\label{prop:waves}
For integers $m\ge0$ and $L\ge1$, there exists $s=s(m,L)\ge3$ such that, for every
$\Omega\in\mathcal G^s(M,\mu)$ and all sufficiently large $k$, condition \eqref{eq:circle} is
equivalent to
\begin{equation}\label{eq:exactwaves}
 A_-(\theta,k)+q(\theta,k)A_+(\theta,k)=0,\qquad
 q(\theta,k)=-e^{i(kw(\theta)-\pi/2)},\quad |q|=1,
\end{equation}
where the complex amplitudes $A_\pm$ admit the asymptotic expansions
\begin{align}
 A_\pm(\theta,k)&=\sum_{j=0}^{L-1}(i/k)^j a_{\pm,j}(\theta)
                       +E_{\pm,L}(\theta,k),\label{eq:symbolA}\\
 a_{+,0}(\theta)&=\sqrt{\rho(\theta)},\qquad
 a_{-,0}(\theta)=\sqrt{\rho(\theta+\pi)},\qquad
 \|E_{\pm,L}(\cdot,k)\|_{C^m(\T)}\le C_{m,L,M,\mu}k^{-L}.\nonumber
\end{align}
The coefficients belong to $C^m(\T)$. Each $a_{+,j}(\theta)$ is a real smooth function of
a finite jet of $h$ at $\theta$, and $a_{-,j}(\theta)$ has the same locality property at
$\theta+\pi$. The constants and the lower
threshold for $k$ depend only on $(m,L,M,\mu)$.
\end{proposition}
\begin{proof}\phantomsection\label{pf-prop:waves}
The integral in \eqref{eq:fluxnormal} equals $ik\widehat{\mathbf1_\Omega}(kn(\theta))$.
Choose disjoint real smooth cutoffs $\chi_+,\chi_-$ on $\T$
equal to $1$ near $0$ and $\pi$, respectively, and put $\chi_0=1-\chi_+-\chi_-$. Let $I_+,I_-,I_0$ denote the corresponding terms in \eqref{eq:fluxnormal}. With these cutoffs fixed
independently of $L$, define
\begin{align}
 A_+(\theta,k)&=\Bigl(\frac{k}{2\pi}\Bigr)^{1/2}e^{-ik\phi_+(\theta)} e^{i\pi/4}\, I_+(\theta,k),\nonumber\\
 A_-(\theta,k)&=\Bigl(\frac{k}{2\pi}\Bigr)^{1/2}e^{-ik\phi_-(\theta)} e^{3i\pi/4}\,
   \bigl(I_-(\theta,k)+I_0(\theta,k)\bigr).\label{eq:wavechoice}
\end{align}
Multiply $I_++I_-+I_0=0$ by $(k/2\pi)^{1/2}e^{-ik\phi_-}e^{3i\pi/4}$. The result is
\[
                    A_-+e^{ik(\phi_+-\phi_-)} e^{i\pi/2} A_+=0.
\]
This is \eqref{eq:exactwaves}, since $\phi_+-\phi_-=w$.

For $s\ge3$, we have $|\rho'|\le2M$ and
\[
 \phi_{vv}(v,\theta)=-\rho'(\theta+v)\sin v-\rho(\theta+v)\cos v.
\]
Fix $r_0\in(0,\pi/6)$ solely in terms of $(M,\mu)$ so that $|\cos v|\ge3/4$ and
$2M|\sin v|\le\mu/4$ whenever $\dist(v,\{0,\pi\})\le2r_0$. Then $-\phi_{vv}\ge\mu/2$ on
$[-2r_0,2r_0]$ and $\phi_{vv}\ge\mu/2$ on $[\pi-2r_0,\pi+2r_0]$. The bound $|\phi_v|\ge\mu\sin r_0$ holds
outside the $r_0$-neighborhoods of $\{0,\pi\}$. Choose $\chi_\pm$ equal to $1$ on the
$r_0$-neighborhoods and supported in the $2r_0$-neighborhoods.

For the nonstationary piece absorbed into $A_-$, namely
\[
 \Bigl(\frac{k}{2\pi}\Bigr)^{1/2}e^{3i\pi/4}\int_0^{2\pi}
     e^{ik(\phi(v,\theta)-\phi_-(\theta))}
                    \chi_0(v)\rho(\theta+v)\cos v\,dv,
\]
we have $|\phi_v|\ge\mu\sin r_0$ on $\supp\chi_0$. Take $a\le m$ derivatives in $\theta$ and then integrate by parts $L+m+2$ times in $v$, using
$\partial_v e^{ik\phi}=ik\phi_v e^{ik\phi}$, to obtain the bound
$Ck^{a+1/2-(L+m+2)}\le Ck^{-L-3/2}$. On the two critical neighborhoods, Lemma~\ref{lem:stationary} gives expansions in powers of $i/k$
with real coefficients. At $v=0$ ($\sigma=-1$), the stationary-phase factor
$e^{-i\pi/4}$ cancels $e^{i\pi/4}$ in \eqref{eq:wavechoice}. The leading coefficient is
$a_{+,0}=\rho(\theta)/\sqrt{\rho(\theta)}=\sqrt{\rho(\theta)}$. At $v=\pi$ ($\sigma=+1$), the
amplitude equals $-\rho(\theta+\pi)$ while $-e^{i\pi/4}e^{3i\pi/4}=1$, so the leading coefficient is
$a_{-,0}=\sqrt{\rho(\theta+\pi)}$. Choose $s(m,L)$ large enough to control all derivatives required
by Lemma~\ref{lem:stationary} and the nonstationary integration by parts. This proves
\eqref{eq:symbolA}.
\end{proof}

\begin{lemma}\label{lem:parity}
Let $N\ge1$ and
$A(\theta,k)=\sum_{j=0}^{N-1}(i/k)^ja_j(\theta)+E_N(\theta,k)$, where
$a_j\in C^m(\T;\mathbb R)$, the leading coefficient satisfies $a_0\ge c_0>0$, and the remainder satisfies $\|E_N\|_{C^m}=O(k^{-N})$.
Modulo $O_{C^m}(k^{-N})$, the expansion of $\log|A|-\log a_0$ has only even powers
of $k^{-1}$, and the expansion of the principal argument $\arg A$ has only odd powers.
The coefficients are real smooth functions of $a_0^{-1},a_1,\ldots,a_{N-1}$.
\end{lemma}
\begin{proof}\phantomsection\label{pf-lem:parity}
Work modulo $z^N$, with $z=k^{-1}$. The change $z\mapsto-z$ conjugates
$\sum_{j=0}^{N-1}(iz)^ja_j$ because every $a_j$ is real. Since the principal branch of $\log$ near the
positive real value $a_0(\theta)\ge c_0$ commutes with complex conjugation, $\operatorname{Re}\log A=
\log|A|$ is invariant under $z\mapsto-z$ while $\operatorname{Im}\log A=\arg A$ reverses sign. For $N\ge4$, the first terms are
\[
 \arg A=\frac{a_1}{k a_0}+O_{C^m}(k^{-3}),\qquad
 \log|A|=\log a_0+\frac1{k^2}
           \left(\frac{a_1^2}{2a_0^2}-\frac{a_2}{a_0}\right)+O_{C^m}(k^{-4}).
\]
For large $k$, the amplitude $A$ lies in the right half-plane. Taylor's formula for this branch of $\log A$
gives the stated $C^m$ remainder bounds.
\end{proof}

Abbreviate $\rho_+(\theta)=\rho(\theta)$ and $\rho_-(\theta)=\rho(\theta+\pi)$. On
$\mathcal G^s(M,\mu)$, Proposition~\ref{prop:waves} implies that for all sufficiently large $k$,
\[
     \operatorname{Re}A_\pm(\theta,k)
       \ge \sqrt{\rho_\pm(\theta)}-C k^{-1}
       \ge \tfrac12\sqrt\mu \qquad(\theta\in\T),
\]
so the principal arguments $\arg A_\pm(\cdot,k)$ are single-valued $C^m$ functions on $\T$.
For any integer $J\ge1$ and $s=s(m,2J+1)$, Lemma~\ref{lem:parity}
gives
\begin{align}
 \log|A_\pm(\theta,k)|
 &=\tfrac12\log\rho_\pm(\theta)+
        \sum_{\ell=1}^{J-1}k^{-2\ell}U_{\pm,2\ell}(\theta)
                    +O_{C^m}(k^{-2J}),\label{eq:evenlog}\\
 \arg A_\pm(\theta,k)
 &=\sum_{\ell=0}^{J-1}k^{-(2\ell+1)}V_{\pm,2\ell+1}(\theta)
                    +O_{C^m}(k^{-(2J+1)}),\label{eq:oddarg}
\end{align}
where all denominators in the local differential polynomials $U_{\pm,2\ell}$ and $V_{\pm,2\ell+1}$
are powers of $\rho_\pm\ge\mu$. We write \eqref{eq:exactwaves} as
$A_-/A_+=-q=e^{i(kw-\pi/2)}$. The continuous phase $\arg A_--\arg A_+$ differs from
$kw-\pi/2$ by a constant integer multiple of $2\pi$. The modulus equation and the differentiated phase identity are
\begin{equation}\label{eq:modphase}
         |A_-(\theta,k)|=|A_+(\theta,k)|,\qquad
         kw'(\theta)=\partial_\theta\bigl(\arg A_-(\theta,k)-\arg A_+(\theta,k)\bigr).
\end{equation}

Let $\mathcal C$ be the family of disk support functions, and let $d_m(h)$ denote the distance
to this family:
\begin{equation*}
 \mathcal C=\bigl\{R+b\cdot n:R>0,\ b\in\mathbb R^2\bigr\},\qquad
 d_m(h)=\inf_{p\in\mathcal C}\|h-p\|_{C^m(\T)}.
\end{equation*}
The modulus equation in \eqref{eq:modphase} controls $\rho_--\rho_+$, while the phase equation
controls $w-\bar w$.
Write $\Delta U_{2\ell}=U_{-,2\ell}-U_{+,2\ell}$ and
$\Delta V_{2\ell+1}=V_{-,2\ell+1}-V_{+,2\ell+1}$ for the coefficient differences in
\eqref{eq:evenlog}--\eqref{eq:oddarg}. On disks,
$\Delta U_{2\ell}=0$ for $\ell\ge1$ and $\partial_\theta\Delta V_{2\ell+1}=0$ for $\ell\ge0$.
Lemma~\ref{lem:diskcoeff} bounds these quantities near disks by $d_s(h)$. This accounts for the term
$k^{-2}d_s(h)$ in Proposition~\ref{prop:step}.

\begin{proposition}\label{prop:entry}
For each integer $m\ge0$, there exists $s_0=s_0(m)\ge3$ such that every zero-circle domain in
$\mathcal G^{s_0}(M,\mu)$ satisfies, for all $k\ge k_0(m,M,\mu)$,
\begin{equation}\label{eq:entry}
 d_m(h)\le C k^{-2},
\end{equation}
with $C$ depending only on $(m,M,\mu)$.
\end{proposition}
\begin{proof}\phantomsection\label{pf-prop:entry}
Fix $r=\max\{m-2,0\}$. With $J=1$ in \eqref{eq:evenlog}, the modulus equality $|A_-|=|A_+|$ in
\eqref{eq:modphase} gives $\frac12\log(\rho_-/\rho_+)=O_{C^r}(k^{-2})$. Since $\rho_\pm\in[\mu,\mu^{-1}]$
and their derivatives up to order $r$ are bounded, we may exponentiate to obtain
\begin{equation}\label{eq:entrydiff}
                      \rho_--\rho_+=O_{C^r}(k^{-2}).
\end{equation}
With $J=1$, the expansion \eqref{eq:oddarg} at regularity $C^{r+2}$ states that
$\arg A_\pm=O_{C^{r+2}}(k^{-1})$. Substitute this bound into the phase equation in \eqref{eq:modphase} and
integrate on $\T$, with $\bar w$ denoting the mean of $w$, to obtain
\begin{equation}\label{eq:entrywidth}
            w'=O_{C^{r+1}}(k^{-2}),\qquad
            w-\bar w=O_{C^{r+2}}(k^{-2}).
\end{equation}
From \eqref{eq:entrydiff}, \eqref{eq:entrywidth}, and the antipodal sum identity
\begin{equation*}
            \rho_++\rho_-=w+w'',\qquad R_\Omega=\frac{\bar w}{2},
\end{equation*}
we deduce $\|\rho-R_\Omega\|_{C^r}\le Ck^{-2}$. To recover $h$ from $\rho=h+h''$, set
$f=\rho-R_\Omega$ and solve $y''+y=f$ via variation of constants:
\[
 y(\theta)=b_1\cos\theta+b_2\sin\theta+
                  \int_0^\theta \sin(\theta-v)f(v)\,dv.
\]
Because $f=(1+\partial_\theta^2)(h-R_\Omega)$ is orthogonal to $\cos\theta$ and $\sin\theta$, the
integral defines a $2\pi$-periodic function. Choose $(b_1,b_2)$ so that $y$ has vanishing first harmonics. Then $\|y\|_{C^1}\le C\|f\|_\infty$,
and $y''=f-y$ gives $\|y\|_{C^{r+2}}\le C_r\|f\|_{C^r}\le C'_rk^{-2}$. Since $(h-R_\Omega)-y$ lies in
$\ker(1+\partial_\theta^2)=\{b\cdot n:b\in\mathbb R^2\}$, we have $d_{r+2}(h)\le C'_rk^{-2}$. This proves \eqref{eq:entry}.
\end{proof}

\begin{corollary}\label{cor:geom}
There exists an integer $s_*\ge3$ such that if $(\Omega,k)$ satisfies \eqref{eq:circle} with
$\widetilde\Omega\in\mathcal G^{s_*}(M,\mu)$, then for all $K=kD\ge K_0(M,\mu)$,
\begin{equation}\label{eq:Ctwo}
           D^{-1}\|h_{\Omega-s(\Omega)}-R_\Omega\|_{C^2(\T)}\le CK^{-2}.
\end{equation}
Write $b=s(\Omega)$ and $e=CDK^{-2}$, and let $\kappa=\rho^{-1}$. Then
\begin{align}
 B_{R_\Omega-e}(b)&\subset\Omega\subset B_{R_\Omega+e}(b),\nonumber\\
 \sup_{\partial\Omega}|R_\Omega\kappa-1|&\le CK^{-2},&
 \frac{P(\Omega)^2}{4\pi|\Omega|}-1&\le CK^{-4},\label{eq:isop}
\end{align}
with $C$ and $K_0$ depending only on $(M,\mu)$.
\end{corollary}
\begin{proof}\phantomsection\label{pf-cor:geom}
On $\widetilde\Omega$, the function $h-R_{\widetilde\Omega}$ has vanishing mean and first harmonics.
It equals the function $y$ in the proof of Proposition~\ref{prop:entry}, with $m=2$ and
$s_*=s_0(2)$. At the normalized frequency $K=kD$, the bound
$\|h-R_{\widetilde\Omega}\|_{C^2}\le CK^{-2}$ implies
$B_{R_{\widetilde\Omega}-CK^{-2}}(0)\subset\widetilde\Omega\subset
B_{R_{\widetilde\Omega}+CK^{-2}}(0)$. The estimates $\rho=R_{\widetilde\Omega}+O(K^{-2})$ and $\rho\ge\mu$
imply $|R_{\widetilde\Omega}\kappa-1|=|\rho-R_{\widetilde\Omega}|/\rho\le CK^{-2}$.

For the enclosed area, write $p=h-R_{\widetilde\Omega}$, use \eqref{eq:supportparam}, and integrate by parts:
\[
 |\widetilde\Omega|=\frac12\int_\T h(h+h'')\,d\theta
         =\frac12\int_\T \bigl(h^2-(h')^2\bigr)\,d\theta,\qquad
 P(\widetilde\Omega)=2\pi R_{\widetilde\Omega}.
\]
Since $\int_\T p\,d\theta=0$,
\begin{equation}\label{eq:deficit}
       P(\widetilde\Omega)^2-4\pi|\widetilde\Omega|
          =2\pi\int_\T\bigl((p')^2-p^2\bigr)\,d\theta=O(K^{-4})
\end{equation}
by $\|p\|_{C^1}\le CK^{-2}$. Since $R_{\widetilde\Omega}=(2\pi)^{-1}\int_\T\rho\,d\theta\ge\mu$,
the inner disk inclusion bounds $|\widetilde\Omega|$ uniformly from below for large $K$. Divide
\eqref{eq:deficit} by $4\pi|\widetilde\Omega|$ and rescale by $D$ to obtain \eqref{eq:Ctwo}--\eqref{eq:isop}.
\end{proof}

\begin{lemma}\label{lem:diskcoeff}
For every $p\in\mathcal C$,
\begin{equation}\label{eq:diskcoeff}
 \Delta U_{2\ell}=0\quad(\ell\ge1),\qquad
 \partial_\theta\Delta V_{2\ell+1}=0\quad(\ell\ge0).
\end{equation}
Given any finite collection of indices $\ell$ and any output norm $C^m(\T)$, there exist
an integer $s\ge3$ and $\varepsilon_0=\varepsilon_0(M,\mu)>0$ such that the support function $h$ of
every body in $\mathcal G^s(M,\mu)$ with $d_s(h)\le\varepsilon\le\varepsilon_0$ satisfies
\begin{equation}\label{eq:coeffbound}
 \begin{aligned}
  \|\Delta U_{2\ell}\|_{C^m(\T)}&\le C\varepsilon &&(\ell\ge1),\\
  \|\partial_\theta\Delta V_{2\ell+1}\|_{C^m(\T)}&\le C\varepsilon &&(\ell\ge0)
 \end{aligned}
\end{equation}
for all indices in the collection, where $C$ depends only on $(m,M,\mu)$ and the chosen indices.
\end{lemma}
\begin{proof}\phantomsection\label{pf-lem:diskcoeff}
At a centered disk $p(\theta)=R$, both $\phi(v,\theta)$ and $\rho(\theta+v)\cos v$ in
\eqref{eq:fluxnormal} equal $R\cos v$. With $\chi_-(v)=\chi_+(v-\pi)$, we have $I_-=-\overline{I_+}$. Thus \eqref{eq:wavechoice} gives
$A_-(\theta,k)=\overline{A_+(\theta,k)}+O(k^{-N})$ for every $N\ge1$. The coefficients in \eqref{eq:evenlog}--\eqref{eq:oddarg} are independent of $\theta$
and satisfy $U_{-,2\ell}=U_{+,2\ell}$. Translation of the disk by
$b\in\mathbb R^2$ adds the same shift $b\cdot n(\theta)$ to $\phi(v,\theta)$ and $\phi_\pm(\theta)$. Both
$\phi-\phi_\pm$ and $\rho$ remain unchanged. This proves \eqref{eq:diskcoeff}.

Fix $s\ge3$ large enough to control $m$ angular derivatives of all jet coefficients in the selected
list. If $d_s(h)=0$, approximating $h$ in $C^2(\T)$ by elements of $\mathcal C$ shows that
$\rho=(1+\partial_\theta^2)h\ge\mu$ is constant, so $h\in\mathcal C$ and \eqref{eq:coeffbound} follows from \eqref{eq:diskcoeff}. If $0<d_s(h)\le\varepsilon\le\varepsilon_0$, pick $p=R+b\cdot n\in\mathcal C$ with
$\|h-p\|_{C^s}\le2d_s(h)\le2\varepsilon$. Then $\|\rho-R\|_\infty\le4\varepsilon$, so for
$\varepsilon_0=\mu/8$ the convex combinations $h_t=(1-t)p+th$ ($t\in[0,1]$) have curvature
radii $\rho_t\ge\mu/2$ and uniformly bounded $C^s$ jets. Apply the fundamental theorem of
calculus in $t$ to $\Delta U_{2\ell}[h_t]$ and $\partial_\theta\Delta V_{2\ell+1}[h_t]$, then use
\eqref{eq:diskcoeff} at $t=0$ to obtain \eqref{eq:coeffbound}.
\end{proof}

\begin{proposition}\label{prop:step}
Given integers $m\ge0$ and $J\ge1$ and parameters $M\ge1$ and $0<\mu<1$, there exist an integer
$s=s(m,J)\ge3$ and constants $\varepsilon_0,C,k_0>0$ depending only on $(m,J,M,\mu)$ such that if
$\Omega\in\mathcal G^s(M,\mu)$, its support function $h=h_\Omega$ satisfies $d_s(h)\le\varepsilon_0$, and \eqref{eq:circle} holds at
$k\ge k_0$, then
\begin{equation*}
           d_{m+2}(h)\le C\bigl(k^{-2}d_s(h)+k^{-2J}\bigr).
\end{equation*}
\end{proposition}
\begin{proof}\phantomsection\label{pf-prop:step}
Set $\varepsilon=d_s(h)$. Subtract the two expansions in \eqref{eq:evenlog} and use
$|A_-|=|A_+|$ from \eqref{eq:modphase} to obtain
\[
 \frac12\log\frac{\rho_-}{\rho_+}
    =-\sum_{\ell=1}^{J-1}k^{-2\ell}\Delta U_{2\ell}
                       +O_{C^m}(k^{-2J})
\]
(with the sum empty when $J=1$). By Lemma~\ref{lem:diskcoeff}, $\|\Delta U_{2\ell}\|_{C^m}\le
C\varepsilon$ for $1\le\ell\le J-1$. Exponentiation then gives
\begin{equation}\label{eq:stepdiff}
       \|\rho_--\rho_+\|_{C^m}\le C\bigl(k^{-2}\varepsilon+k^{-2J}\bigr).
\end{equation}
Substitute the $C^{m+2}$ expansion \eqref{eq:oddarg} into the second equation of
\eqref{eq:modphase} to obtain
\[
 w'=\sum_{\ell=0}^{J-1}k^{-(2\ell+2)}
                 \partial_\theta\Delta V_{2\ell+1}
                     +O_{C^{m+1}}(k^{-(2J+2)}).
\]
Estimate each $\partial_\theta\Delta V_{2\ell+1}$ in $C^{m+1}$ by Lemma~\ref{lem:diskcoeff} and
integrate on $\T$ after removing the mean. The resulting bound is
\begin{equation}\label{eq:stepsum}
 \|w'\|_{C^{m+1}}+\|w-\bar w\|_{C^{m+2}}
                    \le C\bigl(k^{-2}\varepsilon+k^{-2J}\bigr).
\end{equation}
The identity $\rho_++\rho_--2R_\Omega=(w-\bar w)+(w-\bar w)''$ and the bounds \eqref{eq:stepdiff} and
\eqref{eq:stepsum} imply $\|\rho-R_\Omega\|_{C^m}\le C(k^{-2}\varepsilon+k^{-2J})$. As in Proposition~\ref{prop:entry}, inversion of $1+\partial_\theta^2$ on functions with
vanishing first harmonics gives $d_{m+2}(h)\le C'(k^{-2}\varepsilon+k^{-2J})$.
\end{proof}

\begin{theorem}\label{thm:iterate}
For every pair of integers $j\ge1$ and $m\ge0$, there exists a finite regularity index $s=s(j,m)$
such that every zero-circle domain in $\mathcal G^s(M,\mu)$ satisfies, for all
$k\ge k_{j,m}(M,\mu)$,
\begin{equation*}
 d_m(h)\le C_{j,m} k^{-2j},
\end{equation*}
where $C_{j,m}$ and $k_{j,m}$ depend only on $(j,m,M,\mu)$.
\end{theorem}
\begin{proof}\phantomsection\label{pf-thm:iterate}
We argue by induction on $j$, simultaneously for every $m\ge0$. The case $j=1$ is
Proposition~\ref{prop:entry}. Assume the estimate at level $j$ and fix $m$.
Let $s_1=s(m,j+1)$ be the regularity required by Proposition~\ref{prop:step}.
The induction hypothesis in $C^{s_1}$ supplies $s_2=s(j,s_1)$ and
$d_{s_1}(h)\le C_{j,s_1}k^{-2j}$ for all zero-circle domains in
$\mathcal G^{s_2}(M,\mu)$ once $k$ is large. Increase the threshold so that
$C_{j,s_1}k^{-2j}\le\varepsilon_0$. Proposition~\ref{prop:step} on
$\mathcal G^{\max\{s_1,s_2\}}(M,\mu)$ then gives
\[
        d_{m+2}(h)\le C\bigl(k^{-2} k^{-2j}+k^{-2(j+1)}\bigr)
                    \le C'k^{-2(j+1)}.
\]
The bound $d_m(h)\le d_{m+2}(h)$ closes the induction.
\end{proof}

\begin{proof}[Proof of Theorem~\ref{thm:finite}]\phantomsection\label{pf-thm:finite}
Pass to the unit-diameter Steiner-centered domain $\widetilde\Omega$ at frequency $K=kD$, and pick
an integer $j\ge1$ with $2j\ge L$. Theorem~\ref{thm:iterate} gives $s=s(j,m)$ and a disk
support function $p=R+b\cdot n\in\mathcal C$ (taking $p=h$ if $d_m(h)=0$) such that
$\|h_{\widetilde\Omega}-p\|_{C^m}\le CK^{-L}$ for $K\ge K_0$. Set $e=h_{\widetilde\Omega}-p$. The normalization
$s(\widetilde\Omega)=0$ and the identities \eqref{eq:perimeter}--\eqref{eq:steiner} imply
\[
 R_{\widetilde\Omega}-R=\frac1{2\pi}\int_\T e(\theta)\,d\theta,\qquad
 b=-\frac1\pi\int_\T e(\theta)n(\theta)\,d\theta.
\]
Thus $|R_{\widetilde\Omega}-R|+|b|\le C'\|e\|_\infty\le C'K^{-L}$.
The disk comparison now gives
$\delta_m(\Omega)=\|h_{\widetilde\Omega}-R_{\widetilde\Omega}\|_{C^m}
\le C''K^{-L}$.
\end{proof}

\begin{corollary}\label{cor:smooth}
If a family of zero-circle pairs $(\Omega,k)$ has normalized support functions $h_{\widetilde\Omega}$
uniformly bounded in $C^s(\T)$ by constants $M_s\ge1$ for every $s\ge2$, and its normalized curvature radii satisfy $\mu_0\le h_{\widetilde\Omega}+h_{\widetilde\Omega}''\le\mu_0^{-1}$ for a fixed $0<\mu_0<1$, then for every $m\ge0$ and $L\ge1$ all sufficiently large $K=kD$ in the family
satisfy
\[
             D^{-1}\|h_{\Omega-s(\Omega)}-R_\Omega\|_{C^m(\T)}
                    \le C_{L,m,\mu_0,M_{s(L,m)}}K^{-L}.
\]
\end{corollary}
\begin{proof}\phantomsection\label{pf-cor:smooth}
For the single finite index $s=s(L,m)$ required by Theorem~\ref{thm:finite}, every normalized member belongs to $\mathcal G^s(M_s,\mu_0)$, with $M_s$ and the fixed $\mu_0$ as above. Theorem~\ref{thm:finite} then gives the stated bound.
\end{proof}

\section{Noncircular Schiffer domains}\label{sec:selection}

Throughout this section, $P=q^2$ is an auxiliary scaling parameter in
the radial perturbation and is unrelated to the perimeter notation
$P(Q)$ or $P(\Omega)$ used elsewhere.  Likewise, $s=q^{-\gamma}$ is
the small perturbation amplitude in the construction; it is unrelated
to the Steiner point $s(Q)$ and to the arclength variable used in the
boundary-flux arguments.  The symbols $N$, $j$, and $m$ have separate
roles: $N$ is the imposed rotational order, $j$ indexes the surviving
Fourier--Bessel moments, and $m$ is an angular order in the resonance
counting arguments.

\subsection{Analytic reduction}\label{sec:criterion}
We construct noncircular convex Schiffer domains at frequency $k=1$. A centered disk $B_R(0)$ satisfies $M_n(B_R(0);1)=0$ for all $n\in\mathbb Z$ if and only
if $R=j_{1,\ell}$ is a positive zero of $J_1$. Fix an integer $N\ge3$ and impose $D_N$-dihedral
symmetry (invariance under reflection across the $x_1$-axis and rotation by $2\pi/N$) by seeking a
star-shaped domain of the form
\begin{equation}\label{eq:radial}
 r_S(\theta)=R+P^{-1}S(N\theta),\qquad
 \Omega_S=\bigl\{(r\cos\theta,r\sin\theta):0\le r<r_S(\theta)\bigr\},
\end{equation}
where $P\ge1$ and $S$ is real, even, $2\pi$-periodic, and real analytic. Rotational symmetry
gives $M_n(\Omega_S;1)=0$ unless $n=jN$ for some $j\in\mathbb Z$. Reflection symmetry makes
$M_{jN}$ real, and $M_{-jN}=(-1)^{jN}M_{jN}$. For a $2\pi$-periodic function $f$, write
$C_0[f]=(2\pi)^{-1}\int_0^{2\pi}f(x)\,dx$ and $C_j[f]=\pi^{-1}\int_0^{2\pi}f(x)\cos(jx)\,dx$ for
$j\ge1$. Proposition~\ref{prop:moments} reduces \eqref{eq:pde} on $\Omega_S$
to the cosine moment equations
\[
 C_j\biggl[\int_0^{R+S(\cdot)/P}tJ_{jN}(t)\,dt\biggr]=0
 \qquad (j\ge0).
\]
The lower limit may be replaced by $R$. For $j\ge1$, the functional $C_j$
annihilates the constant $\int_0^R tJ_{jN}(t)\,dt$. For $j=0$,
\[
 \int_0^R tJ_0(t)\,dt=RJ_1(R)=0.
\]

Near-resonant Bessel modes and the curvature effects of high angular
frequencies also appear in Guo's planar construction \cite{guo}.
We solve the tail equations and then eliminate the ordinary finite
modes. The interaction of modes $N$ and $2N$ gives a nonzero base
branch. The Jacobian of the remaining resonant equations is a Schur
complement. Proposition~\ref{prop:criterion} states a sufficient
solvability condition in terms of the smallest singular value
of a finite Taylor approximation to this matrix.

With $h=t-R$, the radial Bessel equation becomes
\[
 \bigl((R+h)y'\bigr)'
 +\biggl((R+h)-\frac{n^2}{R+h}\biggr)y=0.
\]
Its coefficients are analytic for $|h|<R$. Let $c_n$ and $v_n$
be the fundamental solutions on $(-R,\infty)$ with initial data
\[
 (c_n(0),c_n'(0))=(1,0),
 \qquad
 (v_n(0),v_n'(0))=(0,1).
\]
Define $A_n$ and $B_n$ by $A_n(0)=B_n(0)=0$ and
\[
 A_n'(u)=\Bigl(1+\frac{u}{PR}\Bigr)
 \bigl(c_n(u/P)-R^{-1}v_n(u/P)\bigr),
 \qquad
 B_n'(u)=P\Bigl(1+\frac{u}{PR}\Bigr)v_n(u/P).
\]
We use the identity
$J_n(R+h)=J_n(R)c_n(h)+J_n'(R)v_n(h)$
and the coordinates $a_j=C_j[A_{jN}\circ S]$ and
$b_j=C_j[B_{jN}\circ S]$ to factor the moment exactly as
\begin{equation*}
 C_j\biggl[\int_R^{R+S(\cdot)/P}tJ_n(t)\,dt\biggr]
 =\frac{R}{P}J_n(R)a_j
 +\frac{R}{P^2}\bigl(J'_n(R)+J_n(R)/R\bigr)b_j,
 \qquad n=jN.
\end{equation*}
For $R>0$, the coefficients $J_n(R)$ and
$J_n'(R)+J_n(R)/R$ cannot vanish simultaneously.
Divide by a nonzero coefficient to write each equation as
$a_j+w_jb_j=0$ or $\lambda_ja_j+b_j=0$, where
\[
 w_j=\frac{J'_{jN}(R)+J_{jN}(R)/R}{P J_{jN}(R)},
 \qquad
 \lambda_j=\frac{P J_{jN}(R)}
 {J'_{jN}(R)+J_{jN}(R)/R}.
\]

For
\[
 Q_j(S)=\int_0^{2\pi}e^{-ijx}
 \int_0^{r(x)}tJ_n(t)\,dt\,dx,
 \qquad r=R+S/P,\quad n=jN,
\]
the first two Fr\'echet derivatives are
\begin{align*}
 DQ_j(S)[h]
 &=P^{-1}\int_0^{2\pi}e^{-ijx}rJ_n(r)h\,dx,\\
 D^2Q_j(S)[h_1,h_2]
 &=P^{-2}\int_0^{2\pi}e^{-ijx}
 \bigl(J_n(r)+rJ_n'(r)\bigr)h_1h_2\,dx.
\end{align*}
For fixed $R,P,N,j$, the definitions of $A_n$ and $B_n$ give
\[
 a_j=C_j[S]+O(\|S\|_\infty^3),
 \qquad
 b_j=\tfrac12 C_j[S^2]+O(\|S\|_\infty^3).
\]

Set $T=R/N$ and $L=\lfloor2T\rfloor$. For $\delta>0$, use
the weighted sequence norm
\[
 \|a\|_\delta=\sum_{j\ge0}|a_j|e^{\delta j}.
\]
For a finite tuple $a=(a_0,\ldots,a_L)$, write
$a(x)=a_0+\sum_{j=1}^L a_j\cos(jx)$.

\begin{proposition}
\label{prop:chart}
There exist universal constants $\delta_0,\epsilon_0,C>0$ such that,
whenever $R\ge4$, $P\ge1$, $T\ge2$, and
$L^{-1}\le\delta\le\delta_0$, there is an analytic map
$a\mapsto S(a)$ on $\|a\|_\delta<\epsilon_0$, with
$a=(a_0,\ldots,a_L)$, satisfying all moment equations with $j>L$
and
$C_j[A_{jN}\circ S(a)]=a_j$ for $0\le j\le L$.
For real $a$, the profile $S(a)$ is real and even, and its Fourier norm
at strip width $\delta/4$ is at most $C\|a\|_\delta$.
Also,
\begin{equation}\label{eq:bexp}
 \left\|
 \left(b_j(a)-\tfrac12 C_j\bigl[a(\cdot)^2\bigr]\right)_{j=0}^{L}
 \right\|_\delta
 \le C\|a\|_\delta^3.
\end{equation}
\end{proposition}

The proof is given in Appendix~\ref{sec:tail}.
For the finite reduction, take $\delta=L^{-1}$, for which
$1\le e^{\delta j}\le e$ for $0\le j\le L$.

Partition $\{0,\ldots,L\}$ into the principal modes $H=\{1,2\}$,
the nearly resonant indices $B\subset\{3,\ldots,L\}$,
and the remaining ordinary indices $O$, with $0\in O$.
Assume the uniform bounds $|w_j|\le C$ for $j\in O$
and $|\lambda_j|\le C$ for $j\in B$.
Put $U=H\cup B$ and $W=\diag(w_j)_{j\in O}$.
By \eqref{eq:bexp}, the derivative of
$a_O\mapsto-Wb_O(a_O,a_U)$ is $O(\|a\|_\delta)$
on a small ball at width $\delta=L^{-1}$.
The analytic contraction principle solves
$a_O+Wb_O(a)=0$ uniquely near zero and gives an
analytic map $a_O=a_O(a_U)$.

For $i\in H$, suppose $\lambda_i=s\mu_i$, where $s>0$ is small
and $\mu_1,\mu_2$ lie in a fixed compact subset of $(-\infty,0)$.
Set $a_B=0$ and introduce a complex parameter $\tau$ near zero
by replacing $\lambda_i$ with $\tau\mu_i$ on $H$.
In this auxiliary family, $R,P,N,W$ and all $\lambda_j$
with $j\in B$ remain fixed.
Substitute $(a_1,a_2)=\tau(\xi,\upsilon)$ into
$\tau\mu_i a_i+b_i(a)=0$ for $i=1,2$ and divide by $\tau^2$.
The relation \eqref{eq:bexp} and the identities
\[
 \cos x\cos2x=\tfrac12(\cos x+\cos3x),
 \qquad
 \cos^2x=\tfrac12(1+\cos2x),
\]
reduce the equations at $\tau=0$ to
\[
 \mu_1\xi+\tfrac12\xi\upsilon=0,
 \qquad
 \mu_2\upsilon+\tfrac14\xi^2=0.
\]
The positive solution of this system is
\begin{equation}\label{eq:XY}
 X=\sqrt{8\mu_1\mu_2},
 \qquad Y=-2\mu_1.
\end{equation}
At $(X,Y)$, the Jacobian is
\[
 \begin{pmatrix}
  Y/2+\mu_1 & X/2\\
  X/2 & \mu_2
 \end{pmatrix}
 =
 \begin{pmatrix}
  0 & X/2\\
  X/2 & \mu_2
 \end{pmatrix},
\]
with determinant $-X^2/4\ne0$.
The analytic implicit function theorem at strip width $\delta_0$
gives a base branch
$S_\tau=\tau(X\cos x+Y\cos2x)+O(\tau^2)$
analytic in a fixed strip.
At width $\delta=L^{-1}$, the same rescaling with $a_B=\tau z$
eliminates $a_H$ and defines $a_H=a_H(\tau,z)$ for $z$
in an $\ell^1(B)$ ball of uniform radius.
At $z=0$, uniqueness shows that this is the branch
constructed at fixed strip width.

Fix $\tau=s>0$ and return to the coordinates $v=a_B$.
Define
\[
 F_s(v)=\diag(\lambda_j)_{j\in B}v+b_B(a(v)).
\]
Zeros of $F_s$ correspond to exact solutions of the full moment
system. Let $G=Db(a)$ on the base branch $v=0$.
The differentials of the ordinary equations satisfy
\[
 da_O=-(I+WG_{OO})^{-1}WG_{OU}\,da_U.
\]
After elimination of $da_O$ and then $da_H$, the reduced matrices are
\begin{align}
 K&=\diag(\lambda_j)_{j\in U}+G_{UU}
 -G_{UO}(I+WG_{OO})^{-1}WG_{OU},
 \label{eq:K}\\
 A(s)=DF_s(0)
 &=K_{BB}-K_{BH}K_{HH}^{-1}K_{HB}.
 \label{eq:A}
\end{align}
The diagonal contribution of $-G_{UO}(I+WG_{OO})^{-1}WG_{OU}$
to $A(s)$ is computed in Lemma~\ref{lem:shift}.
\begin{lemma}\label{lem:range}
Assume $B\ne\varnothing$, and put $p=1+|B|$ and $m_*=\min B$.
Under the preceding hypotheses, there are constants $c,C,C_1>0$,
depending only on the multiplier bounds and the compact set
containing $(\mu_1,\mu_2)$, such that, for sufficiently small $s>0$,
\begin{align}
 \|F_s(0)\|_2
 &\le C(C_1s)^{\lceil m_*/2\rceil},
 &
 \sup_{\|v\|_2\le cs/(2\sqrt p)}
 \|D^2F_s(v)\|_{\ell^2\times\ell^2\to\ell^2}
 &\le Cp.
 \label{eq:rem}
\end{align}
Write $A^{[d]}=\sum_{h=0}^d s^hA_h$ for the degree-$d$
Taylor polynomial of $A(s)$ at $s=0$.
Then $(A_h)_{ij}=0$ whenever $|i-j|>2h$, and
\begin{equation}\label{eq:tailmatrix}
 \|A(s)-A^{[d]}\|_{\ell^2\to\ell^2}
 \le C(d+1)(C_1s)^{d+1}.
\end{equation}
On the ball $\|v\|_2\le cs/(2\sqrt p)$, the map from $v\in\ell^2(B)$
to the reconstructed profile in $C^2(\T)$ has a Lipschitz constant
bounded by a polynomial in $L$, $p$, and $s^{-1}$.
\end{lemma}

\begin{proof}\phantomsection\label{pf-lem:range}
For $\delta=L^{-1}$, the weights $e^{j/L}$ lie between $1$
and $e$ for $0\le j\le L$. Write $\tau$ for the complexified parameter
$s$ in the auxiliary family above. In the coordinates $v=\tau z$,
\[
 F_\tau(\tau z)
 =\tau\diag(\lambda_j)_{j\in B}z+\tau^2\mathcal H(\tau,z),
\]
where $\mathcal H$ is analytic and uniformly bounded from
$\ell^1(B)$ to $\ell^1(B)$ for $|\tau|\le r_0$
and $\|z\|_1\le c$.
For $\tau\ne0$, differentiation with respect to $v$ gives
\[
 D_v^2F_\tau(\tau z)=D_z^2\mathcal H(\tau,z).
\]
By Cauchy's estimate, the right-hand side has
$\ell^1\times\ell^1\to\ell^1$ norm at most $C$ on $\|z\|_1\le c/2$.
At $\tau=s$, the norm comparison $\|u\|_2\le\|u\|_1\le\sqrt p\,\|u\|_2$
implies
\[
 \|D^2F_s(v)[u,w]\|_2
 \le C\|u\|_1\|w\|_1
 \le Cp\|u\|_2\|w\|_2
 \qquad\bigl(\|v\|_2\le cs/(2\sqrt p)\bigr).
\]

On the base branch $z=0$, the generating modes have frequencies
$1$ and $2$. Products of Taylor coefficients of total
$\tau$-degree $h$ have no Fourier modes above $2h$.
The tail chart in Appendix~\ref{sec:tail} uses products and
diagonal multipliers, which preserve this support bound.
Thus, for $j\in B$, the $j$th component of $F_\tau(0)$
vanishes to order at least
$\lceil j/2\rceil\ge\lceil m_*/2\rceil$.
The uniform $\ell^1(B)$ bound and Cauchy's estimate in $\tau$
give the residual estimate in \eqref{eq:rem}.

Before eliminating $H$, a variation in mode $i\in B$ can
reach mode $j\in B$ at order $\tau^h$ only if $|i-j|\le2h$.
In the Schur term $K_{BH}K_{HH}^{-1}K_{HB}$ from \eqref{eq:A},
the factor $K_{HH}^{-1}=O(\tau^{-1})$ removes one power of
$\tau$. The two coupling factors vanish to orders at least
$\lceil(i-2)/2\rceil$ and $\lceil(j-2)/2\rceil$, respectively.
After this loss, the Schur term vanishes to order at least
\[
 \left\lceil\frac{i-2}{2}\right\rceil
 +\left\lceil\frac{j-2}{2}\right\rceil-1
 \ge\frac{|i-j|}{2},
 \qquad i,j\ge3.
\]
The same bandwidth bound holds for $A_h$.
Analyticity of $\tau\mapsto DF_\tau(0)$ at $\tau=0$
and Cauchy's estimate imply $|(A_h)_{ij}|\le Cr_0^{-h}$.
Each row and column has at most $4h+1$ nonzero entries.
For $0<s\le r_0/2$, Schur's test and summation over $h>d$
give \eqref{eq:tailmatrix}.

The reconstruction maps are analytic on the stated balls.
The embedding of $\ell^2(B)$ into $\ell^1(B)$ has norm at most
$\sqrt p$. Two derivatives on a strip of width $1/(4L)$ cost $O(L^2)$
by Cauchy's estimate.
The rescaling $v=sz$ contributes only powers of $s^{-1}$.
\end{proof}

\begin{proposition}\label{prop:criterion}
Fix $\gamma>0$, and set $s=q^{-\gamma}$ and $P=q^2$.
Consider an unbounded sequence of scales $q$ for which
$R=j_{1,\ell}\sim4\pi q^4$ and $N\sim2\sqrt2\,\pi q^3$
satisfy the hypotheses of the finite-dimensional reduction above.
Suppose there are fixed exponents $\alpha,\beta,M>0$
and a fixed integer $d\in\mathbb N$, independent of $q$,
such that $\gamma(d+1)>M$ and, whenever $B\ne\varnothing$,
$m_*\ge q^\alpha$, $p\le q^\beta$, and
\[
 \sigma_{\min}(A^{[d]})>2q^{-M}.
\]
Then, for all sufficiently large $q$ in the sequence,
with a threshold depending on these fixed parameters,
\eqref{eq:radial} defines a strictly convex, noncircular,
real-analytic Schiffer domain $\Omega_S$ with
$S(x)=s(X\cos x+Y\cos2x)+o_{C^2}(s)$ and
$\diam\Omega_S\sim8\pi q^4$.
\end{proposition}

\begin{proof}\phantomsection\label{pf-prop:criterion}
If $B=\varnothing$, take $S=S_s$, which solves every moment
equation.
Suppose that $B\ne\varnothing$.
By \eqref{eq:tailmatrix} and $\gamma(d+1)>M$,
\[
 \|A(s)-A^{[d]}\|_{\ell^2\to\ell^2}=o(q^{-M}).
\]
Thus $\sigma_{\min}(A(s))>q^{-M}$ and
$\|DF_s(0)^{-1}\|_{\ell^2\to\ell^2}\le q^M$ for large $q$.
Let $\zeta=C(C_1s)^{\lceil m_*/2\rceil}$ be the residual
bound in \eqref{eq:rem}.
Since $m_*\ge q^\alpha$, we have
$\zeta\le\exp(-c'q^\alpha\log q)$ for large $q$, with $c'>0$.
The simplified Newton map
$\mathcal N(v)=v-DF_s(0)^{-1}F_s(v)$ satisfies
$\|\mathcal N(0)\|_2\le q^M\zeta$.
On the closed $\ell^2(B;\mathbb R)$ ball of radius
\[
 r=2q^M\zeta\ll\frac{cs}{2\sqrt p},
\]
the Hessian estimate \eqref{eq:rem} bounds its Lipschitz constant by
\[
 Cq^Mpr
 =2Cq^{2M}p\zeta<\frac12
\]
for large $q$.
Since $\|\mathcal N(0)\|_2\le r/2$, the map $\mathcal N$ sends
this ball into itself and is a contraction there.
Its unique fixed point $v_*$ satisfies $F_s(v_*)=0$.
Lemma~\ref{lem:range} bounds the Lipschitz constant of the reconstruction map by a
polynomial in $L$, $p$, and $s^{-1}$.
As $\zeta$ decays faster than every power of $q^{-1}$,
the correction is $o(s^2)$ in $C^2(\T)$.
Thus
\[
 S(x)=s(X\cos x+Y\cos2x)+O_{C^2}(s^2)
 =s(X\cos x+Y\cos2x)+o_{C^2}(s).
\]

The same expansion holds for $S_s$ when $B=\varnothing$. In both cases,
Proposition~\ref{prop:chart} gives a real-valued analytic profile.
In polar coordinates, $r(\theta)=R+P^{-1}S(N\theta)$.
The numerator $r^2+2(r')^2-rr''$ of the signed
curvature, divided by $R^2$, is
\[
 \Bigl(1+\frac{S}{PR}\Bigr)^2
 +\frac{2N^2(S')^2}{P^2R^2}
 -\Bigl(1+\frac{S}{PR}\Bigr)\frac{N^2S''}{PR}
 =1+O(s),
\]
because $N^2/(PR)\to2\pi$ and
$\|S\|_{C^2}=O(s)=o(1)$.
The boundary $\partial\Omega_S$ is strictly convex for large $q$.
An $N$-fold rotationally symmetric disk must be centered
at the origin. Since $C_1[S]=sX+o(s)\ne0$, the domain
$\Omega_S$ is not a disk.
Proposition~\ref{prop:moments} gives a smooth nonconstant
solution of \eqref{eq:pde} on $\Omega_S$ at $k=1$.
Because $\partial\Omega_S$ is real analytic, elliptic boundary regularity upgrades this to a solution in $C^\infty(\overline{\Omega_S})$.
The inclusions
$B_{R-Cs/P}(0)\subset\Omega_S\subset B_{R+Cs/P}(0)$
show that $\diam\Omega_S=2R+O(s/P)\sim8\pi q^4$.
\end{proof}

\begin{proposition}\label{prop:parameters}
There exist constants $0<\eta<1/5$, $\gamma_*>0$, and $C>0$
with the following property. For every fixed $0<\gamma<\gamma_*$,
there is an unbounded sequence of scales $q$ with $q^2\in\mathbb N$
and parameters
\[
 s=q^{-\gamma},\qquad P=q^2,\qquad
 R=j_{1,\ell}\sim4\pi q^4,\qquad
 N\sim2\sqrt2\,\pi q^3,\qquad N\in2\mathbb Z+1.
\]
Put $L=\lfloor2R/N\rfloor$. The indices $\{0,\ldots,L\}$ admit
a partition into $H=\{1,2\}$, $B\subset\{3,\ldots,L\}$, and $O$,
with $0\in O$, for which
\[
 \mu_i=\lambda_i/s\in[-1.1,-0.9]\quad(i=1,2),\qquad
 |w_j|\le C\quad(j\in O),\qquad
 |\lambda_j|\le C\quad(j\in B).
\]
If $B\ne\varnothing$, then
\[
 m_*=\min B\ge q^{1-\eta/2},\qquad p=1+|B|\le q.
\]
For the matrix $A^{[d]}$ of Lemma~\ref{lem:range}, with
\[
 d=\left\lceil\frac{9}{4\gamma}\right\rceil,
\]
we have
\[
 B=\varnothing
 \quad\text{or}\quad
 \sigma_{\min}(A^{[d]})>2q^{-5/4}.
\]
The constants $\eta$ and $C$ are independent of $\gamma$.
The initial scale threshold may depend on $\gamma$.
\end{proposition}

Proposition~\ref{prop:parameters} is proved in
Subsection~\ref{sec:assembly}.

\begin{proposition}\label{prop:radialconstruction}
There exists $\gamma_*>0$ such that, for every $0<\gamma<\gamma_*$, there are
a sequence $q_j\to\infty$ with $q_j^2\in\mathbb N$ and bounded strictly convex
planar domains $\Omega_j$ with real-analytic Jordan boundaries, none of which is a disk,
such that \eqref{eq:pde} has nonconstant real solutions
$u_j\in C^\infty(\overline\Omega_j)$ at $k_j=1$. With $D_j=\diam\Omega_j$ and
$K_j=k_jD_j$, we have
\[
 D_j\sim8\pi q_j^4,\qquad
 \frac{d_\circ(\Omega_j)}{D_j}\asymp q_j^{-6-\gamma}
                         \asymp K_j^{-3/2-\gamma/4}.
\]
In polar coordinates, their radial functions satisfy
\begin{equation*}
 \begin{aligned}
 r_j(\theta)&=R_j+P_j^{-1}S_j(N_j\theta),\qquad P_j=q_j^2,\\
 R_j&=j_{1,\ell_j}\sim4\pi q_j^4,\qquad
 N_j\sim2\sqrt2\,\pi q_j^3,\qquad N_j\in2\mathbb Z+1,\\
 S_j(x)&=q_j^{-\gamma}(X_j\cos x+Y_j\cos2x)+o_{C^2}(q_j^{-\gamma}),
 \qquad 0<c_0\le X_j,Y_j\le C_0,
 \end{aligned}
\end{equation*}
where $j_{1,\ell}$ denotes the $\ell$th positive zero of $J_1$.
The implied comparison constants and initial scale thresholds may depend on $\gamma$.
\end{proposition}

\begin{proof}
\phantomsection\label{pf-prop:radialconstruction}
Fix $0<\gamma<\gamma_*$ and choose the parameters supplied by
Proposition~\ref{prop:parameters}. Apply
Proposition~\ref{prop:criterion} with
\[
 \alpha=1-\eta/2,\qquad \beta=1,\qquad M=5/4,\qquad
 d=\left\lceil\frac{9}{4\gamma}\right\rceil.
\]
Since $\gamma(d+1)>9/4>5/4$, the criterion gives strictly
convex, noncircular domains $\Omega_j=\Omega_{S_j}$ with
real-analytic Jordan boundaries and nonconstant real
solutions of \eqref{eq:pde} at $k_j=c=1$.
These domains have diameter $D_j\sim8\pi q_j^4$ and the stated
profile expansion. Formula \eqref{eq:XY} and the bounds
$\mu_i\in[-1.1,-0.9]$ give positive upper and lower bounds
for $X_j,Y_j$.

By rotational symmetry and Lemma~\ref{lem:canonical}, a disk
minimizing the Hausdorff distance to
$Q_j=\overline\Omega_j$ can be centered at the origin.
The constructed profiles are strictly convex and have positive radial
function, so $0\in\operatorname{int}Q_j$.  For a convex body containing
the origin, the largest radial value equals the largest support value,
and the smallest radial value equals the smallest support value: these
are respectively the outer and inner radii of the concentric disks
determined by $Q_j$.  Hence the radial and support functions have the
same extrema:
\[
\max h_{Q_j}=\max r_j,\qquad
\min h_{Q_j}=\min r_j.
\]
By \eqref{eq:radial}, the distance is
\[
 d_\circ(\Omega_j)
 =\frac12\bigl(\max h_{Q_j}-\min h_{Q_j}\bigr)
 =\frac{\osc_\T S_j}{2P_j}.
\]
The profile expansion gives $\osc_\T S_j\lesssim s_j$,
where $s_j=q_j^{-\gamma}$, while
\[
 S_j(0)-S_j(\pi)=2s_jX_j+o(s_j)\gtrsim s_j.
\]
Division by $D_j\sim8\pi q_j^4$ completes the estimate:
\[
 \frac{d_\circ(\Omega_j)}{D_j}
 \asymp q_j^{-6-\gamma}
 \asymp K_j^{-3/2-\gamma/4}.
\]
\end{proof}

\subsection{Candidate parameters and resonance counts}\label{sec:tuning}\label{sec:rows}
Set $P=q^2\in\mathbb N$ and $s=q^{-\gamma}$, and define
on $[0,1]$
\[
 u(t)=\sqrt{1-t^2}-1+t\arcsin t,
 \qquad
 g(t)=\sqrt{1-t^2}-t\arccos t
 =1-\frac{\pi t}{2}+u(t).
\]
For $n>\pi P/(\pi/2-1)$, the function
$r\mapsto r\,u(n/r)$ decreases from $n(\pi/2-1)$ at
$r=n$ to $0$ as $r\to\infty$. Its derivative is
$\sqrt{1-(n/r)^2}-1<0$.
The equation $r\,u(n/r)=\pi P$ has a unique solution $r_P(n)>n$.

\begin{lemma}\label{lem:tune}
Fix $0<\gamma<1/2$. There is an unbounded sequence of
scales $q$ with $q^2\in\mathbb N$, together with integers
$a,b,N_c,\ell_c$ satisfying $b\asymp s^{-1}$, such that
the progression
\begin{equation}\label{eq:path}
 N=N_c+2V,\qquad
 \ell=\ell_c+(a+b^{-1})V,\qquad
 V=by,\quad y\in\mathbb Z,\quad 0\le V\le c_0sq
\end{equation}
contains at least $cqs^2$ integer pairs $(N,\ell)$.
For every pair in this progression, $N$ is odd,
$R=j_{1,\ell}\sim4\pi q^4$,
$N\sim2\sqrt2\,\pi q^3$,
$\lambda_i\in[-1.1s,-0.9s]$ for $i=1,2$, and
$\dist(R/N,\mathbb Z)>1/4$.
\end{lemma}

\begin{proof}\phantomsection\label{pf-lem:tune}
Write an odd angular order as $n=2\sqrt2\,\pi q^3+vq$. Set $r=\pi(\ell+1/4)$ and
$\Delta=r-r_P(n)$. Uniformly for bounded $v$ and $\Delta$,
\begin{align}
 r_P(n)&=\frac{n^2}{2\pi P}+\frac{\pi P}{6}
       +\frac{4(\pi P)^3}{45n^2}+O(q^{-2}),&
 \frac{2r_P'(n)}{\pi}&=\frac{4\sqrt2}{\pi}q+O(q^{-1}),\label{eq:radius}\\
 \lambda_1&=-\frac{\Delta}{4}+O(q^{-2}),&
 \lambda_2&=4\lambda_1+\frac{5\pi}{16}-\frac{v}{2\sqrt2}+O(q^{-2}).\label{eq:detune}
\end{align}
Substitute $u(t)=t^2/2+t^4/24+t^6/80+O(t^8)$ into $r_P(n)u(n/r_P(n))=\pi P$ and differentiate
in $n$ to obtain \eqref{eq:radius}. For \eqref{eq:detune}, take $d\in\{n,2n\}$. Define $z_d=(1-d^2/R^2)^{1/2}$
and $\varphi_d=Rg(d/R)-\pi/4$. Since $d/R=O(q^{-1})$, uniform stationary phase (Lemma~\ref{aux:osc}
below) gives $(\pi Rz_d/2)^{1/2}J_d(R)=\cos\varphi_d+O(R^{-1})$ and
$(\pi Rz_d/2)^{1/2}J'_d(R)=-z_d\sin\varphi_d+O(R^{-1})$. McMahon's expansion implies
$R-r=O(r^{-1})$ \cite{DLMF,Watson}. Since $n$ is odd, the quantity $r-\pi n/2-\pi/4=\pi\ell-\pi n/2$ is a half-integer multiple of $\pi$.
We also have $r\,u(n/r)=\pi P-\Delta/(4P)+O(q^{-4})$.
The phase $\varphi_n$ differs from a half-integer
multiple of $\pi$ by $-\Delta/(4P)+O(q^{-4})$. At order $2n$, the expression
$r-\pi n-\pi/4=\pi(\ell-n)$ is an integer multiple of $\pi$, and
\[
 r\bigl(u(2n/r)-4u(n/r)\bigr)
 =\frac{n^4}{2r^3}+\frac{3n^6}{4r^5}+O(q^{-4})
 =\frac\pi2+\frac1P\left(\frac{5\pi}{16}-\frac v{2\sqrt2}\right)+O(q^{-4}).
\]
Thus $\varphi_{2n}$ differs from a half-integer multiple of $\pi$ by
$P^{-1}(-\Delta+5\pi/16-v/(2\sqrt2))+O(q^{-4})$. Since $|\sin\varphi_d|$ is bounded below,
the quotient $PJ_d(R)/(J'_d(R)+J_d(R)/R)$ gives \eqref{eq:detune}.

Set $\kappa_0=4\sqrt2/\pi$. Since $\pi/4$ is irrational, there are arbitrarily large positive integers $a$ satisfying $\dist(\pi a/4,\mathbb Z)>2/5$. For each such $a$, put
$q_0=a/\kappa_0$ and $b=\lceil B_0q_0^\gamma\rceil$. Choose $P=q^2\in\mathbb N$ nearest to
$\bigl((a+b^{-1})/\kappa_0\bigr)^2$, so that $\kappa_0q=a+b^{-1}+O(q^{-1})$. Consider $b$
consecutive odd integers $n$ starting at the odd integer nearest $2\sqrt2\,\pi q^3+v_*q$, where
$v_*=2\sqrt2(5\pi/16-3s)$. By \eqref{eq:radius}, increasing $n$ by $2$ changes $r_P(n)/\pi$
by $a+b^{-1}+O(q^{-1})$. Modulo $1$, these increments give a mesh
of spacing $1/b$, with accumulated error $O(b/q)$. We can
choose a base pair $(N_c,\ell_c)$ such that, with
$r_c=\pi(\ell_c+1/4)$,
\[
|r_c-r_P(N_c)-4s|\le C(b^{-1}+b/q),
\qquad
\left|\frac{N_c-2\sqrt2\,\pi q^3}{q}-v_*\right|
\le \frac{Cb}{q}.
\]
Take $B_0$ large and then $q$ large. Since
$b^{-1}=O(s/B_0)$ and $b/q=o(s)$, each initial error
$|\lambda_i+s|$ can be made smaller than any prescribed fixed
multiple of $s$.

Along \eqref{eq:path}, with
$v=(N-2\sqrt2\,\pi q^3)/q$, the derivatives are
\[
\frac{d}{dV}\bigl(r-r_P(N)\bigr)
=\pi(a+b^{-1})-2r_P'(N)=O(q^{-1}),
\qquad
\frac{dv}{dV}=\frac2q.
\]
Thus, for a sufficiently small fixed $c_0>0$,
\[
\lambda_1,\lambda_2\in[-1.1s,-0.9s]
\qquad (0\le V\le c_0sq).
\]
Since $V=by$, there are
$\lfloor c_0sq/b\rfloor\asymp qs^2$ integer steps in $y$.
For the same choices of $B_0$ and $q$,
\[
\frac RN=\sqrt2\,q+O(q^{-1})
=\frac\pi4(a+b^{-1})+O(q^{-1})
\]
also satisfies $\operatorname{dist}(R/N,\mathbb Z)>1/4$.
\end{proof}

Extend the progression to real $V\in[0,Cq]$ by setting
\[
N=N_c+2V,\qquad
\ell=\ell_c+(a+b^{-1})V,\qquad
r=\pi(\ell+1/4).
\]
Define the smooth surrogate phase
\[
\Phi(m,V)=\frac r\pi g\left(\frac{mN}{r}\right)-\frac34,
\qquad
f(m,y)=\Phi(m,by),
\]
and write
\[
t=\frac{mN}{r},\qquad
z=\sqrt{1-t^2},\qquad
A_0=\frac{r'N}{N'r}.
\]
Here $N'=2$, and $A_0=2+O(q^{-2})$ uniformly for
$0\le V\le Cq$. Let
\begin{equation*}
\mathcal J
=\mathbb Z\cap
\bigl[q^{1-\eta},\,\sqrt2\,q-q^{1-\eta}\bigr]
\end{equation*}
be the central propagating index set.

Since $N$ and $r$ are affine in $V$,
\[
\partial_Vt=\frac{N'}N(1-A_0)t,
\qquad
\partial_V\bigl((1-A_0)r\bigr)=0.
\]
The identities above, with $g'(t)=-\arccos t$ and $g''(t)=z^{-1}$,
imply
\begin{align}
\Phi_{mm}
&=\frac{N^2}{\pi rz},
&
\Phi_{VV}
&=\frac{(N')^2(1-A_0)^2m^2}{\pi rz},
\nonumber\\
\Phi_{mmm}
&=\frac{N^3t}{\pi r^2z^3},
&
\Phi_{mmmV}
&=\frac{N'N^2t(4-3A_0-t^2)}{\pi r^2z^5},
\label{eq:derivatives}\\
\partial_m^6\Phi
&=\frac{N^6(9+72t^2+24t^4)}{\pi r^5z^9},
&
\partial_V\log\Phi_{VV}
&=\frac{N'}N
\left(-3A_0+(1-A_0)\frac{t^2}{z^2}\right).
\nonumber
\end{align}
On $\mathcal J\times[0,Cq]$, the bound
$z\gtrsim q^{-\eta/2}$ implies
\[
|\partial_m^i\partial_V^j\Phi|
\le C_{ij}q^{4-i-3j+C_{ij}\eta}.
\]
The expression for $\Phi_{VV}$ and the last identity in
\eqref{eq:derivatives} also give, uniformly on this set,
\[
\Phi_{VV}\ge cq^{-2-2\eta},
\qquad
-\Phi_{VVV}\ge cq^{-5-2\eta}.
\]
The same affine formulas extend $\Phi$ to $-Cq\le V\le Cq$.
There $N/N_c=1+O(q^{-2})$ and $r/r_c=1+O(q^{-2})$, so the preceding
central estimates hold on this larger interval as well. We use this
extension when evaluating the polynomial approximations in
Subsection~\ref{sec:graphs}.

For each candidate in \eqref{eq:path}, define
\begin{equation}\label{eq:raw}
 B=\left\{3\le m\le L:
 \frac{P|J_{mN}(R)|}{\bigl(J_{mN}(R)^2+J'_{mN}(R)^2\bigr)^{1/2}}<\frac1{10}\right\}.
\end{equation}
With this threshold, $|w_j|\le C$ for $j\in O$ and $|\lambda_m|\le C$ for $m\in B$, as required
in the reduction of Subsection~\ref{sec:criterion}.
Abbreviate $t_j=jN/r$, $z_j=(1-t_j^2)^{1/2}$, $f_j=f(j,y)$, and $\|x\|_{\mathbb Z}=\dist(x,\mathbb Z)$.

\begin{lemma}\label{lem:shift}
Fix $0<\theta<1/10$, an integer $d\in\mathbb N$ with $\gamma(d+1)>5/4$, and $H_0\ge2d+4$. Suppose
$m\in B$ lies at distance at least $q^\alpha$ ($\alpha>0$) from $\{1,2\}$ and from $L$, and suppose
that for $0<|h|\le H_0$ every neighboring index $m+h$ belongs to $O$ and satisfies
$|w_{m+h}|\le Cq^{-1+\theta}$. For $c_h=\frac12 C_{|h|}[S_s]$ on the base branch $a_B=0$, we
have
\begin{equation}\label{eq:schurdiag}
 A^{[d]}_{mm}=\lambda_m-\sum_{0<|h|\le H_0}c_h^2 w_{m+h}+o(q^{-5/4}),
 \qquad \sum_{h\ne0}c_h^2\le Cs^2.
\end{equation}
For $\eta>0$ sufficiently small, if $m$ and its $H_0$-neighbors lie in $\mathcal J$ with
$\|f_{m+h}\|_{\mathbb Z}\ge cq^{-1-\theta}$, $\|f_m\|_{\mathbb Z}\le C/P$, and
$|A^{[d]}_{mm}|\le2q^{-5/4}$, then the integer $\kappa$ nearest to $f_m$ satisfies
\begin{align}
 |f_m-\kappa-\Delta_m|&\le C z_m q^{-13/4},&
 \Delta_m&=\frac{z_m}{\pi P^2}\sum_{0<|h|\le H_0}c_h^2z_{m+h}\cot(\pi f_{m+h}),\label{eq:shift}
\end{align}
and $|\Delta_m|\le Cz_ms^2q^{-3+\theta}$.
\end{lemma}
\begin{proof}\phantomsection\label{pf-lem:shift}
For $n\le 2R$, the coefficients of the radial ODE are
uniformly bounded on a fixed complex disk in the variable
$u/P$. The corresponding Taylor majorants give
\[
A_n'(u)=1+O(u^2/P^2),
\qquad
B_n'(u)=u+O\bigl(u^2/(PR)+u^3/P^2\bigr),
\]
uniformly in $n$.

At $S=S_s$, first restrict the variations to cosine
polynomials of degree at most $L$. In these coordinates,
the derivative of $S\mapsto a$ is $I+E$, where
\[
E_{ji}
=
C_j\bigl[(A'_{jN}(S)-1)\cos(i\cdot)\bigr].
\]
Since $\|S\|_{\ell^1}=O(s)$, Fourier convolution bounds
each absolute $\ell^1$ column sum of $E$ by
$O(s^2/P^2)$. The derivative of $S\mapsto b$ differs
from the cosine multiplication matrix of $S$ by
\[
O\bigl(s^2/(PR)+s^3/P^2\bigr)
\]
in the $\ell^1$ operator norm. Right multiplication by
\[
(I+E)^{-1}=I+O(s^2/P^2)
\]
gives the same error bound for the finite-mode
Jacobian $Db(a)$.

We compare this Jacobian with the full derivative
along $S_\tau$. The coefficient of $\tau^k$ in
$S_\tau$ has Fourier support in $\{|j|\le 2k\}$.
At $\tau=0$, the linearized tail-chart equations are
diagonal, with the nonvanishing normalized high-mode
factors given in Appendix~\ref{sec:tail}.
In the recursive expansion, an insertion of degree $k$
changes the frequency by at most $2k$. No path
of total degree less than $cq^\alpha$ that starts at
$m$ or $m+h$ can reach a mode above $L$
or reflect across $0$.

The finite and full derivatives agree through
degree $\lfloor cq^\alpha\rfloor$ in $\tau$.
Proposition~\ref{prop:chart}, applied at width
$\delta=L^{-1}$, bounds both derivatives uniformly
on a fixed complex $\tau$-disk. Cauchy's estimate
bounds the entrywise difference by
\[
O\bigl((C_1s)^{cq^\alpha}\bigr)
\]
at $\tau=s$.

For $0<|h|\le H_0$, the off-diagonal entry joining
$m$ and $m+h$ is
\[
c_h+\frac12 C_{2m+h}[S]
+
O\bigl(
s^2/(PR)+s^3/P^2+(C_1s)^{cq^\alpha}
\bigr),
\]
where
\[
C_{2m+h}[S]=O\bigl((C_1s)^{cq^\alpha}\bigr).
\]
On the diagonal, multiplication by $S$ gives
\[
C_0[S]+\frac12 C_{2m}[S],
\qquad
C_{2m}[S]=O\bigl((C_1s)^{cq^\alpha}\bigr).
\]
The identity $J_0'(R)=-J_1(R)=0$ gives
$w_0=(PR)^{-1}$. The ordinary equation for the zero mode is
\[
a_0=-\frac{b_0}{PR}=O(s^2/(PR)).
\]
The mean of the profile satisfies
\[
C_0[S]
=
a_0+O(s^3/P^2)
=
O\bigl(s^2/(PR)+s^3/P^2\bigr),
\]
and the diagonal entry satisfies
\[
G_{mm}
=
O\bigl(
s^2/(PR)+s^3/P^2+(C_1s)^{cq^\alpha}
\bigr).
\]

Consider the $(m,m)$ entry of
\[
-G_{UO}(I+WG_{OO})^{-1}WG_{OU}
\]
in \eqref{eq:K}. Through $\tau$-degree $d$, every
contributing path stays within distance $2d$ of $m$.
The ordinary indices lie in the window
\[
0<|h|\le 2d<H_0.
\]
Use the identity
\[
(I+WG_{OO})^{-1}W
=
W-WG_{OO}(I+WG_{OO})^{-1}W.
\]
For these terms, the two outer $W$-factors in the
remainder satisfy
\[
|w_{m+h}|\le Cq^{-1+\theta},
\]
while the middle operator has norm $O(s)$.
The coupling estimates
$G_{m,m+h},G_{m+h,m}=O(s)$ bound the remainder by
\[
O(s^3q^{-2+2\theta}).
\]

By Lemma~\ref{lem:range}, the $(m,m)$ entry of
$K_{BH}K_{HH}^{-1}K_{HB}$ in \eqref{eq:A}
vanishes through degree $d$, since $|m-2|>2d$.
The Taylor support bound gives
$|c_h|\le C(C_1s)^{\lceil |h|/2\rceil}$. Extending the neighbor sum to
$0<|h|\le H_0$ adds at most
\[
 \left|\sum_{2d<|h|\le H_0}c_h^2w_{m+h}\right|
 \le Cq^{-1+\theta}(C_1s)^{2d+2}
 =O\bigl((C_1s)^{d+1}\bigr).
\]
Including this term in the Taylor remainder gives the total error
\[
O\bigl(
s^3/P^2+s^2/(PR)+s^3q^{-2+2\theta}
+(C_1s)^{d+1}
\bigr)
=
o(q^{-5/4}).
\]
Parseval's identity gives
$\sum_{h\ne0}c_h^2\le Cs^2$. The diagonal expansion and this bound prove
\eqref{eq:schurdiag}.

To obtain the phase shift, apply Lemma~\ref{aux:osc}
with $X=R$ and $n=jN$, for $j\in\mathcal J$.
Since
\[
\partial_X\bigl(Xg(jN/X)\bigr)
=
\sqrt{1-(jN/X)^2}
\]
and $R-r=O(r^{-1})=O(q^{-4})$, replacing $R$
by $r$ changes the phase by $O(q^{-4})$.
The square-root factor satisfies
$z_j\gtrsim q^{-\eta/2}$ and changes by
$O(q^{-4}/(Rz_j))$.

The identities
\[
\cos(\pi f_j+3\pi/4-\pi/4)=-\sin(\pi f_j),
\qquad
-\sin(\pi f_j+\pi/2)=-\cos(\pi f_j),
\]
put the Bessel expansions in the form
\[
\begin{aligned}
B_RJ_{jN}(R)
&=-\sin(\pi f_j)+O(q^{-4+C_*\eta}),\\
B_RJ'_{jN}(R)
&=-z_j\cos(\pi f_j)+O(q^{-4+C_*\eta}).
\end{aligned}
\]
Here $C_*$ is an absolute constant. Enlarge it, if
necessary, to absorb the bounded powers of $z_j^{-1}$,
and choose $\eta$ so that $C_*\eta<1/2$.
The separation
\[
\|f_{m+h}\|_{\mathbb Z}\ge cq^{-1-\theta},
\]
and $1/(PR)=O(q^{-6})$ imply
\[
w_{m+h}
=
P^{-1}z_{m+h}\cot(\pi f_{m+h})
+
O(q^{-4+2\theta+C_*\eta}).
\]

At row $m$, put $v=f_m-\kappa$. Since
$|v|\le C/P=Cq^{-2}$,
\[
\lambda_m
=
\frac{\pi Pv}{z_m}
+
O\bigl(
q^{-2+C_*\eta}+Pq^{C_*\eta}|v|^3
\bigr)
=
\frac{\pi Pv}{z_m}+o(q^{-5/4}).
\]
Substitute this formula and the expansion of $w_{m+h}$
into \eqref{eq:schurdiag}, and divide by $\pi P/z_m$.
This gives \eqref{eq:shift}.
\end{proof}

\begin{lemma}
\label{aux:osc}
For an integer $0\le n<X$, set
\[
t=\frac nX,
\qquad
z=(1-t^2)^{1/2},
\qquad
\Lambda=Xz^3,
\qquad
B_X=(\pi Xz/2)^{1/2},
\qquad
\omega=Xg(t)-\frac{\pi}{4}.
\]
Uniformly for $\Lambda\ge1$,
\[
B_XJ_n(X)=\cos\omega+O(\Lambda^{-1}),
\qquad
B_XJ_n'(X)=-z\sin\omega+O(z\Lambda^{-1}).
\]
\end{lemma}

\begin{proof}
Bessel's integral representation \cite{DLMF} is
\[
J_n(X)
=
\frac{1}{2\pi}
\int_{-\pi}^{\pi}
e^{i(X\sin v-nv)}\,dv.
\]
At fixed $n$, differentiation under the integral gives
\[
J_n'(X)
=
\frac{1}{2\pi}
\int_{-\pi}^{\pi}
i\sin v\,e^{i(X\sin v-nv)}\,dv.
\]

Let $\alpha=\arccos t\in(0,\pi/2]$.
The phase $\sin v-tv$ has stationary points
$\pm\alpha$. Choose smooth cutoffs supported in
$|v\mp\alpha|<cz$, equal to one on
$|v\mp\alpha|\le cz/2$, where $c>0$ is a fixed
small constant.

Near each stationary point, put $v=\pm\alpha+zu$.
After subtracting the stationary value
$\pm Xg(t)$, the phase in the exponential is
$\Lambda\widetilde\phi_\pm(u)$, with
\[
\widetilde\phi_\pm''(0)=\mp1.
\]
All fixed-order derivatives of
$\widetilde\phi_\pm$ are uniformly bounded on
$[-c,c]$. The same holds for the normalized amplitudes
\[
1,
\qquad
\frac{i\sin(\pm\alpha+zu)}{z},
\]
whose values at $u=0$ are $1$ and $\pm i$,
respectively.

Apply Lemma~\ref{lem:stationary} with parameter
$\Lambda$ and $L=1$. With the Jacobian and
the amplitude factor restored, the two stationary contributions
sum to
\[
B_X^{-1}\cos\omega+O(z\Lambda^{-3/2})
\]
for $J_n(X)$, and to
\[
-zB_X^{-1}\sin\omega+O(z^2\Lambda^{-3/2})
\]
for $J_n'(X)$.

For the complementary integral, use a smooth dyadic
partition on the circle, with
\[
\operatorname{dist}_{\T}
\bigl(v,\{\pm\alpha\}\bigr)\asymp d,
\qquad d\gtrsim z,
\]
and a bounded number of arcs at each scale.
The factorization
\[
\cos v-\cos\alpha
=
-2\sin\frac{v+\alpha}{2}
   \sin\frac{v-\alpha}{2}
\]
gives
\[
|\cos v-t|\gtrsim d^2,
\qquad
|\sin v|\lesssim d
\]
on each arc. For $d\ge\alpha/2$, both stationary
points are within $O(d)$ of the arc. For
$d<\alpha/2$, the same bounds follow from
$\alpha\asymp z$ and $d\gtrsim z$.

Rescale each arc by $d$ and divide the phase by
$d^3$. Its first derivative is bounded away from
zero, and its higher derivatives are uniformly
bounded. The rescaled cutoff and the amplitude
$\sin v/d$ also have uniformly bounded derivatives.
Two integrations by parts give the bounds
\[
Cd(Xd^3)^{-2}
\qquad\text{and}\qquad
Cd^2(Xd^3)^{-2}
\]
for the contributions to $J_n(X)$ and $J_n'(X)$,
respectively. Since $n$ is an integer, the exponential
$e^{i(X\sin v-nv)}$ is periodic. There is no boundary term
at the seam $\pm\pi$.

The two sums over the dyadic scales $d\gtrsim z$ are
\[
O(z\Lambda^{-2})
\qquad\text{and}\qquad
O(z^2\Lambda^{-2}).
\]
After multiplication by $B_X\asymp\Lambda^{1/2}/z$, both
errors lie within the stated remainders because $\Lambda\ge1$.
\end{proof}

We count resonant pairs $(m,y)$ and
bound the number of candidates at each fixed
angular order $m$. This multiplicity bound converts
the exceptional-order estimates in
Subsections~\ref{sec:graphs}--\ref{sec:branches}
into bounds for the number of exceptional candidates.
Write $L_q=1+\log q$.
For the integer determinant method in lattice-point counting, see Bombieri and Pila
\cite{BombieriPila1989}.

\begin{lemma}\label{lem:stripcount}
Let $F$ be a $C^5$ real function on an interval of length $S>0$ satisfying $c\Lambda\le|F''|\le
C\Lambda$, $|F^{(j)}|\le C\Lambda U_0^{2-j}$ for $3\le j\le5$, and $\Lambda U_0\ge c$, where all
scales are polynomially bounded in $q\ge2$. Consider the lattice strip
$\mathcal S(F,E)=\{(x,k)\in\mathbb Z^2:|F(x)-k|\le E\}$ over the domain of $F$:
\begin{enumerate}[label=\textup{(\roman*)},nosep,leftmargin=2.2em]
\item If $\Lambda=o(1)$, $E\le C\Lambda$, and $H^5/U_0^3=o(1)$ for $H=\min\{S,\Lambda^{-1/2}\}$,
then $\#\mathcal S(F,E)=O\bigl((1+S\sqrt\Lambda)L_q^2\bigr)$.
\item If $1\le S\le q^{C_0}$ and $\max\{\Lambda S^2,\,E/\Lambda+S^5/U_0^3\}\le q^{-\epsilon}$ for a
fixed $\epsilon>0$, then $\#\mathcal S(F,E)=O_{\epsilon,C_0,c,C}(1)$.
\end{enumerate}
\end{lemma}
\begin{proof}
For integer points $(x,k)$ with $|x|\le X$
($X\ge2$), set
\[
 Z=k-\beta x-\zeta,\qquad U=x^2+u xZ+wZ^2-DZ.
\]
We claim that if $|\beta|+|u|+|w|\le K$ and $\max\{|Z|,|U|\}\le\epsilon_K$ with $\epsilon_K>0$
sufficiently small depending only on $K$, then the number of such integer
points is $O_K((1+\log X)^2)$, uniformly in $(D,\zeta)$. In each degree $e\ge0$, consider the homogeneous top parts
of the polynomials $x^\delta Z^jU^\ell$ with $\delta\in\{0,1\}$ and $\delta+j+2\ell=e$. Apply the shear $k\mapsto k-\beta x$ and reduce powers of $x^2$
modulo the monic quadratic $x^2+uxZ+wZ^2$.
The degree-$e$ parts of the resulting polynomials
$x^\delta Z^jU^\ell$ form a basis of the homogeneous polynomials
of degree $e$ in $(x,k)$.
After increasing $C_0=C_0(K)$, each degree-$e$ monomial can be
written in this basis with coefficient $\ell^1$-norm at most
$C_0^e$.
The parameters $D$ and $\zeta$ occur only in lower-degree terms.

Let $(x_r,k_r)$ for $1\le r\le n$ be distinct integer points.
An integer linear form separating these points shows that the
evaluation vectors of the integer monomials span $\mathbb R^n$.
Choose $n$ independent such vectors in nondecreasing order of
degree. Their determinant is a nonzero integer and has modulus
at least one.

Replace each selected monomial of degree $e$ by the linear
combination of $x^\delta Z^jU^\ell$ having the same leading part.
The difference has degree less than $e$, and its evaluation vector
lies in the span of earlier columns. This column operation preserves
the determinant.
Relative to the scaled columns $C_0^e x^\delta Z^jU^\ell$, each
replacement has coefficient $\ell^1$-norm at most one.
Multilinearity gives a determinant of $n$ distinct scaled
basis columns whose modulus is at least one.
The factor $e+1$ from the number of degree-$e$ monomials is
absorbed into the choice of $C_0$.

Choose $\epsilon_K\le(4C_0^2)^{-1}$.
Each scaled column entry then has modulus at most
\[
 C_0X\,4^{-(j+\ell)}.
\]
There are only $O((a+1)^2)$ basis triples $(\delta,j,\ell)$ with
$j+\ell\le a$. Any $n$ distinct basis columns satisfy
\[
 \sum(j+\ell)\ge cn^{3/2}
\]
for large $n$. The determinant expansion gives
\[
 1\le n!(C_0X)^n4^{-cn^{3/2}},
\]
from which
$n=O_K((1+\log X)^2)$ follows by comparison of logarithms.

After reflecting the vertical coordinate if necessary, assume
$F''\ge c\Lambda>0$.
For (i), divide the domain into $O(1+S/H)$ intervals of length
at most $c_0H$. Divide the strip of width $2E$ into
$O(1/\epsilon_0)$ strips of half-width $\epsilon_0\Lambda$.
On each resulting piece, translate an integer abscissa to the
origin and subtract the nearest integer to $F'(0)$ from the slope.
Set
\[
 a_j=\frac{F^{(j)}(0)}{j!},
 \qquad
 Z=k-F(0)-F'(0)x,
 \qquad
 g=\frac{a_3}{a_2},
 \qquad
 w_0=\frac{a_4-ga_3}{a_2^2}.
\]
The remaining affine terms are included in $\beta$ and $\zeta$.
Taylor's formula through degree four gives
\begin{align*}
 |Z|
 &\le C\bigl(c_0^2\Lambda H^2+\epsilon_0\Lambda\bigr),\\
 |Z-a_2x^2-gxZ-w_0Z^2|
 &\le C\Lambda\bigl(\epsilon_0+H^5/U_0^3\bigr).
\end{align*}
Here
\[
 |a_3|\lesssim\Lambda/U_0,
 \qquad
 |a_4|\lesssim\Lambda/U_0^2.
\]
Since $\Lambda U_0\ge c$, these bounds also give
\[
 |g/a_2|+|w_0/a_2|\le C.
\]
Divide the second Taylor estimate by $a_2\asymp\Lambda$.
The hypotheses of (i), with fixed sufficiently small
$c_0,\epsilon_0>0$, give
\[
 \max\{|Z|,|U|\}\le\epsilon_K.
\]
The determinant estimate bounds the number of points
on each subinterval by $O(L_q^2)$.
The total over these subintervals is
\[
 O\bigl((1+S\sqrt\Lambda)L_q^2\bigr).
\]

For (ii), make the same Taylor reduction on the whole interval,
whose length is $S\le q^{C_0}$.
The hypotheses now give
\[
 |Z|+|U|=O(q^{-\epsilon/2}).
\]
Since $E=o(1)$, each integer abscissa has at most one integer
ordinate in the strip.
For any fixed $n$, the existence of $n$ points would imply
\[
 1\le C_nq^{C_0n-c'\epsilon n^{3/2}}.
\]
Choose $n$ so that $c'\epsilon\sqrt n>C_0$.
The right-hand side then tends to zero as $q\to\infty$.
Thus the number of points is $O(1)$.
\end{proof}

Set
\[
 Q_0=\sqrt2\,q,
 \qquad
 \Psi_m(V)=\frac{2r}{\pi}u(mN/r).
\]
Along \eqref{eq:path}, the condition $\dist(T,\mathbb Z)>1/4$
gives
\[
 z=\sqrt{1-(mN/r)^2}\gtrsim q^{-1/2}
 \qquad(m<T,\ m\in\mathbb Z).
\]
The value obtained by replacing $r$ with $R$ is comparable to $z$.
Thus $Rz^3\gtrsim q^{5/2}$.

For $m\in B$, the definition \eqref{eq:raw} implies
\[
 |J_{mN}(R)|
 \le (100P^2-1)^{-1/2}|J'_{mN}(R)|.
\]
Lemma~\ref{aux:osc} and the estimate $R-r=O(q^{-4})$ place
\[
 r-\frac{\pi mN}{2}
   +ru(mN/r)-\frac{\pi}{4}
\]
within $C(z/P+q^{-4}z^{-3})$ of
$\pi/2+\pi\mathbb Z$.
Since $r-\pi/4=\pi\ell$ and $mN\in\mathbb Z$, multiplication by
$2/\pi$ gives
\begin{equation}\label{eq:coarse}
 \|\Psi_m(V)\|_{\mathbb Z}
 \le C\bigl(q^{-2}z+q^{-4}z^{-3}\bigr).
\end{equation}
We shall also use
\[
 T=Q_0+O(q^{-1}),
 \qquad
 \dist(Q_0,\mathbb Z)\ge c>0.
\]

First consider $T\le m\le L$ and put $n=mN\ge R$.
The first positive zero satisfies $j_{n,1}>n\ge R$, so
$J_n(t)>0$ for $0<t\le R$.
The radial equation also gives
\[
 \bigl(tJ'_n(t)\bigr)'
 =\left(\frac{n^2}{t}-t\right)J_n(t)>0
 \qquad(0<t<R).
\]
Integration gives $J'_n(R)>0$.
The recurrence
\[
 J'_n(R)=\frac nR J_n(R)-J_{n+1}(R)
\]
and the positivity of $J_{n+1}(R)$ imply
\[
 0<\frac{J'_n(R)}{J_n(R)}<\frac nR\le2.
\]
The normalized quotient satisfies
\[
 \frac{P|J_n(R)|}
      {\sqrt{J_n(R)^2+J'_n(R)^2}}
 \ge\frac P{\sqrt5}>\frac1{10}.
\]
Thus no index $m\ge T$ belongs to $B$.

Now let $3\le m\le cq^{1/3}$ and write $x=m^2$.
The degree-six expansion of $u$ gives
\[
 ru(mN/r)
 =c_2x+c_4x^2+c_6x^3+O(m^8/P^2),
 \qquad
 c_6=\frac{N^6}{80r^5}
     =\frac{\pi}{160P}+O(P^{-2}),
\]
where the last equality follows from \eqref{eq:radius}.
Lemma~\ref{lem:tune} relates the values at $x=1$ and $x=4$ as follows:
\begin{align*}
 ru(N/r)
 &=\pi P+O(s/P+P^{-2}),\\
 ru(2N/r)-4ru(N/r)
 &=\frac{\pi}{2}+O(s/P+P^{-2}).
\end{align*}
Interpolation at $x=0,1,4$, with the cubic coefficient fixed,
gives
\[
 ru\Bigl(\frac{mN}{r}\Bigr)
 =\pi Px+\frac{\pi}{24}x(x-1)
  +\frac{\pi}{160P}x(x-1)(x-4)
  +O\Bigl(\frac{sm^4}{P}+\frac{m^8}{P^2}\Bigr).
\]

Modulo integers, the Bessel phase divided by $\pi$ is
\[
 \frac1\pi ru(mN/r)-\frac{mN}{2}.
\]
Here $P\in\mathbb Z$ and $N$ is odd.
The integer $x(x-1)=m^2(m^2-1)$ is divisible by $3$.
Modulo $8$, it is $4$ when $m\equiv2\pmod4$ and $0$ otherwise.
The leading phase satisfies
\[
 Px+\frac{x(x-1)}{24}-\frac{mN}{2}
 \in
 \begin{cases}
  \frac12+\mathbb Z,
    &m\text{ odd or }m\equiv2\pmod4,\\
  \mathbb Z,
    &4\mid m.
 \end{cases}
\]
For $m\ge3$, the cubic correction is positive and satisfies
\[
 \frac{x(x-1)(x-4)}{160P}
 \ge\frac{9}{4P},
\]
with equality at $m=3$.
On this range the correction is $O(c^6)<1/8$ if
$c>0$ is sufficiently small.
The remainder is $o(P^{-1}x^3)$ uniformly in
$3\le m\le cq^{1/3}$.

The phase window associated with \eqref{eq:raw} has half-width
\[
 \left(\frac1{10\pi}+o(1)\right)P^{-1}
\]
about $\frac12+\mathbb Z$.
When the leading phase is a half-integer, the cubic correction
moves it beyond this window.
When $4\mid m$, the phase remains within $1/8+o(1)$ of an integer.
Thus
\[
 B\cap[3,cq^{1/3}]=\varnothing.
\]

It remains to count the pairs $(m,V)$ satisfying
\eqref{eq:coarse} for $cq^{1/3}<m<T$.
\begin{itemize}[leftmargin=1.8em]
\item
For $Q_0/2<m<T$, use dyadic blocks
$Q_0-m\asymp D$, where $D\ge c$.
Then
\[
 z\asymp(D/q)^{1/2}.
\]
On $0\le V\le Cq$, the parameters for $\Psi_m$ are
\[
 \Lambda\asymp q^{-3/2}D^{-1/2},
 \qquad
 U_0\asymp q^2D,
 \qquad
 E\asymp q^{-5/2}D^{1/2}+q^{-5/2}D^{-3/2}.
\]
Since $D\lesssim q$, we have $E\lesssim\Lambda$.
Also,
\[
 \Lambda U_0\gtrsim\sqrt{qD},
 \qquad
 H^5/U_0^3\lesssim q^{-1}D^{-3}=o(1).
\]
Lemma~\ref{lem:stripcount}(i) gives
\[
 O\bigl(L_q^2(1+q^{1/4}D^{-1/4})\bigr)
\]
points for each $m$.
For the $O(D)$ orders in the block, the total contribution is
\[
 O\bigl(L_q^2(D+q^{1/4}D^{3/4})\bigr).
\]

\item
Consider a lower block $m\asymp M$ with
$q^{11/20}\le M\le Q_0/2$, and put $A_*=q/M$.
Here
\[
 \Lambda\asymp q^{-2}A_*^{-2},
 \qquad
 U_0\asymp q^3,
 \qquad
 E\asymp q^{-2}.
\]
By Dirichlet's theorem, the initial slope
$\beta_m=\Psi_m'(0)$ has a reduced rational approximation $a/d$
such that
\[
 1\le d\le\lceil A_*^2\rceil,
 \qquad
 |d\beta_m-a|\le\lceil A_*^2\rceil^{-1}.
\]
Choose integers $a_0,b_0$ with
$a_0d+b_0a=1$ and $|b_0|\le d/2$, and make the unimodular change
\[
 X=a_0V+b_0k,
 \qquad
 Y=dk-aV.
\]
On $k=\Psi_m(V)$, write
\[
 X=\chi(V)=a_0V+b_0\Psi_m(V).
\]
Then
\[
 d\chi'(V)=1+b_0\bigl(d\Psi_m'(V)-a\bigr).
\]
The rational approximation and
\[
 d^2\Lambda q
 =O(A_*^2/q)
 =O(q^{-1/10})
 =o(1)
\]
give $1/4\le d\chi'(V)\le2$.
The transformed curve is a $C^5$ graph $Y=G(X)$, with
\[
 G''=\frac{\Psi_m''}{(\chi')^3}
 \asymp d^3\Lambda.
\]
With $\Lambda'\asymp d^3\Lambda$, the derivative scale and
strip width are
\[
 (U')^{-1}\asymp d/U_0+d^3\Lambda,
 \qquad
 O(dE).
\]

Split the integer $X$-coordinates into residue classes modulo
\[
 b_1=\max\{1,\lceil A_*/d\rceil\}.
\]
On each class, the rescaled parameters are
\[
 \Lambda_1=b_1^2\Lambda',
 \qquad
 U_1=U'/b_1,
 \qquad
 S_1\le Cq/(b_1d)+C.
\]
They satisfy
\[
 dE\lesssim\Lambda_1=o(1),
 \qquad
 \Lambda_1U_1\gtrsim1,
 \qquad
 S_1\sqrt{\Lambda_1}\lesssim1,
\]
and
\[
 \frac{\min\{S_1,\Lambda_1^{-1/2}\}^5}{U_1^3}
 \lesssim
 b_1^{-2}
 \left(\frac{q^5}{d^2U_0^3}+\sqrt{\Lambda'}\right)
 =o(1).
\]
Lemma~\ref{lem:stripcount}(i) gives $O(L_q^2)$ points on each
residue class. The row $m$ thus contributes
\[
 O\bigl(L_q^2(1+A_*/d)\bigr).
\]

To sum over the small denominators $d<A_*$, use
\begin{align*}
 \partial_m\Psi_m'
 &=\frac{2N'}{\pi}
   \left(\arcsin t+(1-A_0)\frac{t}{z}\right),\\
 \Psi_m''
 &=\frac{2(N')^2(1-A_0)^2m^2}{\pi rz}.
\end{align*}
Since $A_0=2+O(q^{-2})$ and
\[
 \arcsin t-\frac{t}{\sqrt{1-t^2}}
 =-\frac{t^3}{3}+O(t^5),
\]
the function $m\mapsto\beta_m$ is strictly monotone on the block,
with
\[
 |\partial_m\beta_m|\asymp t^3\asymp A_*^{-3}.
\]
Its range has length $O(MA_*^{-3})$.
For a fixed $d<A_*$, there are
$O(1+dMA_*^{-3})$ possible numerators $a$.
Each reduced fraction $a/d$ accounts for
$O(1+A_*/d)$ orders $m$.
These counts and the row bound give
\[
 CL_q^2
 \sum_{d<A_*}
 \left(1+\frac{dM}{A_*^3}\right)
 \left(1+\frac{A_*}{d}\right)^2
 \lesssim L_q^2(M+A_*^2).
\]
The rows with $d\ge A_*$ contribute $O(ML_q^2)$.

\item
For $cq^{1/3}<m<q^{11/20}$,
\[
 |\Psi_m'(V)|\asymp m^4/q^3.
\]
Thus $\Psi_m$ is monotone, and its range on $0\le V\le Cq$
has length $O(m^4/q^2)$.
Each integer window in \eqref{eq:coarse} has preimage length
\[
 O\left(\frac{q^{-2}}{m^4/q^3}\right)
 =O(q/m^4)
 =o(1),
\]
so its preimage contains at most one integer $V$.
The number of pairs in this range is
\[
 \sum_{cq^{1/3}<m<q^{11/20}}
 O\left(1+\frac{m^4}{q^2}\right)
 =
 O(q^{11/20}+q^{3/4}).
\]
\end{itemize}

The total number of pairs $(m,V)$ is $O(qL_q^2)$ after summation over the dyadic blocks.
In the two boundary zones $m\le q^{1-\eta/2}$ and $Q_0-m\le2q^{1-\eta/2}$, the corresponding counts are at most
$O((q^{1-\eta/2}+q^{9/10})L_q^2)$ and $O(q^{1-3\eta/8}L_q^2)$ pairs, respectively. The candidate progression lies in the integer $V$-lattice, so both boundary zones
contain $o(qs^2)$ candidate pairs when $\gamma<\eta/32$ and $\eta<1/5$.
Discard every candidate $y$ that meets either boundary zone. Markov's inequality, applied to
the remaining $O(qL_q^2)$ pairs, leaves at least $cqs^2$ candidates satisfying
\begin{equation}\label{eq:rawcount}
 B\subset\bigl(q^{1-\eta/2},\,T-q^{1-\eta/2}\bigr),\qquad |B|\le Cq^{2\gamma}L_q^2.
\end{equation}

Call a pair $(m,y)\in\mathcal J\times\mathbb Z$ (with $V=by$ on \eqref{eq:path}) a \emph{mark} if
$\|f(m,y)\|_{\mathbb Z}\le Cq^{-2}$. By the Bessel asymptotics in Subsection~\ref{sec:tuning} and
$z\gtrsim q^{-\eta/2}$ on $\mathcal J$, every central resonant mode $m\in B$ at candidate $y$
defines a mark (since $O(z/P+q^{-4}z^{-3})=O(q^{-2})$). For fixed $m\in\mathcal J$, with $t,z$ evaluated
at $V=0$, the $y$-scales of $y\mapsto f(m,y)$ are
\[
 \Lambda\asymp b^2q^{-2}t^2/z,\qquad U_0\asymp q^3z^2/b,\qquad
 S\asymp sq/b,\qquad E=Cq^{-2}.
\]
Apply the unimodular Dirichlet shear in $y$ with parameter $A_*\asymp\max\{1,\sqrt{E/\Lambda}\}\lesssim
1+s/t$. The scales obey $S\sqrt\Lambda\asymp st/\sqrt z$ and $\Lambda U_0\asymp bqt^2z\to\infty$. On each
residue class modulo $b_1=\max\{1,\lceil A_*/d\rceil\}$, we have $d^2\Lambda S=o(1)$,
$E_1/\Lambda_1=O(1)$, and $S_1\le CS/(b_1d)+C$. The scale $H_1=\min\{S_1,\Lambda_1^{-1/2}\}$ satisfies
\[
 H_1^5/U_1^3\lesssim
 S^5/(b_1^2d^2U_0^3)+b_1^{-2}\sqrt{d^3\Lambda}=o(1),
\]
with $d,b_1\le q^{C(\eta+\gamma)}$. Endpoint rounding changes $X$ by $O(d^2E)=o(1)$. The estimate in Lemma~\ref{lem:stripcount}(i), summed over the residue
classes, bounds the number of marks by $O(L_q^2b_1(1+S\sqrt{d\Lambda}))$. Thus
\begin{equation}\label{eq:rowlog}
 \#\{y:(m,y)\text{ is a mark}\}
 \le CL_q^2\Bigl(1+\frac{s}{t}\Bigr)
             \Bigl(1+\frac{st}{\sqrt z}\Bigr).
\end{equation}

\begin{proposition}\label{prop:mult}
After removing $o(qs^2)$ candidates from \eqref{eq:path}, each
$m\in\mathcal J$ has at most $C_\gamma$ retained marks. At least
$c'qs^2$ of the remaining candidates satisfy \eqref{eq:rawcount} and
$|B|\le C_\gamma q^{2\gamma}$.
\end{proposition}

\begin{proof}\phantomsection\label{pf-prop:mult}
First remove every candidate marked at an order with
$1-t\le2s^{5/2}$. The weight $(1-t)^{-1/4}$ in \eqref{eq:rowlog}
is integrable, and summation over these orders bounds their total
number of marks by
\[
 O\bigl(L_q^2(qs^{5/2}+qs^{23/8}+q^{2\eta})\bigr)=o(qs^2).
\]
On the remaining rows, $z\gtrsim s^{5/4}$. If $t\ge s^{7/8}$, the
scale estimates give
\[
 \Lambda S^2\lesssim s^{3/4},
 \qquad
 \frac{E}{\Lambda}\lesssim s^{1/4},
 \qquad
 \frac{S^5}{U_0^3}\lesssim q^{-4}z^{-6}=o(q^{-1}).
\]
Lemma~\ref{lem:stripcount}(ii) then gives $O_\gamma(1)$ marks on each
such row.

Consider a remaining dyadic block $t\asymp u$, where
$q^{-\eta}\lesssim u\le Cs^{7/8}$. Put
\[
 L_*=\frac{s^{7/8}}{u},
 \qquad
 D_*=\lceil s^{-1}u^{-2}\rceil,
\]
and define
\[
 \beta(m)=f_y(m,0)+bm=b\Phi_V(m,0)+bm.
\]
We have
\[
 \beta'(m)=\frac{bN'}{\pi}
 \left(\arcsin t-\frac{(A_0-1)t}{z}\right),
 \qquad
 -\beta'(m)\asymp bu^3.
\]
The range of $\beta$ on the block has length $O(bqu^4)$.

Discard the candidates marked on rows satisfying
\[
 \|j\beta(m)\|_{\mathbb Z}\le D_*^{-1}
\]
for some integer $1\le j<L_*$. For each $j$, there are
$O(1+jbqu^4)$ possible integers $a$, and each inequality
$|j\beta(m)-a|\le D_*^{-1}$ holds at
$O(1+(jD_*bu^3)^{-1})$ integer orders $m$.
The sum over $j$, with \eqref{eq:rowlog}, bounds the number
of marks on these rows by
\[
 CL_q^2\Bigl(1+\frac{s}{u}\Bigr)
 \left(
 L_*+bqu^4L_*^2+\frac{quL_*}{D_*}
       +\frac{L_q}{D_*bu^3}
 \right).
\]
The number of candidates discarded over all dyadic $u\in[q^{-\eta},Cs^{7/8}]$
is $O(L_q^4(qs^{5/2}+q^{2\eta}))=o(qs^2)$.

For each surviving row, Dirichlet's theorem gives integers $1\le j\le D_*$ and $a_*$ with
$|j\beta(m)-a_*|\le D_*^{-1}$. After subtraction of $jbm$ from $a_*$ and reduction to lowest
terms, the numerator $a$ and denominator $j$ satisfy
$|jf_y(m,0)-a|\le D_*^{-1}$. The preceding exclusion gives $L_*\le j\le D_*$. For the unimodular shear with denominator $j$, the bound
$D_*^2\Lambda S\lesssim q^{-1}s^{-2}u^{-2}=o(1)$ implies $|j\chi'-1|\le1/2+o(1)$.
The transformed graph has domain length $S'\asymp S/j\gtrsim qs^3u^2\gtrsim q^{1-3\gamma-2\eta}\to\infty$ after an
$O(j^2E)=o(1)$ adjustment at the endpoints. Its curvature is $\Lambda'\asymp j^3\Lambda$,
and its derivative scale satisfies $(U')^{-1}\asymp j/U_0+j^3\Lambda$ with $\Lambda'U'\gtrsim1$.
The strip parameters obey
\begin{gather*}
 \Lambda'(S')^2\lesssim js^2u^2\lesssim s,\qquad
 \frac{jE}{\Lambda'}\lesssim \frac{s^2}{j^2u^2}\lesssim s^{1/4},\\
 \frac{(S')^5}{(U')^3}\lesssim \frac{S^5}{j^2U_0^3}+j^4\Lambda^3S^5
       \lesssim q^{-4}+q^{-1}u^{-2}.
\end{gather*}
Lemma~\ref{lem:stripcount}(ii) bounds the retained marks on row $m$ by $O_\gamma(1)$.
There are $O(q)$ rows, with $O_\gamma(q)$ retained marks in total.
For the candidates in
\eqref{eq:rawcount}, Markov's inequality shows that at least $c'qs^2$ of them satisfy
\[
 |B|\le C_\gamma q^{2\gamma}.
\]
\end{proof}

\subsection{Definable graphs and polynomial relations}\label{sec:graphs}\label{sec:pair}\label{sec:algebra}
For the algebraic curves in
Subsections~\ref{sec:algebra} and \ref{sec:branches},
the estimate below is uniform in the coefficients, even when they vary
between angular blocks. The proof uses cell decomposition and monotonicity
for definable families in the o-minimal structure
$\mathbb R_{\mathrm{an}}$ (see \cite{loi,VanDenDries}).

In Theorem~\ref{thm:graph}, ``definable family'' means one of the fixed-
format families obtained earlier in this section after removing pole,
discriminant, and endpoint fibers.  More precisely, the formulas are
restricted-analytic on finitely many fixed cells, have uniformly bounded
degree and parameter dimension, and the same finite list of families is
used for every $q$, every angular block, and every bounded shift $h$.
The constants in the counting statement are uniform over those cells and
parameters; they are not allowed to depend on a newly chosen family as
$q$ varies.

\begin{theorem}\label{thm:graph}
Fix a sufficiently small $\rho>0$ and one of these fixed-format definable
families of
functions. Partition $\mathcal J$ into consecutive blocks of
length $\lfloor q^\rho\rfloor$, and select a bounded number of
graphs from the family on each block. There exist $\xi,\tau>0$
such that, for sufficiently small $\eta,\gamma>0$, at most
$O(q^{1-\tau})$ orders $m\in\mathcal J$ carry a mark $(m,y)$
within vertical distance $q^\xi$ of one of the selected graphs.
The constants are uniform over the graph choices on all blocks.
\end{theorem}

\begin{proof}\phantomsection\label{pf-thm:graph}
Put
\[
 \sigma=\frac{\rho}{2},\qquad
 D_0=\left\lceil\frac6\sigma\right\rceil,\qquad
 J=3D_0+12,\qquad
 a_0=\frac{\sigma}{1000(D_0+1)}.
\]
Truncate each chosen function $\phi$ to the range
$[0,Csq/b]\subset[0,Cq]$. Uniform cell decomposition divides each
block into $O(1)$ intervals on which
$\phi,\phi',\ldots,\phi^{(D_0+1)}$ have constant sign and are
monotone. Remove the orders within $2q^\sigma$ of the subdivision
endpoints. The total loss over all blocks is
\[
 O(q^{1-\rho+\sigma})=O(q^{1-\rho/2})
\]
orders.

At a remaining point $m$, take a $j$th finite difference in the
direction in which $|\phi^{(j)}|$ does not decrease, with step
comparable to $q^\sigma/j$. Since $\phi^{(j)}$ has constant sign,
the modulus of this difference is bounded below by a constant
multiple of
\[
 (q^\sigma/j)^j|\phi^{(j)}(m)|.
\]
Its modulus is also at most $2^j\sup|\phi|\lesssim q$. Thus
\[
 |\phi^{(j)}(m)|\le C_jq^{1-j\sigma},
 \qquad 1\le j\le D_0+1.
\]

Subdivide the surviving pieces into intervals of length
$\asymp q^{a_0}$ and merge the last fragment with its neighbor.
Pieces shorter than $q^{a_0}$ may be discarded at a total cost
of $O(q^{1-\rho+a_0})$ orders. On each remaining interval,
Taylor's theorem approximates $\phi$ by a real polynomial of
degree $D_0$, with error
\[
 O\!\left(q^{1-(D_0+1)(\sigma-a_0)}\right)=O(q^{-3}).
\]

By Theorem~1.1 of Maynard \cite{maynard}, applied to the
zero-constant-term polynomial $f(x)=\alpha x^j$, there is a constant
$\theta\in(0,1/4)$, depending only on $D_0$, with the following
property: for each $1\le j\le D_0$, each $Z\ge2$, and each
$\alpha\in\mathbb R$, some integer $1\le n<Z$ satisfies
\[
 \|\alpha n^j\|_{\mathbb Z}\le C_{D_0}Z^{-\theta}.
\]
In the application below the relevant polynomials are the zero-constant-term
polynomials $f(x)=\alpha x^j$, so the hypotheses of Maynard's theorem apply
directly; the exponent is chosen uniformly for $1\le j\le D_0$.
Define
\[
 b_{D_0}=a_0,\qquad
 b_{j-1}=\frac{\theta b_j}{16(D_0+1)}
 \quad (j=D_0,\ldots,1),
 \qquad
 \lambda=b_0.
\]
Start with the degree-$D_0$ Taylor polynomial on an interval
of $\asymp q^{b_{D_0}}$ consecutive integers and apply the preceding
approximation one degree at a time.

Suppose that at stage $j$ the current parameter ranges over
$\asymp q^{b_j}$ consecutive integers and the remaining real
polynomial has coefficient $\alpha$ in degree $j$.
Choose
\[
 1\le n_j\le q^{b_j/4},
 \qquad
 \|\alpha n_j^j\|_{\mathbb Z}
       \le C_{D_0}q^{-\theta b_j/4},
\]
where we take $n_j=1$ when $\alpha=0$. Each residue class modulo $n_j$
contains $\gtrsim q^{3b_j/4}$ elements. Divide it into consecutive
subblocks whose lengths lie in
\[
 \bigl[\lfloor q^{b_{j-1}}\rfloor,\,
       2\lfloor q^{b_{j-1}}\rfloor\bigr].
\]
On such a subblock, write the current parameter as
$u_0+n_jv$, with $0\le v\le2q^{b_{j-1}}$.

The coefficient of $v^j$ is $\alpha n_j^j$, and replacement by the
nearest integer changes the polynomial by at most
\[
 C_{D_0}q^{-\theta b_j/4}(2q^{b_{j-1}})^j=o(1).
\]
The integer polynomials extracted at earlier stages remain
integer polynomials under the substitution $u=u_0+n_jv$.
Remove the new integer multiple of $v^j$ and include
the fractional part in the error. The remaining real polynomial
has degree at most $j-1$.

After stage $j=1$, we round the constant term to obtain an
integer polynomial $p_*(w)$ with
\[
 \phi(m_b+nw)=p_*(w)+O(1)
\]
on progressions
\[
 m=m_b+nw,\qquad
 \text{length}\asymp q^\lambda,\qquad
 n=\prod_{j=1}^{D_0}n_j
   \le Cq^{\sum_{j=1}^{D_0}b_j/4}
   \le Cq^{a_0}.
\]
For each chosen graph these progressions are disjoint. Since
only a bounded number of graphs were selected on each block,
there are $O(q^{1-\lambda})$ progressions in total.

Fix one progression. A mark within $q^\xi$ of $\phi$ has the
form
\[
 y=p_*(w)+e_0,\qquad
 e_0\in\mathbb Z,\qquad |e_0|\le Cq^\xi.
\]
There are $O(q^\xi)$ possible offsets. For a fixed
offset, expand $V=by$ at an integer node $w_*$:
\[
 V=V_*+\sum_{j=1}^{D}a_j(w-w_*)^j,
 \qquad D\le D_0,\qquad a_j\in b\mathbb Z,
\]
where $a_D\ne0$ if $D\ge1$.

To estimate these coefficients, compare $p_*$ with the
degree-$D_0$ Taylor polynomial of $\phi(m_b+nw)$ at $w_*$.
Their difference is uniformly bounded on an interval of length
$\asymp q^\lambda$. After rescaling to $[0,1]$, polynomial interpolation and
the derivative bounds for $\phi$ give
\[
 |a_j|
 \le Cb\left(q(n/q^\sigma)^j+q^{-j\lambda}\right)
 \le q^{1-\sigma/2},
 \qquad 1\le j\le D,
\]
provided $\gamma<\sigma/4$ and $q$ is sufficiently large.

\smallskip

Choose
\[
 \omega=\frac{\lambda}{1000(J+1)^2},\qquad
 \epsilon_0=\frac{\omega}{1000(J+1)},\qquad
 \xi=\frac{\epsilon_0}{10}.
\]
For a fixed offset, a progression carrying at most
$q^{\lambda-\epsilon_0}$ marks contributes at most this number
of orders. The total over all progressions and offsets is
\[
 O\!\left(q^{1-\lambda}q^\xi
                 q^{\lambda-\epsilon_0}\right)
 =O(q^{1-\epsilon_0+\xi}).
\]
For the remaining count, we distinguish $D\le2$, $D\ge4$, and
$D=3$.

Assume first that $D\le2$. Then $V$ is a polynomial of degree at
most two in the continuous variable $m$. The set defined by
$0\le V(m)\le Csq$ is a union of at most two intervals. An interval of
$m$-length less than one contains at most one mark. On an
interval of length at least one, Lagrange interpolation gives
\[
 |V'(m)|+|V''(m)|\le Csq.
\]
Write $p=V'(m)$ and $a=V''(m)$. Define
$D_p=\partial_m+p\partial_V$ and treat $p$ as fixed when applying
$D_p$. Since $V'''=0$, the chain rule reads
\[
 \frac{d^5}{dm^5}\Phi(m,V(m))
 =D_p^5\Phi+10aD_p^3\Phi_V+15a^2D_p\Phi_{VV}.
\]
The leading term is
\[
 \partial_m^5\Phi
 =\frac{N^5(9t+6t^3)}{\pi r^4z^7}.
\]
All terms containing $p$ are smaller by a relative factor
$O(q^{-1+C\eta})$. The other two contributions are
$10a\Phi_{mmmV}$ and $15a^2\partial_m\Phi_{VV}$.
By \eqref{eq:derivatives}, both retain the factor $t$ and are
smaller than the leading term by relative factors $O(s)$ and
$O(s^2)$, respectively. The fifth derivative satisfies
\[
 cq^{-1-\eta}
 \le \frac{d^5}{dm^5}\Phi(m,V(m))
 \le Cq^{-1+C\eta}.
\]

Suppose that one component contains six distinct marks, at
$m_1,\ldots,m_6$, and let $\kappa_r$ be the nearest integer to
$\Phi(m_r,V(m_r))$. The fifth divided difference is positive.
If the six function values are replaced by $\kappa_r$, the change is
$O(q^{-2})$, since the nodes are distinct integers and
$|\Phi-\kappa_r|\le Cq^{-2}$. The resulting divided difference
remains nonzero for large $q$. Equivalently, the integer
determinant with columns
\[
 (1,m,m^2,m^3,m^4,\kappa)
\]
does not vanish.

After translation by $m_1$, the nodes satisfy
$|m-m_1|=O(q^{a_0+\lambda})$, and the determinant has modulus
at most
\[
 C\left(
 q^{-1+C\eta+15(a_0+\lambda)}
 +q^{-2+10(a_0+\lambda)}
 \right)<1,
\]
because $\lambda\ll a_0\ll1/20$. This contradicts integrality.
Thus each component contains at most five marks, and each
progression and offset with $D\le2$ contains at most ten.
Their total contribution is
\[
 O(q^{1-\lambda+\xi}).
\]

\smallskip

For $D\ge3$, we need only consider a fixed progression and offset
carrying more than $q^{\lambda-\epsilon_0}$ marks. The
$w$-range has length $\asymp q^\lambda$, so some subinterval
of length $2q^\omega$ contains
$\gtrsim q^{\omega-\epsilon_0}$ marks.
Choose $J+1$ of them, $w_0<\cdots<w_J$, with pairwise separation at least
$c_Jq^{\omega-\epsilon_0}$.
Expand $\Phi(m_*+nv,V_*+W)$ at $w_*=w_0$ (with $v=w-w_0$ and $W=\sum_{j=1}^Da_jv^j=O(q)$ on $|v|\le2q^\omega$)
to order $8$ in the first variable and order $3$ in the second. The resulting polynomial has degree at most $8+3D<J$, with uniform error
$O(q^{-4+C\eta}+q^{-5+C\eta+9(a_0+\omega)})$. Denote by $c$ the coefficient of $v^{2D}$ in this
Taylor polynomial and by $c'\in\mathbb Q$ the coefficient of $v^{2D}$ in the degree-$J$ Lagrange
interpolant of the integer values $\kappa(w_0),\ldots,\kappa(w_J)$. Standard Vandermonde denominator
and Lagrange remainder estimates give
\begin{equation}\label{eq:vander}
 \den(c')\le Cq^{J(J+1)\omega/2},\qquad
 |c-c'|\le Cq^{-2-2D\omega+J\epsilon_0}.
\end{equation}
Let $\Phi_{ij}=\partial_m^i\partial_V^j\Phi(m_*,V_*)$. The term of bidegree $(i,j)$ contributes
$(i!j!)^{-1}n^i\Phi_{ij}[v^{2D-i}](W^j)$ to $c$. Set $M=q^{1-\sigma/2}\ge\max_r|a_r|$. Since
$q^2n^i|\Phi_{ij}|=O(q^{6-i-3j+ia_0+C\eta})$, the contributions to $c$ are as follows:
\begin{itemize}[nosep,leftmargin=1.8em]
\item For $(i,j)=(0,2)$, the contribution is $\frac12\Phi_{02}a_D^2$.
\item For $(i,j)=(1,2)$, the coefficient is $2a_Da_{D-1}$, with contribution $q^{-2}\cdot O(|a_D|q^{-\sigma/2+a_0+C\eta})$.
\item For $j=2,\,i\ge2$, the contribution is $q^{-2}\cdot O(q^{2-i+ia_0-\sigma+C\eta})$ by $|[v^{2D-i}]W^2|\lesssim M^2$.
\item For $j=3$, the contribution is $q^{-2}\cdot O(q^{-i(1-a_0)-3\sigma/2+C\eta})$ by $|[v^{2D-i}]W^3|\lesssim M^3$.
\item The case $j=1$ requires $2D-i\le D$, or equivalently $i\ge D$. Terms with $i\ge4$ contribute
$q^{-2}\cdot O(q^{4-i+ia_0-\sigma/2+C\eta})$, while for $D=3$ we retain $(i,j)=(3,1)$.
\item $j=0$ requires $i=2D\le8$ and contributes $\frac{1}{(2D)!}n^{2D}\Phi_{2D,0}=q^{-2}\cdot
O(q^{6-2D+2Da_0+C\eta})$.
\end{itemize}
When $D\ge4$, all terms of bidegree different from $(0,2)$ are bounded by $q^{-2}\cdot O(q^{-\sigma/3}(1+|a_D|))$
once $\eta$ is small relative to $\sigma$. Since $\Phi_{02}\ge cq^{-2-2\eta}$ and $a_D\in
b\mathbb Z\setminus\{0\}$, we have $c=\frac12\Phi_{02}a_D^2(1+o(1))\gtrsim q^{-2-2\eta}$.
The bound $|a_D|\le M=q^{1-\sigma/2}$ also gives $|c|\lesssim q^{-\sigma+C\eta}\ll q^{-J(J+1)\omega/2}$ (because
$\omega\ll\lambda\ll a_0\ll\sigma$). By \eqref{eq:vander}, the inequality $|c'|<\den(c')^{-1}$ implies $c'=0$.
But then $|c|=|c-c'|\lesssim q^{-2-2D\omega+J\epsilon_0}\ll q^{-2-2\eta}$ (for $2\eta<\omega$), a
contradiction. No dense progression with $D\ge4$ exists.

\smallskip
For $D=3$, the terms of bidegrees $(3,1)$ and $(6,0)$ must also be retained. The bound
$|a_3|\le M$ again implies $|c|\ll\den(c')^{-1}$, and thus $c'=0$. The three leading terms are
\[
 c=\frac12\Phi_{02}a_3^2+\frac16 n^3\Phi_{31}a_3
               +\frac1{720}n^6\Phi_{60}+E,\qquad
 q^2|E|\lesssim q^{-\sigma/4}(1+|a_3|),
\]
and $|c|\lesssim q^{-2-6\omega+J\epsilon_0}$. Set $\epsilon_1=\omega/1000$. If $|a_3|>n^3q^{\epsilon_1}$,
then $\frac12\Phi_{02}a_3^2$ dominates both $n^3\Phi_{31}a_3$ and $n^6\Phi_{60}$. This would give $|c|\gtrsim
q^{-2-2\eta+2\epsilon_1}$, which contradicts $|c|\lesssim q^{-2-5\omega}$. We must have $|a_3|\le n^3q^{\epsilon_1}$.
Set $\chi=N'r^3/N^4$ and $u_3=\chi a_3/n^3$. Multiply the three principal terms of $c$ by
$720\pi r^5z^9/(N^6n^6)\asymp q^2n^{-6}z^9$. The identities \eqref{eq:derivatives} give the bivariate polynomial
\begin{align*}
 P_A(t,u)={}&9+72t^2+24t^4+120ut(4-3A-t^2)(1-t^2)^2\\
             &+360u^2(1-A)^2t^2(1-t^2)^4
\end{align*}
whose value $P_{A_0}(t,u_3)$ has modulus $O(n^{-6}q^{-5\omega})$. Define
\[
 A_c=A_0(0),\qquad \chi_c=\frac{2r(0)^3}{N(0)^4},\qquad
 \nu_c=\frac{N(0)}{r(0)}.
\]
These constants depend only on the candidate progression \eqref{eq:path}, not on the angular
block, the chosen graph, or the offset $e_0$. At the anchor, the replacement of $(A_0,\chi,N/r)$ by
$(A_c,\chi_c,\nu_c)$ changes the value of the polynomial by $O(q^{-2+2\epsilon_1})$. The change from the anchor to any other order
in the block is $O(q^{-1+\rho+2\epsilon_1})$. Both errors are
$o(n^{-6}q^{-5\omega})$, since $n\le Cq^{a_0}$ and
$6a_0+5\omega+\rho+2\epsilon_1<1$. Every order on the dense cubic progression
satisfies
\begin{equation}\label{eq:resultanttest}
 \bigl|P_{A_c}(m\nu_c,\chi_c a_3/n^3)\bigr|\lesssim n^{-6}q^{-5\omega}.
\end{equation}

Form the resultant $Q_A(t)=\Res_u(P_A,\partial_tP_A)$, a polynomial in $t$ of degree $\le40$. At
$A=2$, the $u$-discriminant of $P_2(t,u)$ equals $1440t^2(1-t^2)^4(31-32t^2-14t^4)$. Away from its
isolated roots, any common zero branch $u(t)$ of $P_2$ and $\partial_tP_2$ would satisfy
$u'(t)=0$, which is impossible because $P_2(t,u)$ has no root with constant $u$ ($P_2(0,u)=9\ne0$).
We have $Q_2\not\equiv0$.
Continuity ($A_c=2+O(q^{-2})$) keeps the maximum modulus of $Q_{A_c}$ on
$[0,1]$ uniformly bounded away from zero. Remez/Lagrange interpolation bounds the measure of
$\{t\in[0,1]:|Q_{A_c}(t)|\le q^{-\omega}\}$ by $Cq^{-\omega/40}$. We discard at most
$O(1+q^{1-\omega/40})$ corresponding orders $m$. On the complement, B\'ezout's identity gives
$Q_{A_c}=L_1P_{A_c}+L_2\partial_tP_{A_c}$ with $\deg_u L_i\le1$ and bounded coefficients. Since
$|u_3|\lesssim q^{\epsilon_1}$, the estimate \eqref{eq:resultanttest} implies
$|\partial_tP_{A_c}(m\nu_c,\chi_ca_3/n^3)|\gtrsim q^{-\omega-2\epsilon_1}$. Split $[0,1]$ into
boundedly many intervals on which $t\mapsto\partial_tP_{A_c}(t,u_3)$ is monotone. Each sublevel interval of \eqref{eq:resultanttest} has length at most $O(n^{-6}q^{-4\omega+2\epsilon_1})$ and contains at most
$O(1+qn^{-6}q^{-4\omega+2\epsilon_1})$ lattice multiples $m\nu_c$ ($\nu_c\asymp q^{-1}$) per pair
$(n,a_3)$. The sum over the $O(n^3q^{\epsilon_1})$ integer multiples $a_3\in b\mathbb Z$ and then
over $1\le n\le Cq^{a_0}$ (using $\sum_{n\ge1}n^{-3}<\infty$) is at most
$O(q^{4a_0+2\epsilon_1}+q^{1-4\omega+3\epsilon_1})$ orders. Since $4a_0<1/2$, choose
$\tau=\epsilon_0/2$ and take $\eta,\gamma$ sufficiently small. This completes the proof.
\end{proof}

We call a subset of $\mathcal J$ \emph{negligible} if it has cardinality $O(q^{1-\tau})$ for some
fixed $\tau>0$. In Proposition~\ref{prop:exceptional}, we choose $\gamma$ so that $2\gamma<\tau$
for every such exponent used in the proof.

\begin{lemma}\label{lem:sublevel}
Fix an integer $J_0\ge1$ and $\xi'>0$. Let $I$ be an interval, fix $m$, and suppose that
$E(m,\cdot)\in C^{J_0}(I)$ satisfies $|E(m,v)|\le w_q$ for every $v\in I$. Suppose also that
$\partial_y^j E(m,\cdot)$ has constant sign and is monotone on $I$ for $1\le j\le J_0$.
At every $y\in I$ whose distance from the endpoints of $I$ is at least $q^{\xi'}$,
\begin{equation}\label{eq:sublevel}
 |\partial_y^j E(m,y)|\le C_j w_q q^{-j\xi'}\qquad (1\le j\le J_0),
\end{equation}
where $C_j$ depends only on $j$ and $J_0$.
\end{lemma}
\begin{proof}
For each $j$, take the $j$th forward difference of step $q^{\xi'}/(2J_0)$ in the direction where
$|\partial_y^j E|$ is nondecreasing. The endpoint distance keeps all its nodes in $I$.
The difference has modulus at most $2^j w_q$, while its integral representation and the constant
sign of $\partial_y^j E$ bound it below by
$(q^{\xi'}/(2J_0))^j|\partial_y^j E(m,y)|$. This gives \eqref{eq:sublevel}.
\end{proof}

To apply the lemma, let $E$ range over a fixed definable family and decompose
$|E(m,y)|\le w_q$ into vertical intervals on which its first $J_0$ $y$-derivatives have constant
sign and are monotone. Choose $\xi'>0$ no larger than the exponent supplied by
Theorem~\ref{thm:graph} for the endpoint graphs. For sufficiently small $\eta,\gamma$, that theorem
discards only a negligible set of orders near those graphs, and \eqref{eq:sublevel} holds at all
remaining marks in the sublevel set. The same estimate applies to smooth real branches of
algebraic curves of bounded degree after removing their discriminant and pole fibers. These
fibers contain only $O(1)$ orders per block.

\begin{proposition}\label{prop:pair}
Fix $0<\vartheta\le1/4$ and a nonzero integer $h$. For sufficiently small $\eta,\gamma>0$, there
exists $\delta>2\gamma$ such that at most $O_h(q^{1-\delta})$ central orders $m\in\mathcal J$ admit
a candidate integer $y$ satisfying simultaneously
\[
 \|f(m,y)\|_{\mathbb Z}\le Cq^{-2},\qquad
 \|f(m+h,y)\|_{\mathbb Z}\le Cq^{-1-\vartheta}.
\]
Here $\delta$ and the upper thresholds for $\eta,\gamma$ are independent of $h$. The bound
sums over any fixed finite range $0<|h|\le H_0$.
\end{proposition}
\begin{proof}\phantomsection\label{pf-prop:pair}
Choose $\epsilon=\vartheta/1000$ and $n=\lceil10^5/\vartheta\rceil$. Set $K=n+8$ and take
$0<\rho<\min\{10^{-6},\epsilon/[100(K+1)^2]\}$. Work on a block of length $H=\lfloor q^\rho\rfloor$
in $\mathcal J$ with local coordinate $x=m-m_0$, and set $g(m,y)=f(m+h,y)-f(m,y)$. Let
$f_j(x)=\partial_y^jf(m_0+x,0)/j!$ and $g_j(x)=\partial_y^jg(m_0+x,0)/j!$, and let $p_j,t_j\in\mathbb R[x]$
be their degree-$8$ Taylor polynomials at $x=0$. By \eqref{eq:derivatives}, the derivatives of $g$ gain a factor $q^{-1+C\eta}$ relative to those
of $f$. Also, $0\le y\le Csq/b\le q$ for sufficiently small $\gamma$.

We first construct auxiliary integer polynomials $A,B\in\mathbb Z[x]$ of degree $\le n$ satisfying
$|[x^i]A|\le q^{2-\epsilon}H^{-i}$, $|[x^i]B|\le q^{1+\vartheta-\epsilon}H^{-i}$, and
\[
 \bigl\|[x^i](A p_j+B t_j)\bigr\|_{\mathbb Z}\le q^{-j-\epsilon}H^{-i}
       \qquad (j=1,2,\ 0\le i\le K).
\]
Inside quarter-width boxes the number of integer polynomial pairs $(A,B)$ has base-$q$
logarithm $(3+\vartheta-2\epsilon)(n+1)-\rho n(n+1)+o(1)$. A partition of
$\T^{2(K+1)}$ into bins of half-widths $\frac12q^{-j-\epsilon}H^{-i}$ uses at most
$q^{(3+2\epsilon)(n+9)+\rho(n+8)(n+9)+o(1)}$ bins. With the chosen $n,\epsilon,\rho$, the first count is larger by a factor
$q^{(\vartheta-6\epsilon)(n+1)}$. Differences within a bin containing the most pairs give at
least this many distinct pairs $(A,B)$.

Round $Ap_1+Bt_1$ coefficientwise to $U\in\mathbb Z[x]$. For $j=2$, since
$f_2=\frac12b^2\Phi_{VV}\lesssim q^{-2+2\gamma+C\eta}$ and $g_2\lesssim_h q^{-3+2\gamma+C\eta}$,
every weighted coefficient $H^i|[x^i](Ap_2+Bt_2)|$ is $O(q^{-\epsilon+2\gamma+C\eta})=o(1)$ once
$2\gamma+C\eta<\epsilon/2$. Its nearest integer is zero. Restore the degree-$9$
angular Taylor remainders on $|x|\le H$. The resulting bounds are
\begin{equation}\label{eq:pairbounds}
 |Af_1+Bg_1-U|\lesssim_h q^{-1-\epsilon},\qquad
 |A+\chi B|\lesssim_h q^{-\epsilon+2\eta},\qquad
 \chi(m)=\frac{g_2}{f_2}=\Bigl(1+\frac hm\Bigr)^2\frac{z}{z_h}-1,
\end{equation}
where $z_h$ is evaluated at $(m+h,V=0)$. Any nonzero pair $(A,B)$ has $B\ne0$, as
$B=0$ would imply $|A(x)|<1$ at all $n+1$ initial integers $x$. At any simultaneous mark $(m,y)$ with
nearest integers $\kappa,\iota$ to $f(m,y),g(m,y)$, expand $f,g$ in $y$ through order $2$. The
cubic $y^3$ and degree-$9$ $x^9$ tails multiplied by $A$ cost
$O(q^{-\epsilon+3\gamma+C\eta}+q^{-3-\epsilon+9\rho+C\eta})=o(q^{-\epsilon/2})$. The resulting bound is
\[
 \bigl|A(x)\kappa+B(x)\iota-U(x)y-\bigl(A(x)p_0(x)+B(x)t_0(x)\bigr)\bigr|\le q^{-\epsilon/2}.
\]

Set $\delta_0=\min\{\rho/10,\epsilon/[1000(K+1)^2]\}$. Blocks containing $\le Hq^{-\delta_0}$ doubly
marked orders $x$ contribute $O(q^{1-\delta_0})$ overall. On any denser block, pigeonholing selects
$K+1$ distinct marked integer abscissas $x_0<\cdots<x_K$ inside a short subinterval of length
$\le C_Kq^{\delta_0}$. Their positive integer Vandermonde product $D_0=\prod_{0\le r<s\le K}(x_s-x_r)$
satisfies $D_0\le q^{\epsilon/50}$. The degree-$K$ Lagrange interpolant of $A\kappa+B\iota-Uy$ at
these $K+1$ nodes lies in $D_0^{-1}\mathbb Z[x]$. At every other mark $x$ in the block (with
pairwise node differences $\ge1$ in the Lagrange denominators), the interpolation discrepancy
multiplied by $D_0$ is an integer of modulus at most $C_KD_0H^Kq^{-\epsilon/2}<1$ and must be zero. The identity
\[
 D_0\bigl(A(x)\kappa+B(x)\iota-U(x)y\bigr)=W(x)\in\mathbb Z[x]
\]
holds at every mark $(x,y,\kappa,\iota)$ of the dense block, including multiple marks sharing an
order $x$.
We distinguish cases according to the rank of the vectors $(A,B,-U)$ over $\mathbb Q(x)$.
\begin{itemize}[leftmargin=1.8em]
\item \emph{Rank $\ge2$ over $\mathbb Q(x)$.} If the $(A,B)$ projections have rank $2$, choose two
triples with linearly independent projections. Eliminating $\iota$ expresses $\kappa=p(x)+t(x)y$ with $p,t\in\mathbb Q(x)$ of bounded degree. The estimate
\eqref{eq:sublevel}, applied to $f(m,y)-p(x)-t(x)y$, gives $|f_{yy}|\lesssim q^{-2-2\xi'}$ away from
negligible orders. This contradicts $f_{yy}\gtrsim q^{-2-2\eta}$ once $\eta<\xi'$. If instead the
$(A,B)$ projections have rank $1$, the projection from the span of the triples
has a nontrivial kernel. A nonzero triple in this kernel has nonzero $y$
coefficient, yielding a rational graph $y=r(x)$.
Theorem~\ref{thm:graph} bounds the number of corresponding orders by $O(q^{1-\tau_\rho})$, apart
from $O(1)$ pole fibers per block.

\item \emph{Rank $1$ over $\mathbb Q(x)$.} Let $(A_*,B_*,-U_*)\in\mathbb Z[x]^3$ be a primitive
generator over $\mathbb Q(x)$. By Gauss's lemma, each of the $\ge q^{(\vartheta-6\epsilon)(n+1)}$
triples equals $T(x)(A_*,B_*,-U_*)$ for a distinct $T\in\mathbb Z[x]$ of degree $\le n$. Some
$T$ has a coefficient of modulus $\ge q^{\vartheta-7\epsilon}$. It follows that $\sup_{[0,H]}|T|\ge
c_nq^{\vartheta-7\epsilon}$ and $|T(x)|\ge q^{\vartheta-8\epsilon}$ on a subinterval $I_*\subset[0,H]$
of length $\ge c_nH$. Divide \eqref{eq:pairbounds} by $T$ on $I_*$, and write
$L(m)=b\Phi_V(m,0)=f_1(x)$ and $\Delta_hL(m)=L(m+h)-L(m)=g_1(x)$. The bounds on $I_*$ are
\[
 |B_*|\le q^{1+8\epsilon},\quad |A_*|\le q^{10\epsilon},\quad
 |A_*L+B_*\Delta_hL-U_*|\le q^{-1-\vartheta+10\epsilon},\quad
 |A_*+\chi B_*|\le q^{-\vartheta+10\epsilon}.
\]
Pick an integer center $m_*$ inside $I_*$ with $m_*,\ldots,m_*+n+2\in I_*$, and expand $A_*,B_*$ in
powers of $v=m-m_*$ with integer coefficients $a_j,b_j$. With $|\chi'(m)|\lesssim_h q^{-2+C\eta}$,
freeze $\chi_*=\chi(m_*)$ on $I_*$ and interpolate to obtain
\begin{equation}\label{eq:smallpair}
 |a_j|\le q^{12\epsilon},\qquad |b_j|\le q^{1+12\epsilon},\qquad
 |a_j+\chi_* b_j|\le q^{-\vartheta+12\epsilon},
\end{equation}
which implies $\deg A_*\le k=\deg B_*$. Direct differentiation of $L(m)=b\Phi_V(m,0)$ gives
\begin{align*}
 L''&=\frac{bN'N}{\pi rz}\Bigl((2-A_0)+(1-A_0)\frac{t^2}{z^2}\Bigr),
       &|L''|&\gtrsim b q^{-1-2\eta},\\
 \chi&=\frac hm\frac{2-t^2}{1-t^2}+O_h(q^{-2+C\eta}),
       &\frac{hL'''}{\chi L''}&=\frac{2+t^2}{2-t^2}+O_h(q^{-1+C\eta})
\end{align*}
(using $L'''/L''=(N/r)(2/t+3t/z^2)$ at $A_0=2$ and the $O(q^{-2})$ correction).
The same differentiation gives
$|L^{(j)}|\lesssim_j bq^{1-j+C\eta}$.

Set $Z(m)=A_*(m)L(m)+B_*(m)\Delta_hL(m)$. For any integer $r\ge1$, integrating $Z^{(r)}(m_*+u_1+\cdots+u_r)$
over $[0,1]^r$ relates the $r$th unit forward difference $\Delta^rZ(m_*)$ to the Taylor coefficient:
\[
 \frac{\Delta^rZ(m_*)}{r!}=[v^r]Z(m_*+v)
     +O_r\!\left(\sup_{0\le v\le r}|Z^{(r+1)}(m_*+v)|\right).
\]
Use $\Delta_hL^{(j)}=hL^{(j+1)}+O_h(bq^{-j-1+C\eta})$ and \eqref{eq:smallpair} with
$r=k+2$. If $a_k\ne0$, the degree-$k$ terms contribute $\frac12(a_kL''(m_*)+hb_kL'''(m_*))$.
The term $a_{k-1}L'''$, the term $b_{k-1}\Delta_hL'''$, lower degrees, and the $(k+3)$rd derivative remainder are all
$O_h(bq^{-2+13\epsilon+C\eta})$. We obtain
\[
 \frac{\Delta^{k+2}Z(m_*)}{(k+2)!}
   =\tfrac12\bigl(a_kL''(m_*)+hb_kL'''(m_*)\bigr)+O_h\bigl(bq^{-2+13\epsilon+C\eta}\bigr)=o(1).
\]
Because $\Delta^{k+2}U_*(m_*)$ is an integer within $O_h(q^{-1-\vartheta+10\epsilon})$ of
$\Delta^{k+2}Z(m_*)$, it must vanish. Divide by $L''(m_*)$ and substitute $b_k=-(a_k+O(q^{-\vartheta+12\epsilon}))/\chi_*$.
This would give $|a_k|\frac{2t^2}{2-t^2}\le q^{-\vartheta+30\epsilon}$, which is impossible for $a_k\in\mathbb Z\setminus\{0\}$
since $t\gtrsim q^{-\eta}$. Thus $a_k=0$, and \eqref{eq:smallpair} tightens to
$|b_k|\le q^{1-\vartheta+13\epsilon}$. Next take $r=k+1$: with $a_k=0$, the term $b_k\Delta_hL'$ contributes
$hb_kL''(m_*)$, and $(a_{k-1},b_{k-1})$ contribute $\frac12(a_{k-1}L''(m_*)+hb_{k-1}L'''(m_*))$, so
\begin{align*}
 \frac{\Delta^{k+1}Z(m_*)}{(k+1)!}
 &=hb_kL''(m_*)+\tfrac12\bigl(a_{k-1}L''(m_*)+hb_{k-1}L'''(m_*)\bigr)\\
 &\quad+O_h\bigl(bq^{-2+C\eta}(|b_k|+q^{13\epsilon})\bigr)=o(1)
\end{align*}
(with $a_{-1}=b_{-1}=0$ if $k=0$). Again $\Delta^{k+1}U_*(m_*)=0$. Division by $L''(m_*)$
gives $\bigl|hb_k-a_{k-1}\frac{t^2}{2-t^2}\bigr|\le q^{-\vartheta+30\epsilon}$. Since $b_k\ne0$,
we must have $k\ge1$, and both $j=hb_k$ and $a=a_{k-1}$ are nonzero integers bounded in modulus by
$q^{13\epsilon}$. Across the
entire block of length $H$, the parameter $t$ varies by $O(q^{-1+\rho})$. At $V=0$, every order $m$ in the block
satisfies
\[
 |(a+j)t^2-2j|\lesssim_h q^{-\vartheta+40\epsilon}.
\]
No solution exists if $a+j=0$ (since $j\ne0$). For $a+j\ne0$, the admissible range of $t=mN_c/r_c$ has
length $O(q^{-(\vartheta-40\epsilon)/2})$ and corresponds to at most $O_h(1+q^{1-(\vartheta-40\epsilon)/2})$ orders
$m$ per pair $(a,j)$. The total over the $O_h(q^{26\epsilon})$ pairs $(a,j)$ is
$O_h(q^{1-\vartheta/3})$ orders globally.
\end{itemize}

Set $\delta=\frac12\min\{\delta_0,\tau_\rho,\vartheta/3,\rho/2\}$. Choose $\eta$ sufficiently small
and then impose $2\gamma<\delta$. These choices are independent of $h$. The shift affects only the
implied constants and the parameters of the fixed definable families.
\end{proof}

For any fixed $H_0$, Proposition~\ref{prop:mult} converts the exceptional orders in
Proposition~\ref{prop:pair}, summed over $0<|h|\le H_0$, into $o(qs^2)$ candidates. For
every remaining candidate, distinct indices in $B$ are separated by more than $H_0$, and
$\|f_{m+h}\|_{\mathbb Z}\ge cq^{-1-\vartheta}$ for $m\in B$ and $0<|h|\le H_0$, as required in
Lemma~\ref{lem:shift}.

\begin{proposition}
\label{prop:small-diagonal}
There exist $\tau_*>0$ and sufficiently small upper bounds
for $\eta,\gamma>0$ with the following property.
Fix such $\eta,\gamma$, and put
\[
 \theta=\vartheta=1/100,\qquad
 d=\left\lceil\frac{9}{4\gamma}\right\rceil,\qquad
 H_0=2d+4.
\]
Consider the candidates on \eqref{eq:path} retained after the
endpoint exclusions \eqref{eq:rawcount}, the multiplicity
exclusions of Proposition~\ref{prop:mult}, and the separation
exclusions of Proposition~\ref{prop:pair} for
$0<|h|\le H_0$. The number of orders $m\in\mathcal J$ for
which one of these candidates has $m\in B$ and
\[
 |A^{[d]}_{mm}|\le2q^{-5/4}
\]
is at most
\[
 O_\gamma\bigl(q^{1-\tau_*}+q^{0.61}+q^{0.27}\bigr).
\]
The saving $\tau_*$ and the admissible upper bounds for
$\eta,\gamma$ are independent of the individual shift $h$.
\end{proposition}

We prove the proposition in this subsection and
Subsection~\ref{sec:branches}.

Suppose a retained candidate has an index $m\in B$ with
$|A^{[d]}_{mm}|\le2q^{-5/4}$. Then Lemma~\ref{lem:shift} gives
$|f(m,y)-\kappa|\le Cs^2q^{-2.99}$ and the phase equation \eqref{eq:shift}. We first use the
larger tube $|f-\kappa|\le Cq^{-2.99}$ to reduce the possible marks to algebraic branches of low
degree. The full relation \eqref{eq:shift} is used for the quartic case in
Subsection~\ref{sec:branches}. All polynomial degrees and angular block exponents are fixed before
$\eta$ and $\gamma$ are chosen. Unless stated otherwise, degrees in $(y,\kappa)$ are taken over
$\mathbb K=\mathbb Q(x)$.

Write $x=m-m_0$ on an angular block. Extend the affine formulas for $N$ and $\ell$ to
$V=by$ with $0\le y\le q$. Since $b\asymp q^\gamma$, on this interval
$N/N_c=1+O(q^{-2+\gamma})$ and $r/r_c=1+O(q^{-2+\gamma})$.
Thus $r\asymp q^4$, and the distance of $t=mN/r$ from $0$ and $1$ remains bounded below by
$cq^{-\eta}$ for $m\in\mathcal J$. Fix $0<e<10^{-8}$. Since $\partial_y=b\partial_V$ and
$A_0=2+O(q^{-2+\gamma})$, choosing $\eta,\gamma>0$ sufficiently small in
\eqref{eq:derivatives} gives, for the finitely many derivative orders used below,
\begin{equation}\label{eq:derivf}
 |\partial_x^i\partial_y^j f|\lesssim_{ij}q^{4-i-3j+e},\qquad
 q^{-2-e}\le f_{yy}\le q^{-2+e},\qquad q^{-5-e}\le-f_{yyy}\le q^{-5+e}.
\end{equation}
Set $f_j(x)=\partial_y^jf(x,0)/j!$. Let $p,Q,D,B_0\in\mathbb R[x]$ be the degree-$8$ Taylor
polynomials at $x=0$ of $f_0,f_1,1/f_2,f_3/f_2^2$, respectively. Introduce the sheared tube
coordinates
\begin{equation}\label{eq:ZT}
 Z=\kappa-p-Qy,\qquad T_0=y^2-DZ+B_0yZ.
\end{equation}
To control the angular Taylor truncation errors in \eqref{eq:ZT}, apply \eqref{eq:derivf} first with
an auxiliary exponent $\epsilon'\ll e$. Assign scaling degrees $d_F=4,1,2,-1$ to
$F=f_0,f_1,1/f_2,f_3/f_2^2$. Repeated differentiation with the bound $|f_2|^{-1}\lesssim q^{2+\epsilon'}$ gives
$|\partial_x^iF|\lesssim_i q^{d_F-i+C_i\epsilon'}$ through $i=9$. On a block $|x|\le q^\rho$, each
degree-$8$ truncation error is $O(q^{d_F-9+9\rho+C\epsilon'})$. On the section $\kappa=f$, write
$Z_*=f-f_0-f_1y=f_2y^2+f_3y^3+O(q^{-8+\epsilon'}y^4)$. The $y^2$ and $y^3$ terms in
$y^2-Z_*/f_2+(f_3/f_2^2)yZ_*$ cancel. The remainder is $O(q^{-2+C\epsilon'})$ for $0\le y\le q$. Replace
the exact $x$-functions by their degree-$8$ polynomials. This perturbs $Z_*$ by $O(q^{-5+9\rho+C\epsilon'})$
and $T_0|_{\kappa=f}$ by $O(q^{-3+9\rho+C\epsilon'})$ (using $|D|+|B_0y|\lesssim
q^{2+C\epsilon'}$ and $|Z_*|\lesssim q^{C\epsilon'}$). The shift from $f$ to $\kappa$ adds
at most $Cq^{2+C\epsilon'}|\kappa-f|$ to $|T_0|$. For $\rho,\epsilon'$ sufficiently small, we obtain
\begin{align}
 |Z|&\le q^e,\qquad |B_0|\in[q^{-1-e},q^{-1+e}],\qquad |Q|\le q^{1+e},\nonumber\\
 |T_0|&\le q^{-0.97}\quad (|\kappa-f|\le Cq^{-2.99}),\qquad
 |T_0|\le q^{-1.015}\quad (|\kappa-f|\le Cq^{-3.02}).\label{eq:tubes}
\end{align}
For sufficiently small $e$ and $\rho$, the same calculation gives $|T_0|\le q^{-v}$ with
$v=49/50$ in the tube $|\kappa-f|\le Cq^{-2.99}$.

\begin{lemma}\label{lem:lifting}
Let $L\in\mathbb K[y,\kappa]$ be irreducible, with coefficients of bounded degree and polynomial
height in $q$ at integer $x$, and let $g=(g_1,\ldots,g_n)^t$ consist of integer-polynomial monomials
in $(y,\kappa)$ linearly independent modulo $L$ over $\mathbb K$. Additional integer-valued rational functions on the branch may be included among
the coordinates, provided their degrees are bounded, their heights are polynomially bounded in
$q$, and the same independence holds. Suppose that, on pieces from fixed definable families, there is a definable $n\times n$
matrix $U(x)$ with $|\det U(x)|=1$ such that, along
a real branch of $L=0$ in the phase tube, the transformed entries $(U(x)g)_j$ are bounded by
$q^{a_j}$ with $\sum_{j=1}^n a_j<-\delta<0$, while $U$, $U^{-1}$, and their required derivatives are
polynomially bounded on those pieces. Then the set of orders $m\in\mathcal J$ carrying a mark on
this branch is negligible.
\end{lemma}
\begin{proof}
Partition $\mathcal J$ into blocks of length $q^\rho$, subdivide each piece so the entries of $U$
and their derivatives up to a fixed order $n_0$ are monotone, and discard intervals of length
$q^{\rho/2}$ at every endpoint (at a cost of $O(q^{1-\rho/2})$ orders). Finite differences imply
$|U^{(j)}(x)|\lesssim_j q^{C-j\rho/2}$. Subdivide further into subintervals of length $q^{\rho'}$
($\rho'<\rho/4$), translate an integer origin to $x=0$, and let $U_0(x)$ be the degree-$(n_0-1)$
Taylor polynomial of $U(x)$ at $0$. Choose $n_0$ large enough that $\|U-U_0\|_\infty\le q^{-K_0}$
on $|x|\le q^{\rho'}$.

Form the $(I+1)n$ lifted monomials $x^ig$ ($0\le i\le I$). Transform the lower $I-n_0+1$ layers
($0\le i\le I-n_0$) to $x^iU_0(x)g$ while keeping the top $n_0$ layers ($I-n_0+1\le i\le I$) as
$x^ig$. Because $\deg(x^iU_0(x))\le I-1<I$ for $i\le I-n_0$, this linear transformation on the
$(I+1)n$ integer monomials is block-triangular in $x$-degree with diagonal blocks equal to $U_0(0)$
or $I_n$. Its determinant has modulus $|\det U(0)|^{I-n_0+1}=1$. On $|x|\le q^{\rho'}$, choose
$K_0$ sufficiently large to retain the bounds $|(U_0g)_j|\lesssim q^{a_j}$. The product of column
suprema across all $(I+1)n$ transformed columns has base-$q$ logarithm at most
\[
 -\delta(I-n_0+1)+C_0n_0+\frac{n\rho'I(I+1)}{2}+o(1).
\]
Choose $I$ large enough that $\delta(I-n_0+1)>C_0n_0+2$, and then choose $\rho'>0$ small enough
that $n\rho'I(I+1)/2<\delta/2$ (with $\rho'I<1$). Every $(I+1)n\times(I+1)n$ minor of the integer
evaluation matrix across marks in the subinterval has modulus $<1$ and is zero. Cofactors of a maximal nonsingular integer submatrix give a nonzero integer nullvector
of polynomially bounded height. Eliminate any auxiliary coordinates and clear denominators
to obtain a nonzero polynomial $R\in\mathbb Z[x,y,\kappa]$ that vanishes at every mark in the
subinterval. Since $g_1,\ldots,g_n$ are independent modulo $L$ over $\mathbb K$,
the polynomial $R$ is not divisible by $L$. The resultant $\Res_\kappa(L,R)$ (or elimination of the auxiliary coordinate)
projects the common zeros onto $O(1)$ algebraic graphs $y=\psi(x)$ and $O(1)$ vertical fibers per
subinterval. Theorem~\ref{thm:graph}, at block scale $q^{\rho'}$, shows that the marked
orders on the branch are negligible.
\end{proof}

\begin{lemma}\label{lem:boxrel}
Suppose $g=(g_1,\ldots,g_{D_1})^t$ consists of $D_1$ distinct integer monomials and $h=M(x)g$ is a
polynomial change of basis over $\mathbb R[x]$ with $\det M(0)=\pm1$ such that both $M(x)$ and
$V(x)=M(x)^{-1}$ are polynomial matrices of degree $\le d$ with coefficients bounded by $q^C$, and
$|h_j|\le q^{-v_j}$ on a subset of the phase tube with $V_*=\sum_{j=1}^{D_1}v_j>0$. Then for every
fixed $\epsilon>0$ and $c_*>0$, there exist $I\in\mathbb N$ and $\rho>0$ such that on each block of
length $H=\lfloor q^\rho\rfloor$, at least $q^{(I+1)(V_*-\epsilon)}$ distinct polynomials in
$\mathbb Z[x]$-linear combinations of $g_1,\ldots,g_{D_1}$ (of $x$-degree $\le I$ and polynomially
bounded integer height) vanish at all marks of the block in that subset, and their transformed
coefficient polynomials $\widetilde b_j(x)$ in $\sum_j\widetilde b_j(x)h_j$ satisfy
$\sup_{|x|\le H}|\widetilde b_j(x)|\le c_*q^{v_j}$.
\end{lemma}
\begin{proof}
Represent a candidate relation $\sum_{j=1}^{D_1}a_j(x)g_j$ by its row $a(x)\in\mathbb Z[x]^{D_1}$
of degree $\le I$, and pass to the truncated transformed coordinates $b=(aV)_{\le I}$, where the
subscript denotes reduction modulo $x^{I+1}$. Viewed on $\mathbb R^{D_1(I+1)}$, the map
$a\mapsto(aV)_{\le I}$ is block-triangular in powers of $x$ with diagonal blocks $V(0)$. Its
determinant is $(\det V(0))^{I+1}=\pm1$, so the image lattice $\Lambda_I\subset\mathbb R^{D_1(I+1)}$
has covolume $1$. Consider the rectangular box $\mathcal B=\{b:|b_{ji}|H^i\le cq^{v_j}\}$, of
Euclidean volume $(2c)^{D_1(I+1)}q^{(I+1)V_*}H^{-D_1I(I+1)/2}$. Average $\#(\Lambda_I\cap(u+\mathcal B))$ over a fundamental domain. Some translate
contains at least $\operatorname{vol}(\mathcal B)$ lattice points. Subtract one of these points
to obtain at least as many distinct vectors of $\Lambda_I$ in $2\mathcal B$.

Recover $a=(bM)_{\le I}$. The unreduced product $\widetilde b(x)=a(x)V(x)$ agrees with
$b(x)$ in degrees $\le I$. Any further nonzero terms occur in the overflow degrees $I+1\le i\le I+d$. Weight
each degree-$i$ coefficient by $H^i$. Multiplication by $M$ and then by $V$ involves at most
$D_1(d+1)$ terms per entry and magnifies weighted suprema by at most $C_dq^{2C}H^{2d}\le q^{C_0}$,
where $C_0$ is independent of $I$ (for $\rho\le1$). Partition the $dD_1$ weighted overflow
coordinates into bins of width $cq^{v_j}$. The number of nonempty bins is at most $q^{C_1}$
with $C_1$ independent of $I$. Choose a bin containing the most points.
Differences within this bin give
$\ge q^{-C_1}\operatorname{vol}(\mathcal B)$ distinct integer rows $a\in\mathbb Z[x]^{D_1}$ whose
full products $\widetilde b=aV$ satisfy $|[\,x^i\,]\widetilde b_j|H^i\le4cq^{v_j}$ for all
$0\le i\le I+d$. First fix $I$ large enough that $C_1<(I+1)\epsilon/3$, next fix $\rho>0$ small
enough that $\rho D_1I(I+1)/2<(I+1)\epsilon/3$. Choose $c>0$ small enough that
$4(I+d+1)c\le\min\{c_*,(2D_1)^{-1}\}$. At every mark in the block, $\sum_{j=1}^{D_1}a_j(x)g_j=
\sum_{j=1}^{D_1}\widetilde b_j(x)h_j$ is an integer of modulus $<D_1\cdot(2D_1)^{-1}=1/2$ and
must equal $0$.
\end{proof}

In the wider tube $|\kappa-f|\le Cq^{-2.99}$ (where $|T_0|\le q^{-v}$ and $v=0.98$), consider all
monomials $y^j\kappa^u$ with $j+u\le n$ and $u\le k$. Set $\ell=\min\{\lfloor j/2\rfloor,k-u\}$ and
replace $y^j\kappa^u$ by $y^{j-2\ell}Z^uT_0^\ell$: the two-step change of basis via
$\kappa=Z+p+Qy$ and $y^2=T_0+DZ-B_0yZ$ is unit triangular (preserving $\deg_\kappa\le k$ and
total degree $\le n$). The sum of base-$q$ column exponents is $\sum j+e\sum u-(2+v)\sum\ell$.
\begin{itemize}[nosep,leftmargin=1.8em]
\item For $(k,n)=(4,4)$, there are $15$ monomials with $(\sum j,\sum u,\sum\ell)=(20,20,7)$ and
total exponent $20+20e-7(2.98)=-0.86+20e<0$.
\item For $(k,n)=(3,5)$, there are $18$ monomials with $(\sum j,\sum u,\sum\ell)=(34,22,12)$ and
total exponent $34+22e-12(2.98)=-1.76+22e<0$.
\end{itemize}
Apply the determinant argument in the proof of Lemma~\ref{lem:lifting} to each of these
independent monomial families. On each subblock it gives nonzero primitive polynomials
$P_1,P_2\in\mathbb Z[x,y,\kappa]$ of total $(y,\kappa)$-degrees at most $4$ and $5$, respectively,
with $\deg_\kappa P_2\le3$. Factor them over $\mathbb K$ into primitive irreducible factors of
polynomially bounded height. B\'ezout elimination in $\mathbb K(y)[\kappa]$ projects intersections
of distinct factors to algebraic graphs of bounded degree and vertical fibers. By Theorem~\ref{thm:graph}, we may discard the intersections
described above, the factors independent of $\kappa$, and the
marks over discriminant and singular specialization loci.
The remaining marks lie on smooth real branches
$\kappa=\phi(x,y)$ of irreducible polynomials
$L\in\mathbb Z[x,y,\kappa]$ satisfying
\[
\deg_{(y,\kappa)}L\le4,
\qquad 1\le\deg_\kappa L\le3.
\]

To restrict the leading form of $L$, apply
Lemma~\ref{lem:boxrel} to the $45$ monomials
$y^j\kappa^u$ with $j+u\le8$, using
\[
\ell_j=\lfloor j/2\rfloor,
\qquad
v_{j,u}=-j+(2+v)\ell_j-eu.
\]
Since $\sum j=120$ and $\sum\ell_j=50$, the sum of the
coefficient exponents is
\[
V_*=-120+50(2.98)-O(e)=29-O(e).
\]
On each block we thus obtain at least
$q^{(I+1)(29-0.02)}$ vanishing polynomials, with coefficients
bounded by $Cq^{v_{j,u}}$ in the basis
$y^{j-2\ell_j}Z^uT_0^{\ell_j}$.

Order the monomials by decreasing total degree and, within
each degree, by decreasing $\kappa$-degree.
Suppose that all the polynomials obtained above are
divisible by $L$, and write $y^{j_0}\kappa^{u_0}$ for
the leading monomial of $L$. The first position $(j,u)$
at which two such polynomials differ must then satisfy
$j\ge j_0$ and $u\ge u_0$.

Put $\zeta=\kappa-Qy$. At this first differing position,
the coefficients of $y^j\zeta^u$ and $y^j\kappa^u$ in
the difference agree. All terms of higher total
degree and those of the same degree with larger
$\kappa$-degree have already cancelled.

The highest homogeneous part of the transformed
column $y^{a-2\ell_a}Z^bT_0^{\ell_a}$ is
\[
y^{a-2\ell_a}\zeta^b
(y^2+B_0y\zeta)^{\ell_a}.
\]
The change of columns preserves the degree filtration
and is invertible on each homogeneous layer.
At total degree $j+u$, a contribution to
$y^j\zeta^u$ can come only from a column with
$(a,b)=(j+i,u-i)$, where
$0\le i\le\min\{j,u\}$.
The estimate $|B_0|^i\lesssim q^{-i+ie}$ and interpolation
on the block of length $H$ bound each integer
coefficient of the corresponding polynomial in $x$ by
$C_Iq^{E(j,u)+O(e)}$, where
\[
E(j,u)=
\max_{0\le i\le\min\{j,u\}}
\bigl\{-j-2i+(2+v)\lfloor(j+i)/2\rfloor\bigr\}.
\]
For even $j=2r$ the maximum is $vr$. For odd $j=2r+1$,
it is $vr-1$ when $u=0$ and $v(r+1)-1$ when $u\ge1$.

The sums needed for the counting argument are
\[
\begin{aligned}
\sum_{\substack{j+u\le8\\u\ge2}}
\max\{E(j,u),0\}
&=28v-6=21.44,\\
\sum_{\substack{j+u\le8\\j\ge3,\ u\ge1}}
\max\{E(j,u),0\}
&=37v-9=27.26.
\end{aligned}
\]
Once the preceding coefficients have been fixed, each
admissible position contributes at most
\[
q^{(I+1)(\max\{E(j,u),0\}+O(e)+o(1))}
\]
choices. At a position whose monomial is not divisible by
$y^{j_0}\kappa^{u_0}$ there is no choice.
Thus, if $u_0\ge2$, or if $j_0\ge3$ and $u_0\ge1$,
the total number of distinct multiples is at most
\[
q^{(I+1)(27.26+O(e)+o(1))}.
\]
For sufficiently small $e$ and sufficiently large $q$,
this is less than $q^{(I+1)(29-0.02)}$.

Thus some vanishing polynomial is not
divisible by $L$. Its resultant with $L$ and
Theorem~\ref{thm:graph} show that such
a factor can occur only at a negligible set of orders.

\begin{samepage}
It remains to consider factors whose leading monomial
is divisible by neither $\kappa^2$ nor $y^3\kappa$.
The degree bound leaves the following cases:
\begin{enumerate}[label=\textup{(\arabic*)},nosep,leftmargin=2.2em]
\item $\deg L\le2$ and $\deg_\kappa L=1$.
The branch is either a polynomial in $y$ of degree at
most $2$ or an affine function plus a simple pole.
\item $\deg L=3$, with leading form $cy^3+c'y^2\kappa$
and $\deg_\kappa L\in\{1,2\}$.
\item $\deg L=4$, with leading form $cy^4$, where
$c\ne0$ and $1\le\deg_\kappa L\le3$.
\end{enumerate}
\end{samepage}

Set $\alpha=2.99$. On each smooth branch
$\kappa=\phi(x,y)$, consider the vertical sections
of the sublevel set
\[
|\phi(x,y)-f(x,y)|\le Cq^{-\alpha}.
\]
Subdivide these sections at the real parts of poles,
branch points, and the sign and monotonicity boundaries
of the finitely many derivatives used below.
Let $\psi(x)$ denote the nearer endpoint of the interval containing $(x,y)$, and write
$|y-\psi(x)|=q^w$. Theorem~\ref{thm:graph} lets us assume $w\ge w_{\min}>0$ (while $0\le y\le q$
gives $w\le1+o(1)$). Lemma~\ref{lem:sublevel}, with the endpoint distance $q^w$, and
\eqref{eq:derivf} give
\begin{equation}\label{eq:jbound}
 |\partial_y^j(\phi-f)|\le C_jq^{-\alpha-jw},\qquad
 \frac{|\partial_y^j\phi|}{j!}\le q^{-L_j+e},\quad L_j=\min\{3j-4,\alpha+jw\}.
\end{equation}
Since $\alpha+2w>2$, \eqref{eq:jbound} implies $|\phi''|=q^{-2+O(e)}$ and $L_3\ge\min\{5,2.99+3w\}\ge
3w+2-o(1)$ (as $w\le1+o(1)$).

Fix $\delta>0$. For a leading polynomial coefficient $A\ne0$, put $h=-\log_q|A|$. For a pole
term $H/(y-p)$, put $\lambda=\log_q|y-p|$ and $\sigma=\log_q|H|$. For all but a negligible set of orders, we have
\begin{align}
h&\le aw+\delta
&&\bigl(\phi\text{ polynomial in }y\text{ of degree }a\ge1\bigr),
\nonumber\\
4\lambda-\sigma&\le4w+\delta
&&\bigl(\phi=T_1(y)+H/(y-p),\ \deg T_1\le1,\ H\ne0\bigr),
\label{eq:poles}\\
6\lambda-\sigma+2h&\le9w+\delta
&&\bigl(\phi=Ay^2+By+C+H/(y-p),\ AH\ne0\bigr).
\nonumber
\end{align}
The coefficients are rational functions of $x$ of bounded degree and
polynomially bounded height. Write each relevant nonzero coefficient as
$P_\nu/Q_\nu$, with $P_\nu,Q_\nu\in\mathbb Z[x]$ of bounded degree and
polynomially bounded height. Discard their zero and pole fibers, and
restrict the real pieces to
\[
 |P_\nu(x)|\ge\tfrac12,\qquad |Q_\nu(x)|\ge\tfrac12.
\]
These cutoffs retain every remaining integer fiber. The height bounds and
the quotient rule give polynomial bounds for the coefficients, their
reciprocals, and their fixed-order derivatives on these pieces. Definable
decomposition adds $O(1)$ endpoints per block; removing their
$q^{\rho/2}$-neighborhoods costs $O(q^{1-\rho/2})$ orders in total.
We apply Lemma~\ref{lem:lifting} on the resulting pieces and partition
the ranges of $(w,h,\lambda,\sigma)$ into sufficiently short intervals
of fixed widths.

\begin{itemize}[leftmargin=1.8em]
\item
Suppose that $\phi$ is a polynomial of degree $a\ge1$, with leading
coefficient $A$. Use the $J+1$ integer monomials
\[
y^{j-a\lfloor j/a\rfloor}\kappa^{\lfloor j/a\rfloor},
\qquad 0\le j\le J.
\]
On $\kappa=\phi(y)$, the $j$th column has degree $j$ and leading
coefficient $A^{\lfloor j/a\rfloor}$. Unit triangular column operations
reduce these columns to
\[
A^{\lfloor j/a\rfloor}(y-\psi)^j,
\qquad 0\le j\le J.
\]
The sum of their base-$q$ exponents is
\[
\frac12J^2\left(w-\frac ha\right)+O(J).
\]
If $h>aw+\delta$, this sum is negative for a sufficiently large fixed
$J$, and Lemma~\ref{lem:lifting} excludes the piece.

\item
Let $\phi=T_1(y)+H/(y-p)$, where $\deg T_1\le1$ and $H\ne0$.
Take the $2\ell+1$ monomials
\[
1,y,\ldots,y^\ell,\qquad
\kappa,\ldots,\kappa^\ell.
\]
Successive unit triangular column operations remove the polynomial
parts and lower pole powers. The columns become
\[
1,y,\ldots,y^\ell,\qquad
H(y-p)^{-1},\ldots,H^\ell(y-p)^{-\ell}.
\]
Multiply each evaluation row by $(y-p)^\ell$. The resulting columns
are polynomials whose degrees run through $0,1,\ldots,2\ell$, and
the product of their leading coefficients has modulus
\[
|H|^{\ell(\ell+1)/2}.
\]
Unit triangular column operations reduce them to scaled powers of
$y-\psi$. Divide each row back by $(y-p)^\ell$. The resulting
determinant-$1$ column transformation has exponent sum
\[
\ell(2\ell+1)w
+\frac12\ell(\ell+1)\sigma
-\ell(2\ell+1)\lambda.
\]
The coefficient of $\ell^2$ is
\[
2w+\frac12\sigma-2\lambda.
\]
If $4\lambda-\sigma>4w+\delta$, this coefficient is negative.
For $\ell$ fixed sufficiently large, the whole sum is
negative. Lemma~\ref{lem:lifting} excludes the piece.

\item
Now let
\[
\phi=Ay^2+By+C+\frac{H}{y-p},
\qquad AH\ne0.
\]
Choose the $3\ell+1$ monomials
\[
U_k=\kappa^k\quad(1\le k\le\ell),\qquad
V_j=y^{j-2k_j}\kappa^{k_j}\quad(0\le j\le2\ell),
\]
where
\[
k_j=\min\left\{\ell,\max\left\{0,
\left\lfloor\frac{j-1}{2}\right\rfloor\right\}\right\}.
\]
Set $t=y-p$. On the branch, the highest-order pole term of $U_k$
is $H^kt^{-k}$. For $r=\ell$ down to $r=1$,
subtract suitable multiples of $U_r$ from each $V_j$ whenever
$r\le k_j$. This removes all poles from $V_j$.

For $j\ge1$, the polynomial part of each subtracted $U_r$ has degree
\[
2r\le2k_j<j,
\]
so these operations leave the leading term $A^{k_j}y^j$ unchanged.
Thus the cleared columns $\widetilde V_j$ are polynomials of exact
degrees $0,1,\ldots,2\ell$, with leading terms $A^{k_j}y^j$.
Here $\widetilde V_0=1$.
Subtract combinations of $\widetilde V_j$
to remove the polynomial parts from every $U_k$. For $k=1,\ldots,\ell$ in order, remove
lower poles to leave $H^kt^{-k}$. After multiplication by $t^\ell$, the columns are polynomials of distinct degrees
$0,\ldots,3\ell$ whose leading coefficients have product modulus
$|H|^{\ell(\ell+1)/2}|A|^{\sum_{j=0}^{2\ell}k_j}=|H|^{\ell(\ell+1)/2}|A|^{\ell(\ell-1)}$. Express these polynomials
in powers of $y-\psi$ and divide back by $t^\ell$. This determinant-$1$ column change has
exponent sum
\[
 \frac{3\ell(3\ell+1)}2 w+\frac{\ell(\ell+1)}2\sigma
 -\ell(\ell-1)h-(3\ell+1)\ell\lambda,
\]
whose $\ell^2$-coefficient is $\frac12(9w+\sigma-2h-6\lambda)$. The third inequality in
\eqref{eq:poles} follows from Lemma~\ref{lem:lifting}.
\end{itemize}

We now combine \eqref{eq:jbound} and \eqref{eq:poles}.
\begin{itemize}[nosep,leftmargin=1.8em]
\item Polynomials of degree $0$ or $1$ have $\phi''=0$, contrary to $|\phi''|=q^{-2+O(e)}$.
\item A quadratic polynomial ($a=2$) has $h=2+O(e)$ and $\phi'''=0$, so $|\partial_y^3(\phi-f)|=
|f_{yyy}|\ge q^{-5-e}$ and \eqref{eq:jbound} imply $\alpha+3w\le5+O(e)$, i.e., $w\le(5-2.99)/3+O(e)=
0.67+O(e)$, contrary to $2+O(e)=h\le2w+\delta$.
\item A cubic polynomial ($a=3$) has $|\phi'''|/6=|A|$, so \eqref{eq:jbound} gives
$h\ge L_3-e\ge3w+2-o(1)-e>3w+\delta$, contrary to $h\le3w+\delta$.
\item For $\phi=T_1(y)+H/(y-p)$, the identity $|\phi'''|/6=|H||y-p|^{-4}$ gives $4\lambda-\sigma\ge L_3-e>4w+\delta$,
contrary to the second bound of \eqref{eq:poles}.
\item For $\phi=Ay^2+By+C+H/(y-p)$, set $E_0=3\lambda-\sigma$ (with $\lambda\ge w$ since $\operatorname{Re}p$
was included among subdivision endpoints). From $\phi''=2A+2H(y-p)^{-3}$ and $\phi'''=-6H(y-p)^{-4}$,
the bounds in \eqref{eq:jbound} imply $h\ge\min\{2,E_0\}-O(e)$ and $E_0+\lambda\ge L_3-O(e)$. If $E_0\le2$, then
$6\lambda-\sigma+2h=3\lambda+E_0+2h\ge3(\lambda+E_0)-O(e)\ge3L_3-O(e)\ge9w+6-O(e)$. If $E_0>2$, then
$3\lambda+E_0+2h\ge2w+(L_3-O(e))+4-O(e)\ge5w+6-O(e)\ge9w+2-O(e)$. Neither case is compatible with the third bound in \eqref{eq:poles}.
\end{itemize}

Division in $\mathbb K[y]$ thus rules out every factor of total degree
at most $2$ with $\deg_\kappa L=1$. The same argument applies to a cubic
that is linear in $\kappa$ if the coefficient of $\kappa$ has $y$-degree
at most $1$. The solution for $\kappa$ is then either a cubic
polynomial or a quadratic polynomial with a simple pole. The cubics
still to be considered have highest homogeneous part
$cy^2(\kappa-t_\infty y)$ with $\deg_\kappa L\in\{1,2\}$, or $cy^3$
with $\deg_\kappa L=2$. In degree $4$, the remaining factors have
highest homogeneous part $cy^4$ and
$\deg_\kappa L\in\{1,2,3\}$.

\subsection{Algebraic branches and parameter selection}\label{sec:branches}\label{sec:assembly}

We exclude the two cubic families retained in
Subsection~\ref{sec:algebra} within the tube
$|\kappa-f|\le Cq^{-2.99}$. For quartics, we first rule out branches
in the narrower tube. Outside it, we use \eqref{eq:shift} to obtain
another integer approximation at a neighboring angular order, which gives an
additional polynomial relation.

Consider first a cubic $L$ with highest homogeneous part
$cy^2(\kappa-t_\infty y)$, where $c\ne0$ and
$t_\infty\in\mathbb K$. In each homogeneous degree $n\ge3$, use
$\kappa^n$, $y\kappa^{n-1}$, and $y^n$ as a basis modulo $L$.
Replace the first two columns by $Z^n$ and $yZ^{n-1}$, and put
\[
\ell(x)=t_\infty(x)-Q(x),
\qquad
k=\lfloor(n-2)/2\rfloor.
\]
On the pieces where $|\ell(x)|\ge q^{1/2}$ or
$|\ell(x)|<q^{1/2}$, respectively, replace $y^n$ by
\[
\begin{cases}
y^2Z^{n-2}/\ell^{n-2},
    & |\ell|\ge q^{1/2},\\[3pt]
y^{n-2k}T_0^k/(1+B_0\ell)^k,
    & |\ell|<q^{1/2}.
\end{cases}
\]
For either choice, the highest homogeneous part reduces to $y^n$
modulo $L$. With the columns ordered by total degree, these
replacements give a change of basis of determinant $1$ for
$0\le r\le N_0$.

At degree $n\ge3$, the first two columns have exponents $ne$ and
$1+(n-1)e$. The third column is bounded by
$q^{2-(1/2-e)(n-2)}$ on the pieces with $|\ell|\ge q^{1/2}$,
and by $2^kq^{3-0.97k}$ on those with $|\ell|<q^{1/2}$.
Once $N_0$ is fixed sufficiently large, the sum of the column
exponents over $3\le n\le N_0$ is at most $-cN_0^2$.
Its magnitude dominates the contribution from degrees $r\le2$, so
Lemma~\ref{lem:lifting} excludes these branches.

The other cubic case has highest homogeneous part $cy^3$ and
$\deg_\kappa L=2$. Here the equation can be written as
\[
a(x)\kappa^2+B_1(x,y)\kappa+C_3(x,y)=0,
\]
where $a\ne0$ and the degrees satisfy $\deg_y B_1\le1$ and $\deg_y C_3=3$.
Complete the square to write the smooth branch as
\begin{equation}\label{eq:root}
\phi(y)=P_1(y)+g(y),
\qquad
g(y)^2=H^2\prod_{i=1}^3(y-p_i),
\qquad
h_*=-\log_q|H|.
\end{equation}
Here $P_1$ is affine in $y$. At the given value of $x$, the numbers
$p_1,p_2,p_3$ are the roots of the cubic discriminant. They need
not be real.

\smallskip

The column estimates imply $h_*<0.12$. Assign $y$
weight $2$ and $\kappa$ weight $3$. For every achievable weight
$n\in\{0,2,3,4,\ldots\}$, choose
\[
g_n=y^{i_n}\kappa^{j_n},
\qquad
2i_n+3j_n=n,
\]
with $j_n$ as large as possible. Then $i_n\in\{0,1,2\}$ and
$j_n=n/3+O(1)$. The distinct weights give linearly independent
classes modulo $L$.

To compare the leading terms at infinity, set $y=z^2$ and choose
the sign of $H$ to agree with the branch. We have
\[
\kappa\sim Hz^3,
\qquad
Z\sim Hz^3,
\qquad
T_0\sim B_0Hz^5.
\]
Choose $k=n/5+O(1)$ such that
$n-5k\in\{0,2,3,4,6\}$, and write
\[
n-5k=2i+3j,
\qquad
i\in\{0,1,2,3\},
\qquad
j\in\{0,1\}.
\]
The expression
\[
H^{j_n-j-k}B_0^{-k}y^iZ^jT_0^k
\]
then has the same leading term $H^{j_n}z^n$ as $g_n$.
We also have
\[
3(j_n-j-k)=2(k+i-i_n),
\]
so $j_n-j-k$ is even, and the coefficient of the transformed monomial involves only
integer powers of $H^2\in\mathbb K$.

Reduction modulo $L$, in order of weight, gives a triangular
change of basis with determinant $1$. From
\[
|B_0|^{-1}\le q^{1+e},
\qquad
|Z|\le q^e,
\qquad
|T_0|\le q^{-0.97},
\qquad
|y|\le q,
\]
we bound the base-$q$ exponent of the corresponding column by
\[
-h_*(j_n-j-k)+(1+e)k+i+ej-0.97k
=
n\left(\frac{0.03+e+h_*}{5}-\frac{h_*}{3}\right)
+O(1+|h_*|).
\]
For sufficiently small $e$, the coefficient of $n$ is strictly
negative whenever $h_*\ge0.12$. Partition the polynomially bounded
values of $h_*$ into bins and apply Lemma~\ref{lem:lifting} to exclude
this range. Thus $h_*<0.12$.

\smallskip

We next show $w\ge0.89$.
Refine the subdivision in \eqref{eq:jbound} by adding
$\operatorname{Re}p_1$, $\operatorname{Re}p_2$, and
$\operatorname{Re}p_3$ to the endpoints. Let $\psi(x)$ denote
the nearer endpoint, and set
\[
Y=y-\psi(x),
\qquad
q^w=|Y|.
\]
Define
\[
Z_c=\kappa-f(x,\psi)-f_y(x,\psi)Y,
\qquad
T_c=
Y^2-\frac{Z_c}{f_2(x,\psi)}
+\frac{f_3(x,\psi)}{f_2(x,\psi)^2}YZ_c,
\]
where
\[
f_j(x,\psi)=\frac{\partial_y^j f(x,\psi)}{j!}.
\]
The passage from
\[
1,\ y,\ \kappa,\ y^2,\ y\kappa,\ \kappa^2
\]
to
\[
1,\ Y,\ Z_c,\ T_c,\ YZ_c,\ Z_c^2
\]
has determinant $1$. These six expressions have total degree
at most $2$, so they remain linearly independent modulo the
cubic $L$.
Taylor expansion about $\psi$, with $|Y|=q^w$, gives
$|Z_c|\lesssim q^{2w-2+e}+q^{-\alpha}$ and
$|T_c|\lesssim q^{4w-6+O(e)}+q^{2-\alpha+O(e)}$. Since $w\le1+o(1)$, the second term dominates the bound for
$T_c$, and the column-product exponent is at most $10w-6-\alpha+O(e)+o(1)$. Since
$10(0.89)-6-2.99=-0.09<0$, Lemma~\ref{lem:lifting} eliminates $w<0.89$. For $w\ge0.89$, we have
$\alpha+2w\ge4.77>2$ and $\alpha+3w\ge5.66>5$, so \eqref{eq:derivf} and \eqref{eq:jbound} imply
\begin{equation}\label{eq:physical}
 q^{-2-e}\le|\phi''|\le q^{-2+e},\qquad
 q^{-5-e}\le|\phi'''|\le q^{-5+e}.
\end{equation}

\smallskip
Let
\[
 D=\min_{1\le i\le3}|y-p_i|=q^\lambda.
\]
The subdivision gives $\lambda\ge w$. Suppose that $\lambda>w+0.06$.

Partition the range of $w$ into intervals $[w_0,w_1]$ of length at most
$0.001$, and set $r_*=w_0+0.03$. Fix an ordered tube component, a branch
sign, and an endpoint $\psi(x)$. Within this component, consider the
projection onto the $x$-axis of the definable real locus
\[
 q^{w_0}\le |y-\psi(x)|\le q^{w_1},
 \qquad
 \min_{1\le i\le3}|y-p_i(x)|
      >q^{0.06}|y-\psi(x)|.
\]
For each $x$ in this projection, choose a corresponding real point $y$.
The triangle inequality gives
\[
 |p_i(x)-\psi(x)|
 \ge q^{w+0.06}-q^w
 \gg 4q^{r_*},
 \qquad 1\le i\le3.
\]
Thus the chosen branch of $g$ is holomorphic on
$|v'-\psi(x)|\le4q^{r_*}$.

Write $g_j=g^{(j)}(y)/j!$. On $|v|\le cD$, we have
\[
 |g(y+v)+g_0+g_1v+g_2v^2|\asymp |g_0|,
 \qquad
 |g_1/g_0|\lesssim D^{-1}.
\]
Factor
\[
 g(y+v)^2-(g_0+g_1v+g_2v^2)^2
\]
to obtain
\[
 |g(y+v)-g_0-g_1v-g_2v^2|
 \le C\left(
 |g_3|\,|v|^3+
 \left(|g_4|+\frac{|g_3|}{D}\right)|v|^4
 \right).
\]
Since $|y-\psi|\le q^{w_1}<q^{r_*}$, the disk
$|v'-\psi|\le2q^{r_*}$ lies in $|v'-y|\le3q^{r_*}$.
On this disk, \eqref{eq:physical} gives
\[
 |g_2|\,|v'-y|^2=O(q^{2r_*-2+e}),
 \qquad
 |g_3|\,|v'-y|^3=O(q^{3r_*-5+e}),
\]
while \eqref{eq:jbound} gives
\[
 |g_4|\lesssim q^{-8+e}+q^{-\alpha-4w}.
\]
Since $r_*-w\le0.03$, the preceding estimates bound the cubic and quartic terms by
$O(q^{2r_*-2+O(e)})$. We obtain
\[
 |\phi(v')-\phi(y)-\phi'(y)(v'-y)|
 \le Cq^{2r_*-2+O(e)}
 \qquad
 (|v'-\psi|\le2q^{r_*}).
\]
Cauchy's estimate on the same disk gives
\[
 |\phi'(\psi)-\phi'(y)|
 \le Cq^{r_*-2+O(e)}.
\]
The derivative estimate and the preceding remainder bound, including its value at $v'=\psi$,
control the remainder centered at $\psi$:
\[
 Z_\psi(v')
 :=\phi(v')-\phi(\psi)-\phi'(\psi)(v'-\psi),
 \qquad
 |Z_\psi(v')|\le Cq^{2r_*-2+O(e)}
\]
for $|Y|\le q^{r_*}$, where $Y=v'-\psi$.

Take the $D_J$ weighted basis monomials
$g_n=y^{i_n}\kappa^{j_n}$ of weight $n\le J$.
Replace $g_n$ by $Y^{i_n}Z_\psi^{j_n}$, which adds only terms of lower
weight. Relation \eqref{eq:root} reduces these terms to lower-weight
basis elements by replacing $y^3$ with $\kappa^2$ and lower-weight
terms. The resulting change of basis is unit triangular.
On $|Y|\le q^{r_*}$, the transformed $n$th column is bounded by
\[
 M_n=C_Jq^{r_*i_n+(2r_*-2+Ce)j_n}.
\]

Divide the $n$th column by $M_n$ and perform column elimination on the
Taylor coefficients at $Y=0$, in the order
$0,1,\ldots,D_J-1$. At each order, choose a remaining column whose
coefficient has largest modulus, breaking ties by index, and use it
to eliminate that coefficient from the other columns. The multipliers
have modulus at most one. If all remaining coefficients vanish at
that order, no elimination is needed.

After permutation, column $k$ vanishes to order at least $k$ at
$Y=0$, for $0\le k\le D_J-1$. Since $J$ is fixed, the transformed
columns remain bounded by $C'_J$ on $|Y|\le q^{r_*}$.
Schwarz's lemma then gives, at every mark with $|Y|=q^w$,
\[
 |\text{column }k|
 \le C'_J\left(\frac{q^w}{q^{r_*}}\right)^k.
\]
Restore the column scales in the corresponding order to obtain a
change-of-basis matrix of determinant $\pm1$. This matrix depends
only on $x$: its entries are determined by the jets of
\eqref{eq:root} at $\psi(x)$. After partitioning into $O_J(1)$
definable pieces, the pivot choices are fixed, and the entries of
the matrix and its inverse are polynomially bounded.

The gain in the column-product exponent is
\[
 \frac12(r_*-w)D_J(D_J-1).
\]
Since $j_n=n/3+O(1)$, $i_n\le2$, and $D_J=J+O(1)$, six times the
coefficient of $J^2$ in the base-$q$ product exponent is at most
\[
 \begin{aligned}
 2r_*-2-3(r_*-w_1)+0.003+O(e)
 &\le 2(w_0+0.03)-2-3(0.029)+0.003+O(e)\\
 &\le -0.024+O(e)+o(1),
 \end{aligned}
\]
where the last inequality uses $w_0\le1+o(1)$.
This is negative for sufficiently small fixed $e$ and large $q$.
With $J$ fixed sufficiently large, Lemma~\ref{lem:lifting} excludes
$\lambda>w+0.06$. This proves
\[
 w\le\lambda\le w+0.06.
\]

\smallskip

We next use \eqref{eq:root} to locate the three roots relative to
$y$. Set
\[
 a_i=\frac{D}{y-p_i}\quad(1\le i\le3),
 \qquad a_4=0,
 \qquad
 G(v)=\frac{g(y+Dv)}{g(y)}.
\]
Then
\[
 \max_{1\le i\le4}|a_i|=1,
 \qquad
 G(v)^2=\prod_{i=1}^4(1+a_iv).
\]
The lower bound $|g(y)|\ge|H|D^{3/2}$, the inequalities
$h_*<0.12$ and $\lambda\ge w\ge0.89$, and
\eqref{eq:jbound}--\eqref{eq:physical} imply
\[
 |G^{(3)}(0)|+|G^{(4)}(0)|=O(q^{-1.8}),
 \qquad
 |G'(0)|+|G''(0)|=O(1).
\]
Put
\[
 c_1=G'(0),\qquad c_2=\frac{G''(0)}2,
 \qquad
 \mathcal P(z)=\prod_{i=1}^4(z+a_i),
 \qquad
 \mathcal Q(z)=(z^2+c_1z+c_2)^2.
\]
Coefficient comparison in the identity for $G^2$ gives
\[
 \mathcal P(z)-\mathcal Q(z)=e_3z+e_4,
 \qquad
 |e_3|+|e_4|\le Cq^{-1.8}.
\]
Because $\mathcal P(0)=0$, we have $e_4=-c_2^2$ and
\[
 |c_2|\le Cq^{-0.9}.
\]
At some root $z_*$ of $\mathcal P$ with $|z_*|=1$,
\[
 |z_*^2+c_1z_*+c_2|\le Cq^{-0.9},
\]
so $|c_1|\ge1-Cq^{-0.9}$. On the other hand,
\[
 |c_1|=\frac12\left|\sum_{i=1}^4a_i\right|\le\frac32.
\]
It follows that $z^2+c_1z+c_2$ has one root of size $O(q^{-0.9})$
and another whose modulus is bounded above and below by positive
constants.

On the circles of radius $q^{-0.49}$ centered at these two roots,
\[
 |\mathcal Q|\gtrsim q^{-0.98},
 \qquad
 |\mathcal P-\mathcal Q|=O(q^{-1.8}).
\]
Rouch\'e's theorem places two roots of $\mathcal P$ in
each disk. The disk near the origin contains the exact zero root
and one of the $-a_i$. The other two $a_i$ have modulus comparable
to one and differ by $O(q^{-0.49})$.

The relation $p_i=y-D/a_i$ gives two roots at distance
$O(Dq^{-0.49})$ from each other, while the third has distance at
least a constant multiple of $Dq^{0.49}$ from $y$.
Relabel the close pair as $p_1,p_2$ and write
\[
 p=\frac{p_1+p_2}{2},\qquad
 d=y-p,\qquad
 c=\frac{(p_1-p_2)^2}{4},\qquad
 B_1=y-p_3.
\]
Then
\[
 |d|\asymp D,\qquad
 |B_1|\gtrsim Dq^{0.49},\qquad
 \left|\frac{c}{d^2}\right|\lesssim q^{-0.98}.
\]
Write
$g=U+V$ with $U=Hd\sqrt{B_1}$ and $V=U\bigl((1-c/d^2)^{1/2}-1\bigr)$. For
$j=2,3,4$, differentiation gives
\begin{align*}
 U^{(j)}&=Hj(\tfrac12)_{j-1}B_1^{3/2-j}\bigl(1+O_j(|d/B_1|)\bigr),\\
 V^{(j)}&=-\tfrac12 Hc\sqrt{B_1}(-1)^j j!\,d^{-j-1}
       \bigl(1+O_j(|d/B_1|+|c/d^2|)\bigr),
\end{align*}
where $(\frac12)_{j-1}$ is the falling factorial. For $c\ne0$, these formulas give $dU^{(j+1)}/U^{(j)}=O(|d/B_1|)=o(1)$ and
$dV^{(j+1)}/V^{(j)}=-(j+1)+o(1)$. By \eqref{eq:jbound} and \eqref{eq:physical},
$d\phi^{(j+1)}/\phi^{(j)}=o(1)$ for $j=2,3$. The two ratio estimates give
\[
(-(j+1)+o(1))V^{(j)}=o(U^{(j)}+V^{(j)}).
\]
It follows that $V^{(j)}=o(\phi^{(j)})$, with the same conclusion when $c=0$. We have
\[
 |\phi''|\asymp |U''|\asymp |H||B_1|^{-1/2},
 \qquad
 |\phi'''|\asymp |U'''|\asymp |H||B_1|^{-3/2}.
\]
Put $b_1=\log_q|B_1|$. Comparison with \eqref{eq:physical} gives
\[
 h_*+\tfrac12 b_1=2+O(e)+o(1),
 \qquad
 h_*+\tfrac32 b_1=5+O(e)+o(1).
\]
We obtain $b_1=3+O(e)+o(1)$ and $h_*=\frac12+O(e)+o(1)$, contrary to
$h_*<0.12$. This excludes the pure cubic case.

Suppose $\deg L=4$, with highest homogeneous part $cy^4$, where $c\ne0$.
Modulo $L$, the monomials
\[
 y^j\kappa^u,\qquad 0\le j\le3,\quad 0\le u\le n-j,
\]
form a basis up to degree $n$. Order them by total degree and then by
$y$-degree. The change
\[
 y^j\kappa^u\longmapsto y^{j-2\ell_j}Z^uT_0^{\ell_j},
 \qquad \ell_j=\lfloor j/2\rfloor,
\]
has determinant $1$. Factor it through the intermediate basis $y^jZ^u$.
On each homogeneous layer modulo $cy^4$, the shear from $\kappa$ to $Z$
is unit triangular, with off-diagonal terms of higher $y$-degree.
In the $(y,Z)$ basis, the substitution
$T_0=y^2+B_0yZ-DZ$ is unit triangular in the opposite direction.
All remaining terms have lower total degree. Both steps have determinant
$1$, and so does their composition.

On $|\kappa-f|\le Cq^{-3.02}$, \eqref{eq:tubes} gives
$|T_0|\le q^{-1.015}$. For each fixed $u$, a complete quartet
$j=0,1,2,3$ contributes at most
\[
 2-2(1.015)+4eu=-0.03+4eu
\]
to the exponent sum. Take $n=1000$. For sufficiently small $e$, the total
sum remains negative after including the three incomplete quartets at
$u=998,999,1000$. Lemma~\ref{lem:lifting} excludes all marks in
this tube.

Every remaining mark satisfies $|f(m,y)-\kappa|>q^{-3.02}$, and
the phase relation \eqref{eq:shift} gives
\[
 |\Delta_m|\ge\tfrac12 q^{-3.02}.
\]
The bound $\sum_{h\ne0}c_h^2\le Cs^2$ in the expression for $\Delta_m$
implies
\[
 \|f(m+h,y)\|_{\mathbb Z}\lesssim s^2q^{-0.98}
\]
for some $0<|h|\le H_0$. Fix this $h$ and put
$g(m,y)=f(m+h,y)-f(m,y)$. If $\iota$ is a nearest integer to $g(m,y)$,
then
\[
 |g(m,y)-\iota|\lesssim q^{-0.98}.
\]
Put
$G_h(m)=g_y(m,0)$. The finite-difference gain in \eqref{eq:derivf} and the formula for $L''$ in
Subsection~\ref{sec:pair} show that $|g_{yy}|\le q^{-3+e}$ and $|g_{yyy}|\le q^{-6+e}$, that $G'_h$ has fixed
sign on $\mathcal J$, and that
\begin{equation}\label{eq:shiftedslope}
 |G_h(m)|\le q^{0.002},\qquad q^{-1-0.002}\le|G_h'(m)|\le q^{-1+0.002}.
\end{equation}
Let $p_g,G\in\mathbb R[x]$ be the degree-$8$ angular Taylor polynomials of $g(m,0)$ and $G_h(m)$,
and put $W=\iota-p_g-Gy$. On this simultaneous locus we have $|Z|\le q^e$ and
$\max\{|T_0|,|W|\}\le q^{-0.97}$.

Consider the eight integer monomials $(1,y,\kappa,y^2,y\kappa,\iota,y\iota,\kappa\iota)$, which
transform with determinant $1$ to $(1,y,Z,T_0,yZ,W,yW,ZW)$. The coefficient exponents in Lemma~\ref{lem:boxrel} are
\begin{equation}\label{eq:eight}
 0,\quad -1,\quad -e,\quad 0.97,\quad
 -1-e,\quad 0.97,\quad -0.03,\quad 0.97-e.
\end{equation}
Their sum is $V_*=0.88-3e>0.87$.
Lemma~\ref{lem:boxrel} gives at least $q^{0.84(I+1)}$ polynomial
relations of $x$-degree at most $I$, each vanishing at every mark
selected for this $h$ in the block. Denote these relations by $P_i$.

\smallskip
Suppose first that their span over $\mathbb K$ has dimension one,
and let $R_*\in\mathbb Z[x,y,\kappa,\iota]$ be a primitive generator.
As in Subsection~\ref{sec:pair}, the number of relations ensures that one
polynomial multiplier has modulus at least $q^{0.81}$ on a
subinterval of length $\asymp H$. Divide by this multiplier and
interpolate back to $[0,H]$ to improve each coefficient bound in
\eqref{eq:eight} by a factor $q^{-0.80}$.

Let $d,a_0,a_1\in\mathbb Z[x]$ be the coefficients of
$\kappa\iota,y\kappa,y\iota$ in $R_*$, respectively.
Write $c_U$ for the transformed coefficients after this improvement.
The expansion of $(T_0,W,Z)$ shows that
\[
 d=c_{ZW},\qquad
 a_0=c_{yZ}+B_0c_{T_0}-Gd,\qquad
 a_1=c_{yW}-Qd.
\]
At the integer fibers, these identities give
\[
 |d|\le q^{0.17-e}<q^{0.18},\qquad
 |a_0+G_h(m)d|\le q^{-0.80}.
\]

Assume $d\not\equiv0$ and remove its $O(1)$ zero fibers in the block.
At each remaining integer fiber, $(a_0,d)$ is an integer pair with
\[
 0<|d|\le q^{0.18},\qquad |a_0|\lesssim q^{0.182}.
\]
There are $O(q^{0.40})$ possible pairs $(a,d)$.
For each pair, \eqref{eq:shiftedslope} confines $m$ to an interval
of length $O(q^{0.21}/|d|)$. These pairs account for
$O(q^{0.61})$ orders across $\mathcal J$.

Now assume $d\equiv0$. At every marked integer fiber,
\[
 |a_0|=|c_{yZ}+B_0c_{T_0}|\ll1,\qquad
 |a_1|=|c_{yW}|\ll1.
\]
Integrality gives $a_0=a_1=0$ at these fibers.
If either polynomial is nonzero, the marked orders lie in
boundedly many zero fibers, which we discard.
We may now assume $a_0\equiv a_1\equiv0$ and write
\[
 R_*
 =c_2(x)y^2+A(x)\kappa+B(x)\iota+D_1(x)y+E_1(x),
 \qquad |B|\le q^{0.18}.
\]

On the section $(\kappa,\iota)=(f,g)$, the Taylor estimates in
\eqref{eq:derivf} and \eqref{eq:ZT} give
\[
 |Z|\le q^e,\qquad
 |T_0|\lesssim q^{-2+O(e)},\qquad
 |W|\lesssim q^{-1+O(e)}
 \qquad(0\le y\le q).
\]
Thus all eight transformed monomials satisfy the bounds
corresponding to \eqref{eq:eight} throughout this interval.
The improved coefficient bounds then imply
\[
 |R_*(x,y,f,g)|\le Cq^{-0.80}
 \qquad(0\le y\le q).
\]

Take third forward differences in $y$ with step $q/4$.
From
\[
 -f_{yyy}\ge q^{-5-e},\qquad
 |g_{yyy}|\le q^{-6+e},
\]
we obtain
\[
 |A|
 \le Cq^{1.20+e}+Cq^{-0.82+2e}
 \le q^{1.23}.
\]
Second differences then give
\[
 |2c_2|
 \le Cq^{-2.80}
      +Cq^{1.23-2+e}
      +Cq^{0.18-3+e}
 =o(1).
\]
The estimate holds throughout the angular block.
Since $c_2\in\mathbb Z[x]$, the coefficient is zero at every integer point
of the block. The degree bound implies $c_2\equiv0$ for large $q$.
Take second differences again, now with $c_2=0$, and use
$f_{yy}\ge q^{-2-e}$ to obtain
\[
 |A|
 \le Cq^{-0.80+e}+Cq^{-0.82+2e}
 =o(1).
\]
The same integrality argument gives $A\equiv0$.

If $B\equiv0$, the remaining relation is $D_1y+E_1=0$.
When $D_1\not\equiv0$, this gives a rational graph away from its
zero fibers. When $D_1\equiv0$, the marks lie in the zero fibers
of the nonzero polynomial $E_1$. These cases are excluded as above.
In the remaining case, remove the zero fibers of $B$ and solve
for $\iota$:
\begin{equation}\label{eq:affinei}
 \iota=t(x)y+v_0(x),\qquad t,v_0\in\mathbb K.
\end{equation}

\smallskip
Suppose next that the relations have rank at least two over
$\mathbb K$. Write
\[
 P_i=A_i(y,\kappa)\iota+B_i(y,\kappa),
 \qquad \deg A_i\le1,\quad \deg B_i\le2,
\]
where the degrees are total degrees in $(y,\kappa)$.
If some relation has $A_i=0$ and $B_i\ne0$, or if
\[
 A_iB_j-A_jB_i\ne0
\]
for some pair, the resulting polynomial has degree at most three
and is coprime to the irreducible quartic $L$.
Resultant projection and Theorem~\ref{thm:graph} then place the
corresponding marked orders in an exceptional set.

We may assume that every nonzero relation has $A_i\ne0$
and that all the eliminants vanish.
The zero locus of $A_i$ also cuts $L$ properly, since $\deg A_i\le1$,
and is treated by the same projection argument.
Away from these loci, all pairs $(A_i,B_i)$ are proportional over
$\mathbb K(y,\kappa)$ and give the same rational expression
\[
 \iota=-\frac{B_1}{A_1}.
\]
Cancel the common factors in $\mathbb K[y,\kappa]$.
If the reduced denominator has degree one, or the reduced
numerator has degree two, the bounds on $\deg A_i$ and $\deg B_i$
imply that every multiplier belongs to $\mathbb K$.
The relations would then have rank one, contrary to our assumption.
Thus the reduced denominator is constant and the numerator
has degree at most one:
\[
 \iota=t(x)y+u(x)\kappa+v_0(x),
 \qquad t,u,v_0\in\mathbb K.
\]

Suppose $u\ne0$ and write
\[
 P_i=M_i(y,\kappa)
       \bigl(\iota-ty-u\kappa-v_0\bigr).
\]
The degree bounds and the absence of $\kappa^2$ in the
eight-monomial basis imply that $M_i$ is independent of $\kappa$
and has degree at most one in $y$.
Thus $[\kappa\iota]P_i=0$.
Let $c_U$ denote the transformed coefficients of $P_i$.
From \eqref{eq:eight} we obtain
\[
 |[y\kappa]P_i|
 =|c_{yZ}+B_0c_{T_0}|
 \lesssim q^{-1-e}+q^{-0.03+e}<1.
\]
At every integer fiber, this coefficient is an integer of modulus less than one.
The degree bound in $x$ then shows that it is the zero polynomial.
But
\[
 [y\kappa]\bigl(y(\iota-ty-u\kappa-v_0)\bigr)=-u\ne0.
\]
The coefficient of $y$ in each $M_i$ is zero, so
all multipliers belong to $\mathbb K$, contrary to
the assumption that the rank is at least two. We have $u=0$, and
\eqref{eq:affinei} also holds in this case.

\smallskip
Substitute \eqref{eq:affinei} into $|g-\iota|\lesssim q^{-0.98}$.
Let $X$ be the projection onto the $x$-axis of the resulting real sublevel
pieces after the endpoint removal in \eqref{eq:sublevel}. A first
difference on these pieces gives
\[
 |t(x)-G_h(m)|\le q^{-0.96},
 \qquad m=m_0+x,\quad x\in X.
\]

At the initial order $m_0$ of the block, Dirichlet's theorem
gives integers $a_*,b_*$ such that
\[
 1\le b_*\le q^{0.10},\qquad
 |b_*G_h(m_0)-a_*|\le2q^{-0.10}.
\]
Set
\[
 \epsilon_*(x)=b_*t(x)-a_*.
\]
For $x\in X$, the bound $|G'_h|\lesssim q^{-1+0.002}$ gives
\[
 |\epsilon_*(x)|
 \le q^{-0.86}+Cq^{\rho-0.898}+2q^{-0.10}
 \le q^{-0.09},
\]
since $\rho<1/2$.

If $\epsilon_*\equiv0$, we sum the monotonicity estimate
\eqref{eq:shiftedslope} over the $O(q^{0.21})$ possible integer
pairs $(a_*,b_*)$. This case accounts for $O(q^{0.27})$ orders globally.

If $\epsilon_*\not\equiv0$, write $t=P_t/Q_t$ and $v_0=P_0/Q_t$
with integer polynomials of bounded degree and polynomially bounded height.
Discard the zero and pole fibers of $\epsilon_*$ and restrict $X$ further by
\[
 |Q_t(x)|\ge\tfrac12,\qquad
 |b_*P_t(x)-a_*Q_t(x)|\ge\tfrac12.
\]
These cutoffs retain every remaining marked integer fiber and give
$|\epsilon_*|^{-1}\le q^C$ on the real pieces. Removing the
$q^{\rho/2}$-neighborhoods of their endpoints again costs
$O(q^{1-\rho/2})$ orders. On the resulting pieces, set
\[
 z_*=b_*\iota-a_*y
     =\epsilon_*(x)y+b_*v_0(x)
\]
on the branch. The quantity $z_*$ is an integer at every mark.
For
\[
 0\le j\le3,\qquad j+u\le1000,
\]
replace $y^j\kappa^u$ by $z_*^j\kappa^u$.
Modulo $L$, this change has determinant
$\prod_{j,u}\epsilon_*(x)^j$ relative to the original monomials.
The columns
\[
 \epsilon_*(x)^j y^{j-2\ell_j}Z^uT_0^{\ell_j}
\]
have the same determinant relative to $y^j\kappa^u$.
The change
\[
 z_*^j\kappa^u
 \longmapsto
 \epsilon_*^j y^{j-2\ell_j}Z^uT_0^{\ell_j}
\]
has determinant one modulo $L$.
For each complete quartet $j=0,1,2,3$ at fixed $u$, the exponent
sum is at most
\[
 -0.09(0+1+2+3)+(0+1+0+1)-2(0.97)+4eu
 =-0.48+4eu<0,
\]
with $e$ sufficiently small.
Lemma~\ref{lem:lifting} excludes this final case.

\begin{proof}[Completion of the proof of
Proposition~\ref{prop:small-diagonal}]
The preceding exclusions leave, outside
$O(q^{1-\tau_*})$ orders, only quartic branches with
$|f(m,y)-\kappa|>q^{-3.02}$. For each remaining mark,
the phase relation \eqref{eq:shift} supplies some $0<|h|\le H_0$ for which
\[
 \|f(m+h,y)\|_{\mathbb Z}\lesssim s^2q^{-0.98}.
\]
For each fixed $h$, the quartic argument bounds the number of
corresponding orders by
\[
 O_h\bigl(q^{1-\tau_*}+q^{0.61}+q^{0.27}\bigr).
\]
The polynomial degrees, definable families, and block
exponents are fixed independently of $h$, so the saving
$\tau_*$ and the admissible upper bounds for $\eta,\gamma$
are common to these estimates. Since $H_0$ is fixed once
$\gamma$ is fixed, summing over $0<|h|\le H_0$ proves the
proposition.
\end{proof}

We combine the exclusions to prove Proposition~\ref{prop:parameters}.

\begin{proposition}\label{prop:exceptional}
There exist universal constants $\eta>0$ and $\gamma_*>0$
with the following property.
Fix $0<\gamma<\gamma_*$ and set
\[
 s=q^{-\gamma},\qquad
 d=\left\lceil\frac{9}{4\gamma}\right\rceil,\qquad
 H_0=2d+4,
\]
so that $\gamma(d+1)>5/4$.
For every sufficiently large scale $q$ from
Lemma~\ref{lem:tune}, the endpoint, multiplicity, and separation
exclusions leave at least $c_\gamma qs^2$ candidates along
\eqref{eq:path}.
Among the retained candidates, only $o(qs^2)$ satisfy
\[
 B\ne\varnothing,\qquad
 \sigma_{\min}(A^{[d]})\le2q^{-5/4}.
\]
The constant $c_\gamma>0$ and the initial scale threshold
may depend on $\gamma$.
\end{proposition}
\begin{proof}\phantomsection\label{pf-prop:exceptional}
Fix $\theta=\vartheta=1/100$ and the polynomial degrees,
exponent intervals, definable families, and block scales in
Subsections~\ref{sec:graphs}--\ref{sec:branches}.
These choices do not depend on $h$.
The coefficients, endpoints, and shift $h$ are parameters in
finitely many definable families.

Choose $0<\eta<1/5$ so that the central phase expansions and
their error estimates hold.
Choose $\gamma_*>0$ so that every $0<\gamma<\gamma_*$
satisfies the remaining restrictions:
$\gamma<1/2$ in Lemma~\ref{lem:tune},
$\gamma<\eta/32$ in \eqref{eq:rawcount},
the bounds needed to absorb the finitely many factors $q^{C\gamma}$,
and $2\gamma<\delta,\tau_*$ for the saving exponents used above.
For each fixed block exponent $\rho$ used in the real-parameter endpoint
exclusions, we also require $2\gamma<\rho/2$.
We also require $\gamma_*<0.19$.

Fix such a $\gamma$.
For $d$ and $H_0$ in the statement,
\[
 \gamma(d+1)>\frac94>\frac54.
\]
The shift range $0<|h|\le H_0$ is now fixed.
The saving exponents and the thresholds for $\eta,\gamma$
are independent of $h$, so the union over this range changes
only the implied constants.

Propositions~\ref{prop:mult} and \ref{prop:pair}, the latter
applied for $0<|h|\le H_0$, leave at least $c'_\gamma qs^2$
candidates along \eqref{eq:path}.
They satisfy \eqref{eq:rawcount},
\[
 |B|\le C_\gamma q^{2\gamma},
\]
and distinct indices in $B$ are separated by more than $H_0$.
By Lemma~\ref{lem:range}, the bandwidth of $A^{[d]}$ is at most
$2d$. Since $H_0>2d$, its restriction to $B$ is diagonal.

Suppose that a retained candidate has $B\ne\varnothing$ and
$\sigma_{\min}(A^{[d]})\le2q^{-5/4}$.
Then
\[
 |A^{[d]}_{mm}|\le2q^{-5/4}
\]
for some $m\in B$.
The boundary margin $q^{1-\eta/2}$ in \eqref{eq:rawcount}
ensures that all orders $m+h$ with $|h|\le H_0$ lie in $\mathcal J$.
Lemma~\ref{lem:shift} applies at $(m,y)$.
By Proposition~\ref{prop:small-diagonal}, such an
$m$ belongs to a set of
\[
 O_\gamma\bigl(q^{1-\tau_*}+q^{0.61}+q^{0.27}\bigr)
\]
orders.

Since $s=q^{-\gamma}$, $\tau_*>2\gamma$, and $2\gamma<0.39$,
this number is $o(qs^2)$.
Proposition~\ref{prop:mult} associates at most $C_\gamma$
retained candidates with each order.
Only $o(qs^2)$ retained candidates satisfy both
$B\ne\varnothing$ and
$\sigma_{\min}(A^{[d]})\le2q^{-5/4}$.
\end{proof}

\begin{proof}[Proof of Proposition~\ref{prop:parameters}]
\phantomsection\label{pf-prop:parameters}
Take $\eta$ and $\gamma_*$ from
Proposition~\ref{prop:exceptional}. Reduce $\gamma_*$ so that
$2\gamma_*<1$. Fix $0<\gamma<\gamma_*$.
For every sufficiently large scale $q$ supplied by
Lemma~\ref{lem:tune}, Proposition~\ref{prop:exceptional}
leaves at least $c_\gamma qs^2$ candidates, of which only
$o(qs^2)$ have $B\ne\varnothing$ and
$\sigma_{\min}(A^{[d]})\le2q^{-5/4}$. Choose one of the other
candidates.

Lemma~\ref{lem:tune} gives $q^2\in\mathbb N$, the stated
asymptotics for $R$ and $N$, oddness of $N$, and
$\lambda_i/s\in[-1.1,-0.9]$ for $i=1,2$.
Define $B$ by \eqref{eq:raw} and let
$O=\{0,\ldots,L\}\setminus(H\cup B)$.
The estimates following \eqref{eq:raw} bound
$|w_j|$ on $O$ and $|\lambda_j|$ on $B$ by a universal constant.
The retained candidates satisfy \eqref{eq:rawcount}, so
$\min B\ge q^{1-\eta/2}$ when $B\ne\varnothing$.
Proposition~\ref{prop:mult} also gives
$|B|\le C_\gamma q^{2\gamma}$, so
$1+|B|\le q$ for large $q$.
\end{proof}

\section{Geometric consequences}\label{sec:limits}

Set
\[
 Q=\widetilde\Omega=D^{-1}(\Omega-s(\Omega)),\qquad
 \bar R=R_\Omega/D,\qquad
 g=h_Q-\bar R.
\]
Then $\delta_m(\Omega)=\|g\|_{C^m(\T)}$.
For the domains in Proposition~\ref{prop:radialconstruction}, we compute
these norms by passing from the polar angle to the outer
normal angle.

\begin{proposition}
\label{prop:scales}
For each fixed $0<\gamma<\gamma_*$, the domains $\Omega_j$
of Proposition~\ref{prop:radialconstruction} have $K_j=D_j$ and satisfy
\begin{align*}
 \delta_0(\Omega_j)
 &\asymp q_j^{-6-\gamma}
  \asymp K_j^{-3/2-\gamma/4},\\
 \delta_2(\Omega_j)
 &\asymp q_j^{-\gamma}
  \asymp K_j^{-\gamma/4},\\
 \|R_{\Omega_j}\kappa_{\Omega_j}-1\|_{L^\infty(\partial\Omega_j)}
 &\asymp q_j^{-\gamma}.
\end{align*}

Also, $h_{\widetilde\Omega_j}\to1/2$ in $C^2(\T)$. There are absolute constants
$M_0\ge1$ and $0<\mu_0<1$ such that, for each fixed $0<\gamma<\gamma_*$,
$\widetilde\Omega_j\in\mathcal G^2(M_0,\mu_0)$ for all sufficiently large $j$.
\end{proposition}
\begin{proof}\phantomsection\label{pf-prop:scales}
Omit the subscript $j$ and set $\varepsilon=q^{-\gamma}$. Then $P=q^2$,
$R\sim4\pi q^4$, $N\sim2\sqrt2\,\pi q^3$, $D\sim2R$, and
\[
 r(\theta)=R+P^{-1}S(N\theta),\qquad
 S(x)=\varepsilon(X\cos x+Y\cos2x)+o_{C^2}(\varepsilon),
 \qquad 0<c_0\le X,Y\le C_0.
\]
Rotational symmetry gives $s(\Omega)=0$. The estimate for $\delta_0$ follows from
Proposition~\ref{prop:radialconstruction} and Lemma~\ref{lem:canonical}.

The outer normal angle at polar angle $\theta$ satisfies
\[
 \varphi(\theta)=\theta-\arctan(r'/r),\qquad
 \varphi'(\theta)=\frac{r^2+2(r')^2-rr''}{r^2+(r')^2}>0,
\]
so $\varphi$ is a diffeomorphism of $\T$. Set $b=r'/r$ and $c=r''/r$. The radius of curvature of
$Q=D^{-1}\Omega$ is
\begin{equation}\label{eq:polarcurv}
 \rho_Q\bigl(\varphi(\theta)\bigr)
  =\frac{(r^2+(r')^2)^{3/2}}{D\bigl(r^2+2(r')^2-rr''\bigr)}
  =\frac{r}{D}\,\frac{(1+b^2)^{3/2}}{1+2b^2-c}.
\end{equation}
Uniformly in $\theta\in\T$, we have
\[
 \frac{r-R}{R}=O\!\left(\frac{\varepsilon}{PR}\right),\qquad
 b=O\!\left(\frac{\varepsilon N}{PR}\right)=O(\varepsilon q^{-3}),\qquad
 c=O\!\left(\frac{\varepsilon N^2}{PR}\right)=O(\varepsilon).
\]
Since $b^2+c^2=o(\varepsilon)$ and $r-R=O(\varepsilon/P)$, expansion of \eqref{eq:polarcurv} gives
\begin{equation*}
 \rho_Q\bigl(\varphi(\theta)\bigr)-\frac RD
      =\frac{N^2}{PD}S''(N\theta)+o(\varepsilon),
 \qquad \frac{N^2}{PD}\longrightarrow\pi.
\end{equation*}
The profile expansion and the bounds $X,Y\ge c_0>0$ give $S''(0)=-\varepsilon(X+4Y)+o(\varepsilon)$, while
$\|S''\|_\infty=O(\varepsilon)$. Thus $\|\rho_Q-R/D\|_\infty\asymp\varepsilon$.
The inclusions $B_{R-C\varepsilon/P}(0)\subset\Omega\subset B_{R+C\varepsilon/P}(0)$ give
$D=2R+O(\varepsilon/P)$ and
\[
 \left|\bar R-\frac RD\right|+\left\|h_Q-\frac RD\right\|_\infty
              =O\!\left(\frac{\varepsilon}{PD}\right)=o(\varepsilon).
\]
The identity $g''=\rho_Q-\bar R-g$ and the preceding estimates imply $\|g''\|_\infty\asymp\varepsilon$.
The periodic function $g'$ has mean zero and satisfies
$\|g'\|_\infty\le2\pi\|g''\|_\infty$. Thus
$\delta_2(\Omega)\asymp\varepsilon\asymp K^{-\gamma/4}$,
and $h_Q\to1/2$ in $C^2(\T)$ with $\rho_Q\to1/2$ uniformly. For $M_0=2$ and $\mu_0=1/4$,
we have $\widetilde\Omega_j\in\mathcal G^2(M_0,\mu_0)$ for all sufficiently large $j$.
The curvature estimate follows from $R_\Omega\kappa_\Omega=\bar R/\rho_Q$.
\end{proof}

\begin{proof}[Proof of Theorem~\ref{thm:construction}]
\phantomsection\label{pf-thm:construction}
Proposition~\ref{prop:radialconstruction} supplies the
strictly convex, noncircular, real-analytic domains and
their nonconstant real solutions at $k_j=1$.
Their dimensionless frequencies satisfy
$K_j=D_j\sim8\pi q_j^4\to\infty$.
Proposition~\ref{prop:scales} gives
\[
 \delta_0(\Omega_j)\asymp_\gamma
 K_j^{-3/2-\gamma/4},\qquad
 \delta_2(\Omega_j)\asymp_\gamma K_j^{-\gamma/4},
\]
which proves the theorem.
\end{proof}

\begin{remark}\label{rem:third}
Rotational symmetry gives $g(\varphi+2\pi/N)=g(\varphi)$. Thus $g''$ has mean zero on every
period. The mean value theorem gives
\[
 \|g'''\|_\infty\ge\frac{N}{\pi}\|g''\|_\infty
            \gtrsim_\gamma q^{3-\gamma}\longrightarrow\infty
\]
since $\gamma_*<1/2$. Thus this sequence is bounded in $C^2$ but unbounded in $C^3$.
\end{remark}

\begin{corollary}\label{cor:slow}
Let $M_0,\mu_0$ be as in Proposition~\ref{prop:scales}. There is a sequence of strictly convex,
real-analytic Schiffer domains $Q_j\in\mathcal G^2(M_0,\mu_0)$ with frequencies $K_j\to\infty$ such that
\begin{equation}\label{eq:slow}
 \delta_2(Q_j)\longrightarrow0,\qquad K_j^a\delta_2(Q_j)\longrightarrow\infty
 \qquad\text{for every fixed }a>0.
\end{equation}
No estimate $\delta_2(Q)\le CK^{-a}$ with $a>0$ holds uniformly for Schiffer pairs
$(Q,K)$ with $Q\in\mathcal G^2(M_0,\mu_0)$.
\end{corollary}
\begin{proof}\phantomsection\label{pf-cor:slow}
Set $\gamma_j=\min\{\gamma_*/2,j^{-2}\}$. For each $j$, Proposition~\ref{prop:scales} gives
a sequence in $\mathcal G^2(M_0,\mu_0)$ with $K\to\infty$ and
$\delta_2\asymp_{\gamma_j}K^{-\gamma_j/4}$. Since $1/j-\gamma_j/4>0$, we can choose one member
$Q_j$ of this sequence such that
\[
 Q_j\in\mathcal G^2(M_0,\mu_0),\qquad K_j\ge\max\{j,K_{j-1}+1\},\qquad
 \delta_2(Q_j)\le j^{-1},\qquad K_j^{1/j}\delta_2(Q_j)\ge j
\]
where $K_0=0$. For each fixed $a>0$ and all $j\ge\lceil1/a\rceil$, we have
$K_j^a\delta_2(Q_j)\ge K_j^{1/j}\delta_2(Q_j)\ge j$. This proves \eqref{eq:slow}.
\end{proof}

For $\widetilde\Omega\in\mathcal G^{s_*}(M,\mu)$, Corollary~\ref{cor:geom} gives
$\delta_0(\Omega)\le CK^{-2}$, so
\begin{equation*}
                   kD\le C\bigl(1+\delta_0(\Omega)^{-1/2}\bigr)
\end{equation*}
whenever $\delta_0(\Omega)>0$, with $C$ depending only on $(M,\mu)$.

\begin{corollary}\label{cor:upper}
For every $\beta>3/2$, there exists a sequence of strictly convex, real-analytic Schiffer domains
$\Omega_j$ with $K_j\to\infty$ along which $K_j^\beta\delta_0(\Omega_j)\to\infty$. Thus the optimal
universal Hausdorff exponent is at most $3/2$ for both convex Schiffer pairs and convex zero-circle pairs.
\end{corollary}
\begin{proof}\phantomsection\label{pf-cor:upper}
Choose $0<\gamma<\min\{\gamma_*,\,4(\beta-3/2)\}$ in Proposition~\ref{prop:scales}. Then
$K_j^\beta\delta_0(\Omega_j)\asymp_\gamma K_j^{\beta-3/2-\gamma/4}\to\infty$.
\end{proof}

Let $\mathcal C_F$ be the class of bounded planar convex zero-circle pairs and
$\mathcal C_S$ the class of bounded planar convex weak Schiffer pairs.
Proposition~\ref{prop:moments} gives $\mathcal C_S\subset\mathcal C_F$.
For $\mathcal C\in\{\mathcal C_F,\mathcal C_S\}$, define
\[
 \beta_{\mathrm{opt}}(\mathcal C)=\sup\bigl\{\beta>0:\ \exists C_\beta,K_\beta>0\text{ such that }
 \delta_0(\Omega)\le C_\beta K^{-\beta}\ \forall(\Omega,k)\in\mathcal C\text{ with }K\ge K_\beta\bigr\}.
\]
At unit diameter and $K\ge4\pi$, Proposition~\ref{prop:width} gives
$\|h_{\mathrm e}-R_\Omega\|_\infty=\frac12\|w-\bar w\|_\infty<\pi/K$.
Lemmas~\ref{lem:closure} and \ref{lem:rate} give
$\|h_{\mathrm o}\|_\infty=O(K^{-\beta_0})$, where
$\beta_0=1/[8(2A+B)]<1$. These estimates and Corollary~\ref{cor:upper} imply
\[
 0<\beta_0\le\beta_{\mathrm{opt}}(\mathcal C_F)\le\beta_{\mathrm{opt}}(\mathcal C_S)\le\frac32.
\]
The optimal exponents and the endpoint estimate $\delta_0=O(K^{-3/2})$ remain open.
An estimate $\|h_{\mathrm o}\|_\infty=O(K^{-1})$ would give $\delta_0=O(K^{-1})$.
In the present proof, the losses occur in the surface-area recovery estimate
\eqref{eq:recover} and the smoothing argument leading to \eqref{eq:scalebalance}.

The planar estimate uses the concavity of section lengths and the linear
identity $(1+\partial_\theta^2)h=S_Q$ in $\mathcal D'(S^1)$.
For $d\ge3$, Brunn's theorem gives concavity of the $(d-1)$st root of the
section volume, while the relation between $h$ and $S_Q$ is nonlinear:
when $h\in C^2(S^{d-1})$, the surface-area density is
$\det(\nabla^2_{S^{d-1}}h+hI)$. See \cite{Schneider}.

\appendix

\section{An analytic chart for the nonpropagating moments}
\label{sec:tail}

\begin{proof}[Proof of Proposition~\ref{prop:chart}]
\phantomsection\label{pf-prop:chart}
Let
\[
 D(H)=N\log\left(1+\frac{H}{PR}\right),\qquad D(0)=0.
\]
For $z=(z_j)_{j\ge0}\in\ell^1_\delta$, consider
\begin{equation}\label{eq:implicitS}
 S(x)=z_0+\sum_{1\le j\le L}z_j\cos(jx)
      +\sum_{j>L}z_j e^{-jD(S(x))}\cos(jx).
\end{equation}
We solve this equation in the algebra of even analytic functions with norm
\[
 \|f\|_{\delta/4}
 =\sum_{m\in\mathbb Z}|\widehat f_m|e^{\delta|m|/4}.
\]
On a fixed small disk $|H|\le c_0$,
\[
 |D'(H)|\le\frac{C}{PT},\qquad
 \delta PT\ge\frac P2,\qquad
 \sup_{j\ge1}je^{-3\delta j/4}\le\frac C\delta.
\]
These bounds use $\delta\ge L^{-1}$, $L=\lfloor2T\rfloor$, and $T\ge2$.
For small $\|z\|_\delta$, the right-hand side of \eqref{eq:implicitS}
is a contraction with Lipschitz constant at most $C\|z\|_\delta/P$.
Its fixed point satisfies
\[
 \|S\|_{\delta/4}\le C\|z\|_\delta
\]
and is real for real $z$.

In the coordinate $v=x+iD(S(x))$, the equation for $H(v)=S(x)$ becomes
\begin{align*}
 H(v)={}&z_0+\frac12\sum_{1\le j\le L}z_j
 \bigl(e^{ijv+jD(H(v))}+e^{-ijv-jD(H(v))}\bigr)\\
 &+\frac12\sum_{j>L}z_j
 \bigl(e^{ijv}+e^{-ijv-2jD(H(v))}\bigr).
\end{align*}
Use the submultiplicative norm
\[
 \|H\|_*=
 \sum_{m\ge0}|\widehat H_m|e^{\delta m}
 +\sum_{m<0}|\widehat H_m|e^{\delta|m|/2}.
\]
For $j>L$, only the negative harmonic depends on $H$. The gap between
the weights $e^{\delta j/2}$ and $e^{\delta j}$ absorbs the exponential
factor, since
\[
 \sup_{j\ge1}je^{-\delta j/4}\le\frac C\delta,
 \qquad |D'(H)|\le\frac{C\delta}{P}.
\]
For $j\le L$,
\[
 j|D(H)|\le\frac{CL}{PT}|H|\le\frac{C}{P}|H|.
\]
The contraction theorem in $\|\cdot\|_*$ gives a solution satisfying
\[
 \left\|H-z_0-\sum_{j\ge1}z_j\cos(jv)\right\|_*
 \le\frac{C\|z\|_\delta^2}{P}.
\]
On $|\operatorname{Im}x|<\delta/8$, Cauchy's estimate implies
\[
 |v'(x)-1|
 \le\frac{C\|z\|_\delta}{\delta PT}
 \le\frac{C\|z\|_\delta}{P}<\frac12
\]
after reducing the $z$-ball. Thus $v$ is injective on this strip and
biholomorphic onto its image. By uniqueness of the fixed points,
\[
 H\bigl(x+iD(S(x))\bigr)=S(x).
\]

Let $Q$ be holomorphic near $0$, with $Q(0)=0$. For $j\ge1$, integration
by parts and the change of variable $v=x+iD(S(x))$ give
\begin{align*}
 \widehat{Q(S)}_j
 &=\frac{1}{2\pi ij}\int_0^{2\pi}
       e^{-ijx}Q'(S(x))\,dS(x)\\
 &=\frac{1}{2\pi ij}\int_0^{2\pi}
       e^{-ijv}e^{-jD(H(v))}Q'(H(v))\,dH(v)
 =\widehat{\widetilde Q_j(H)}_j,
\end{align*}
where the contour is deformed back to the real interval by Cauchy's theorem. The primitive is defined by
\begin{equation}\label{eq:primitive}
 \widetilde Q_j(0)=0,\qquad
 \widetilde Q'_j(H)=e^{-jD(H)}Q'(H).
\end{equation}
Set $\widetilde Q_0=Q$. Since
$Q(S(x))D'(S(x))S'(x)$ is a periodic derivative, the same change of
variable gives
\[
 \widehat{Q(S)}_0=\widehat{Q(H)}_0.
\]
For $j\ge1$, evenness of $S$ implies
\[
 C_j[Q(S)]=2\widehat{Q(S)}_j
         =2\widehat{\widetilde Q_j(H)}_j.
\]

For $0\le j\le L$, take $Q=A_{jN}$. The radial ODE has uniformly
bounded coefficients on $|H|\le c_0$. With
$j|D(H)|\le C|H|/P$, these coefficient bounds imply
\[
 \widetilde Q'_j(H)=1+O(H/P).
\]
For $j>L$, put $n=jN>2R$ and normalize the moment increment by
$RJ_n(R)/P$. This factor is nonzero, since $j_{n,1}>n>2R$.
The resulting primitive satisfies
\[
 Q'_j(H)=\left(1+\frac{H}{PR}\right)
         \frac{J_n(R+H/P)}{J_n(R)}.
\]
In \eqref{eq:primitive}, $e^{-jD(H)}$ cancels the factor
$(1+H/(PR))^n$ in the Bessel product. The recurrence
$J'_n(w)-nJ_n(w)/w=-J_{n+1}(w)$ then gives
\[
 \frac{d}{dH}\log\widetilde Q'_j(H)
 =\frac1P\left(
     \frac1{R+H/P}
     -\frac{J_{n+1}(R+H/P)}{J_n(R+H/P)}
   \right).
\]
The partial-fraction expansion and Rayleigh sum are
\[
 \frac{J_{n+1}(w)}{J_n(w)}
 =2w\sum_{\ell\ge1}\frac1{j_{n,\ell}^2-w^2},
 \qquad
 \sum_{\ell\ge1}\frac1{j_{n,\ell}^2}
 =\frac1{4(n+1)};
\]
see \cite{Watson,DLMF}. For $w=R+H/P$ and $|H|\le c_0$, we have
$|w|/j_{n,\ell}\le3/4$, so
\[
 \frac{J_{n+1}(w)}{J_n(w)}=O(|w|/n)=O(1).
\]
The normalization $\widetilde Q'_j(0)=1$ and the logarithmic derivative estimate give
$\widetilde Q'_j(H)=1+O(H/P)$, uniformly for $j>L$.

For all $j\ge0$,
\[
 \widetilde Q_j(H)=H+O(H^2/P).
\]
The uniform Taylor bounds for these remainders and the
algebra property of $\|\cdot\|_*$ give a coordinate map
$z\mapsto z+\mathcal R(z)$ with
\[
 \|\mathcal R(z)\|_\delta
 \le\frac{C\|z\|_\delta^2}{P},\qquad
 \|D\mathcal R(z)\|_{\ell^1_\delta\to\ell^1_\delta}
 \le\frac{C\|z\|_\delta}{P}.
\]
Its coordinates are $a_0,\ldots,a_L$ followed by the normalized
moments with $j>L$. On a fixed small ball, this map has an analytic
inverse, which preserves real sequences. Apply the inverse to
$(a_0,\ldots,a_L,0,0,\ldots)$ to solve all the tail moment equations.

For $0\le j\le L$, the relation \eqref{eq:primitive} and the bound
$B'_{jN}(H)=H+O(H^2/P)$ imply
\[
 \widetilde B_{jN}(H)=\frac12H^2+O(H^3/P).
\]
Since
\[
 H(v)=a(v)+O_{\|\cdot\|_*}\!\left(\frac{\|a\|_\delta^2}{P}\right),
\]
the uniform Taylor bounds give \eqref{eq:bexp}.
\end{proof}

\section{Parameter-dependent stationary phase}
\label{sec:appendix}

We record the parameter-dependent expansion used in
Section~\ref{sec:waves} and Subsection~\ref{sec:tuning}. See also
Section~7.7 of \cite{Hormander}.

\begin{lemma}
\label{lem:stationary}
Fix integers $L\ge1$ and $m\ge0$. Let $I\subset\mathbb R$ be a compact
interval and $\mathcal M$ a compact one-dimensional manifold equipped
with a fixed finite atlas.
There is an integer $r=r(L,m)$ for which the following statement holds.
Suppose $\phi,a\in C^r(I\times\mathcal M;\mathbb R)$, with bounded $C^r$ norms and
$\supp a(\cdot,\theta)\subset I^\circ$ for every $\theta$. Assume
that for each $\theta\in\mathcal M$, $\phi(\cdot,\theta)$ has a unique critical point $v_*(\theta)$
on $\supp a(\cdot,\theta)$, satisfying
\[
       |\phi_{vv}(v_*(\theta),\theta)|\ge\lambda_0>0,\qquad
       \sgn\phi_{vv}(v_*(\theta),\theta)=\sigma\in\{\pm1\},
\]
and that there exist constants $r_0,c_{\mathrm{ns}}>0$ such that
$[v_*(\theta)-2r_0,v_*(\theta)+2r_0]\subset I^\circ$ and $\sigma\phi_{vv}(v,\theta)\ge\lambda_0/2$
throughout $|v-v_*(\theta)|\le2r_0$, and
\[
 |\phi_v(v,\theta)|\ge c_{\mathrm{ns}}\qquad
 \bigl(v\in\supp a(\cdot,\theta),\ |v-v_*(\theta)|\ge r_0\bigr).
\]
Write $\phi_*(\theta)=\phi(v_*(\theta),\theta)$. For $k\ge1$,
\begin{align}
 &\Bigl(\frac{k}{2\pi}\Bigr)^{1/2}
 e^{-ik\phi_*(\theta)}e^{-i\pi\sigma/4}
 \int_I e^{ik\phi(v,\theta)}a(v,\theta)\,dv
 \nonumber\\
 &\hspace{24mm}
 =\sum_{j=0}^{L-1}\Bigl(\frac{i}{k}\Bigr)^j c_j(\theta)
   +E_L(\theta,k),
 \qquad
 \|E_L(\cdot,k)\|_{C^m(\mathcal M)}
 \le C_{L,m}k^{-L}.
 \label{eq:stationary}
\end{align}
The coefficients $c_j\in C^m(\mathcal M;\mathbb R)$ depend only on
finite jets of $(\phi,a)$ at $v=v_*(\theta)$, with
\[
 c_0(\theta)
 =\frac{a(v_*(\theta),\theta)}
        {\sqrt{|\phi_{vv}(v_*(\theta),\theta)|}}.
\]
The constant $C_{L,m}$ depends only on
$(L,m,I,\mathcal M,r_0,c_{\mathrm{ns}},\lambda_0)$
and the $C^r$ bounds on $(\phi,a)$.
\end{lemma}

\begin{proof}\phantomsection\label{pf-lem:stationary}
Fix $\theta_0\in\mathcal M$ and put $v_0=v_*(\theta_0)$.
Since $v_0\in\supp a(\cdot,\theta_0)$ and
$\phi_v(v_0,\theta_0)=0$, we can choose
\[
 |u-v_0|<r_0/4,\qquad
 a(u,\theta_0)\ne0,\qquad
 |\phi_v(u,\theta_0)|<c_{\mathrm{ns}}.
\]
The last two inequalities persist for $\theta$ near $\theta_0$.
The nonstationarity assumption implies
$|u-v_*(\theta)|<r_0$, and then
$|v_*(\theta)-v_0|<5r_0/4$.
Shrink the parameter neighborhood so that
$\sigma\phi_{vv}>0$ on
$[v_0-3r_0/2,v_0+3r_0/2]$.
The function $\phi_v(\cdot,\theta)$ has at most one zero in this interval,
and the selected zero $v_*(\theta)$ agrees with the branch given by
the implicit function theorem.
It follows that $v_*\in C^{r-1}$.
Differentiate $\phi_v(v_*(\theta),\theta)=0$ to obtain uniform derivative bounds
for the critical point.

On $|v-v_*|\le2r_0$, set
\[
 y=(v-v_*)
 \left(
  2\sigma\int_0^1(1-t)
  \phi_{vv}\bigl(v_*+t(v-v_*),\theta\bigr)\,dt
 \right)^{1/2}.
\]
The integral has sign $\sigma$ and modulus at least $\lambda_0/4$.
Taylor's formula gives
\[
 \phi(v,\theta)=\phi_*(\theta)+\frac{\sigma y^2}{2},
 \qquad
 y_v(v_*,\theta)
 =\sqrt{|\phi_{vv}(v_*,\theta)|}.
\]
Let $d=|v-v_*|$ and $M_2=\sup|\phi_{vv}|$.
The bounds
\[
 |\phi_v|\ge\frac{\lambda_0d}{2},
 \qquad
 \sqrt{\lambda_0/2}\,d\le |y|\le\sqrt{M_2}\,d
\]
imply, for $v\ne v_*$,
\[
 y_v=\frac{\sigma\phi_v}{y}
 \ge\frac{\lambda_0}{2\sqrt{M_2}}.
\]
This lower bound extends to $v=v_*$ by continuity.
The inverse $v=V(y,\theta)$ exists, and we bound its required mixed derivatives
uniformly by differentiating the coordinate identity.

Choose $\chi\in C_c^\infty((-2r_0,2r_0))$ with
$\chi=1$ on $[-r_0,r_0]$, and split the amplitude using
$\chi(v-v_*(\theta))$.
On the support of the nonstationary part and its required
parameter derivatives, $|\phi_v|\ge c_{\mathrm{ns}}$.
Take $q\le m$ parameter derivatives and integrate by parts $L+m+1$ times
in $v$. The contribution to the normalized integral is bounded by
\[
 Ck^{q+1/2-(L+m+1)}
 \le Ck^{-L-1/2}.
\]

For the stationary part, change variables to $y$.
The transformed amplitude, extended by zero, is
\[
 b(y,\theta)
 =\chi\bigl(V(y,\theta)-v_*(\theta)\bigr)
  a(V(y,\theta),\theta)\,\partial_yV(y,\theta).
\]
Use the Fourier convention
\[
 \widehat b(\xi,\theta)
 =\int_{\mathbb R}e^{iy\xi}b(y,\theta)\,dy.
\]
Fourier inversion and Gaussian regularization give
\[
 \Bigl(\frac{k}{2\pi}\Bigr)^{1/2}e^{-i\pi\sigma/4}
 \int_{\mathbb R}e^{ik\sigma y^2/2}b(y,\theta)\,dy
 =
 \frac1{2\pi}\int_{\mathbb R}
 e^{-i\sigma\xi^2/(2k)}\widehat b(\xi,\theta)\,d\xi.
\]
Expand the exponential through order $L-1$ to obtain
\[
 c_j(\theta)
 =\frac{\sigma^j}{2^j j!}\,
   \partial_y^{2j}b(0,\theta),
 \qquad 0\le j<L.
\]
Since $\chi=1$ near the critical point, these coefficients depend
only on the stated jets. At $j=0$,
\[
 c_0(\theta)=b(0,\theta)
 =\frac{a(v_*(\theta),\theta)}
        {\sqrt{|\phi_{vv}(v_*(\theta),\theta)|}}.
\]

For $0\le q\le m$, Taylor's remainder estimate
\[
 \left|e^{it}-\sum_{j=0}^{L-1}\frac{(it)^j}{j!}\right|
 \le\frac{|t|^L}{L!}
\]
and the nonstationary bound give
\[
 |\partial_\theta^q E_L(\theta,k)|
 \le
 C_Lk^{-L}
 \int_{\mathbb R}|\xi|^{2L}
 \bigl|\widehat{\partial_\theta^q b}(\xi,\theta)\bigr|\,d\xi
 +Ck^{-L}.
\]
Split the integral at $|\xi|=1$. On the outer region, integrate by parts $2L+2$
times in $y$ in the Fourier representation. The weighted integral is then bounded by
\[
 C\left(
 \|\partial_\theta^q b(\cdot,\theta)\|_{L^1}
 +
 \|\partial_y^{2L+2}\partial_\theta^q b(\cdot,\theta)\|_{L^1}
 \right).
\]
These norms are uniformly bounded when $r=r(L,m)$ is sufficiently
large. This proves \eqref{eq:stationary}.
\end{proof}

\section*{Acknowledgments}

The research of Changfeng Gui is supported by the Key Program
of the National Natural Science Foundation of China (Grant No. 12531010),
research grants from the University of Macau (Grant Nos. CPG2024-00016-FST,
CPG2025-00032-FST, SRG2023-00011-FST, and MYRG-GRG2023-00139-FST-UMDF),
the UMDF Professorial Fellowship of Mathematics, and the Science and
Technology Development Fund of the Macao SAR (Grant Nos. 0003/2023/RIA1
and 0024/2023/RIB1).

The research of Xincun Hu and Yeyao Hu is partially supported by the
National Key R\&D Program of China (Grant No. 2022YFA1006800), the National
Natural Science Foundation of China (Grant No. 12471205), the Science and
Technology Innovation Program of Hunan Province (Grant No. 2025RC1005),
the Hunan Basic Science Research Center for Mathematical Analysis
(Grant No. 2024JC2002), and the Key Project of the Hunan Provincial
Education Department (Grant No. 24A0004).

The research of Qinfeng Li is supported by the National Natural Science
Foundation of China (Grant Nos. 12522109 and 12471105) and the National
Key R\&D Program of China (Grant No. 2022YFA1006900).

\medskip

\section*{Statement on the use of AI tools}

During the preparation of this manuscript, the authors used ChatGPT
(OpenAI) for language and presentation assistance, LaTeX editing, and
exploratory discussion of selected mathematical ideas and technical
details. The research questions, proof framework, and main mathematical
ideas originated with the authors. All mathematical statements, proofs,
and computations in the final manuscript were independently verified by
the authors, who take full responsibility for the article.

\bigskip
\noindent\textit{Changfeng Gui.} Department of Mathematics, Faculty of Science,
University of Macau, Taipa, Macao.\\
\textit{Email address:} \href{mailto:changfenggui@um.edu.mo}{changfenggui@um.edu.mo}

\medskip
\noindent\textit{Xincun Hu.} School of Mathematics and Statistics, HNP-LAMA,
Central South University, Changsha 410083, China.\\
\textit{Email address:} \href{mailto:232101027@csu.edu.cn}{232101027@csu.edu.cn}

\medskip
\noindent\textit{Yeyao Hu.} School of Mathematics and Statistics, HNP-LAMA,
Central South University, Changsha 410083, China.\\
\textit{Email address:} \href{mailto:huyeyao@csu.edu.cn}{huyeyao@csu.edu.cn}

\medskip
\noindent\textit{Qinfeng Li.} School of Mathematics, Hunan University,
Changsha 410082, China.\\
\textit{Email address:} \href{mailto:liqinfeng@hnu.edu.cn}{liqinfeng@hnu.edu.cn}

\end{document}